\documentclass{article}
\usepackage[letterpaper,hmargin=3cm,vmargin=2cm]{geometry}
\usepackage[T1]{fontenc}
\usepackage{lmodern}
\usepackage[english]{babel}
\usepackage{amsmath,amssymb,amsthm,mathtools}
\usepackage{enumitem,tikz,caption,authblk}
\usepackage[colorlinks=true,allcolors=blue]{hyperref}
\newtheorem{theorem}{Theorem}[section]
\newtheorem{lemma}[theorem]{Lemma}
\newtheorem{proposition}[theorem]{Proposition}
\theoremstyle{definition}
\newtheorem{definition}[theorem]{Definition}
\newtheorem{remark}[theorem]{Remark}
\numberwithin{equation}{section}
\newcommand{\Z}{\mathbb Z}
\newcommand{\R}{\mathbb R}
\newcommand{\C}{\mathbb C}
\newcommand{\im}{\operatorname{Im}}
\newcommand{\norm}[1]{\lVert #1\rVert}
\newcommand{\ip}[2]{\langle #1,#2\rangle}
\newcommand{\one}{\mathbf 1}
\newcommand{\E}{\mathcal E}
\newcommand{\D}{\mathcal D}
\newcommand{\F}{\mathcal F}

\newcommand{\eps}{\varepsilon}
\newcommand{\pin}{\mathcal P}
\newcommand{\sphere}{\mathbb S^1}
\newcommand{\sigmaStar}{\hyperref[eq:direction]{\textcolor{black}{\sigma_*}}}
\newcommand{\hs}{\hyperref[eq:profile-domain]{\textcolor{black}{h_*}}}
\newcommand{\Zs}{\hyperref[eq:profile-domain]{\textcolor{black}{\Z_{\sigma_*}}}}
\newcommand{\grid}{\Zs\times\Z}
\newcommand{\seqR}{\ell^\infty(\Zs;\R)}
\newcommand{\seqC}{\ell^\infty(\Zs;\C)}
\newcommand{\seqK}{\ell^\infty(\Zs;\mathbb K)}
\newcommand{\seqone}[1]{\ell^1(\Zs;#1)}
\newcommand{\seqtwo}[1]{\ell^2(\Zs;#1)}
\definecolor{normal}{RGB}{26,83,147}
\definecolor{transverse}{RGB}{171,67,26}
\definecolor{mlevel}{RGB}{0,112,92}
\definecolor{neighbour}{RGB}{120,38,151}
\tikzset{lattice/.style={draw=black!18,thin},
  nearest/.style={circle,fill=neighbour,draw=white,line width=.6pt,
                  inner sep=0pt,minimum size=5.6pt},
  fixed m/.style={mlevel,semithick,dash pattern=on 4pt off 1.6pt on .8pt off 1.6pt},
  vector/.style={->,line width=1.3pt},
  coordaxis/.style={->,black!65,thin}}
\title{Crystallographic pinning for the cubic Nagumo equation\\on the square lattice}
\author{Hermen Jan Hupkes\thanks{\texttt{hhupkes@math.leidenuniv.nl} (corresponding author)}}
\affil{\small Mathematisch Instituut, Universiteit Leiden, P.O. Box 9512, 2300 RA Leiden, The Netherlands}
\date{}
\hypersetup{pdfauthor={Hermen Jan Hupkes},
  pdftitle={Crystallographic pinning for the cubic Nagumo equation on the square lattice}}
\begin{document}
\maketitle
\begin{abstract}
We consider the cubic Nagumo equation on the square lattice with
four nearest neighbours. For every positive diffusion coefficient, we
prove that the pinning interval is strictly wider in each rational
direction than in all other sufficiently close directions, with a uniform
gap at both endpoints. We isolate the discrete pinned profiles at the upper endpoint
by applying a complex maximum principle to finitely many lattice
coordinates. We then show that the absence of a strict jump in the
upper endpoint yields a sequence of tilted fronts converging to a
stationary transverse transition. We rule out this transition by
sliding a family of strict supersolutions.
\end{abstract}



\section{Introduction}\label{sec:intro}

We consider the lattice Nagumo equation
\begin{equation}\label{eq:grid}
 \dot u_{i,j}=d(u_{i+1,j}+u_{i-1,j}+u_{i,j+1}+u_{i,j-1}-4u_{i,j})
             +g(u_{i,j};a),\qquad (i,j)\in\Z^2,
\end{equation}
with $g(u;a):=u(1-u)(u-a)$, $d>0$ and $0<a<1$.
The lattice Nagumo equation is a prototype for the study of dynamical
systems with discrete spatial structure. Such systems model wave propagation
in coupled excitable cells~\cite{Keener1987}, arrays of chemical reactors~\cite{Laplante1992}
and electrical networks~\cite{Comte2001}. For a broader discussion, see
the survey by Hupkes, Morelli, Schouten-Straatman and Van Vleck~\cite{HMSV2020}.

On the square lattice we are interested in how pinning depends on
the orientation of a planar front. For fronts connecting the stable
states $0$ and $1$, we write
\begin{equation}\label{eq:endstates}
 u_{i,j}(t)=\phi(\sigma_1i+\sigma_2j-ct),\qquad
 \phi(-\infty)=0,\quad \phi(+\infty)=1,
\end{equation}
where $\sigma=(\sigma_1,\sigma_2)\in\sphere$ is the unit normal and $c$
is the wave speed. For $c=0$ we allow jumps in $\phi$ and obtain the
stationary profile equation
\begin{equation}\label{eq:profile}
 F_\sigma(\phi;a):=\D_\sigma\phi+g(\phi;a)=0,
\end{equation}
where the discrete diffusion operator $\D_\sigma$ acts by
\[
 (\D_\sigma\phi)(\xi):=d\sum_{\ell=1}^2
 \big[\phi(\xi+\sigma_\ell)+\phi(\xi-\sigma_\ell)-2\phi(\xi)\big].
\]

\begin{definition}[Pinned profiles]\label{def:pinning}
For $I\subseteq\R$ unbounded in both directions, $u\colon I\to\R$ is \emph{admissible}
if it is nondecreasing with $u(-\infty)=0$ and $u(+\infty)=1$.
An admissible $\phi\colon\R\to\R$ is a \emph{pinned profile}
at $a$ in the direction $\sigma$ if it satisfies
\eqref{eq:profile} for every $\xi\in\R$.\footnote{Requiring \eqref{eq:profile}
only almost everywhere gives the same $\pin(\sigma)$. Taking right limits
in all five terms shows that $\xi\mapsto\phi(\xi+)$ then solves
\eqref{eq:profile} everywhere.}
For fixed $d>0$ and $\sigma\in\sphere$, let $\pin(\sigma)$ be the set
of all $a\in(0,1)$ admitting such a profile.
We write
\[
 a^-(\sigma):=\inf\pin(\sigma),\qquad a^+(\sigma):=\sup\pin(\sigma).
\]
\end{definition}

The next result justifies calling $\pin(\sigma)$ the \emph{pinning interval}
in the direction $\sigma$. By symmetry about $a=1/2$, it suffices to study
how the upper endpoint $a^+(\sigma)$ varies with $\sigma$.

\begin{proposition}[Interval structure, see Appendix~\ref{sec:interval}]\label{prop:interval}
For every $d>0$ and $\sigma\in\sphere$ we have
\begin{equation}\label{eq:interval}
 \pin(\sigma)=[a^-(\sigma),a^+(\sigma)],\qquad
 0<a^-(\sigma)\le\tfrac12\le a^+(\sigma)<1,\qquad
 a^-(\sigma)=1-a^+(\sigma).
\end{equation}
\end{proposition}

\paragraph{The continuum limit.}
Place the lattice sites at $(hi,hj)$ and take $d=D/h^2$ with $D>0$ fixed. For smooth
solutions, the formal limit of \eqref{eq:grid} as $h\downarrow0$ is
\[
 \partial_t U=D\Delta U+g(U;a),\qquad x\in\R^2.
\]
A planar front $U(x,t)=\Phi(\sigma\cdot x-ct)$ satisfies
$D\Phi''+c\Phi'+g(\Phi;a)=0$ independently of $\sigma$.
For the cubic with end states $\Phi(-\infty)=0$ and $\Phi(+\infty)=1$,
the profile (up to translation) and speed are given by
\[
 \Phi(\xi)=\frac{1}{1+\exp(-\xi/\sqrt{2D})},\qquad
 c=\sqrt{\frac D2}\,(2a-1).
\]
Thus in every direction the front has zero speed if and only if
$a=1/2$. The continuum pinning interval consists of this single point.

We mention only a few examples from the extensive literature on
planar fronts in reaction--diffusion equations.
Aronson and Weinberger~\cite{AW1978} related spreading speeds to
planar waves, while Kapitula~\cite{Kapitula1997} studied their stability
under multidimensional perturbations. For systems with multiplicative
noise, van den Bosch and Hupkes~\cite{vdBH2026} established the
metastability of planar waves. Berestycki, Hamel and
Matano~\cite{BHM2009} investigated how a planar bistable front
propagates around a compact obstacle.

\paragraph{Pinning.}
Consider first the horizontal direction $\sigma=(1,0)$. A stationary
front is constant along each column, so we can write $u_{i,j}=v_i$.
The two vertical neighbours make no contribution to the diffusion,
and \eqref{eq:grid} reduces to the cubic Nagumo equation on $\Z$.
On a lattice, fronts can remain stationary throughout an interval
of positive length about $a=1/2$. The study of this phenomenon,
known as \emph{pinning} or \emph{propagation failure}, has a long
history in one space dimension~\cite{Elmer2006,Erneux1993,Fath1998,Keener1987}.
For the cubic Nagumo equation on $\Z$, Hupkes, Stehl\'{\i}k and
\v{S}v\'{\i}gler~\cite{HSS} proved that pinning occurs for every $d>0$.

\paragraph{Dependence on direction.}
Along a diagonal, substituting $u_{i,j}=v_{i+j}$ gives the same
one-dimensional equation with diffusion coefficient $2d$. A more
subtle question is whether an arbitrarily small rotation can set a
pinned front in motion. For a \emph{primitive} pair $(p,q)\in\Z^2$,
i.e., $\gcd(p,q)=1$, define the \emph{rational direction}
\begin{equation}\label{eq:direction}
 \sigma_*=(\sigma_{*,1},\sigma_{*,2}):=\frac{(p,q)}{\sqrt{p^2+q^2}}.
\end{equation}
For a normal parallel to $(k,1)$, moving $k$ sites up
a column has the same effect as moving one site to the right.
As $k\to\infty$, the angle of rotation tends to zero, yet the values
on each column still range from one end state to the other.

For a class of piecewise linear reactions, Cahn, Mallet-Paret and
Van Vleck~\cite{CMV} showed that the pinning threshold is discontinuous
at every rational direction and continuous at every irrational one.
Mallet-Paret~\cite{MalletParetCrystallographic} extended the result on
rational directions to reactions close to a sawtooth.
For the cubic, the travelling wave theory
of~\cite{HoffmanMalletParet2010,Mallet-Paret1999} gives a unique speed $c(a,\sigma)$, continuous in both
arguments and nondecreasing in $a$. Consequently, $a^+$ is upper
semicontinuous. Indeed, if $a>a^+(\sigmaStar)$, then $c(a,\sigmaStar)>0$, and the
speed remains positive for nearby directions. The conjecture asserts
that $\limsup_{\sigma\to \sigmaStar,\,\sigma\ne \sigmaStar}a^+(\sigma)<a^+(\sigmaStar)$
at every rational direction.

Hoffman and Mallet-Paret~\cite{HoffmanMalletParet2010} proved such a strict inequality,
known as \emph{crystallographic pinning}, along the coordinate axes.
They assumed that the front at the upper endpoint is unique up to
integer shifts and that a quadratic coefficient in the equation for
the transverse dynamics is nonzero. They also showed that these
conditions hold for a generic class of multiplicative perturbations
of the reaction term. For fixed $(p,q)$, the asymptotic analysis of
Dean, Matthews, Cox and King~\cite[(9.9)]{DMCK} predicts that the
pinning width satisfies
\[
 a^+(\sigmaStar)-a^-(\sigmaStar)
 \sim C_{p,q}\,d^2\exp\!\left[-2\pi^2\sqrt{2d(p^2+q^2)}\right]
 \qquad\text{as }d\to\infty,
\]
for some constant $C_{p,q}>0$.

\paragraph{Main result.}
For the cubic in \eqref{eq:grid}, we prove the crystallographic
pinning conjecture for every $d>0$ and every rational direction
$\sigmaStar$. We dispense with both hypotheses of Hoffman and
Mallet-Paret. Under any sufficiently small nonzero rotation of
$\sigmaStar$, both endpoints of the pinning interval move towards
$1/2$ by at least a fixed positive amount.

\begin{theorem}[Crystallographic pinning, see {\S}\ref{sec:proof}]\label{th:jump}
Let $d>0$ and let $\sigmaStar$ be the rational direction
associated with a primitive pair $(p,q)$ by \eqref{eq:direction}. Then
\begin{equation}\label{eq:jump}
 \limsup_{\substack{\sigma\to \sigmaStar\\\sigma\ne \sigmaStar}} a^+(\sigma)<a^+(\sigmaStar),
 \qquad
 a^-(\sigmaStar)<\liminf_{\substack{\sigma\to \sigmaStar\\\sigma\ne \sigmaStar}}a^-(\sigma).
\end{equation}
Both limits are taken on the unit circle. In particular,
$a^-(\sigmaStar)<1/2<a^+(\sigmaStar)$.
\end{theorem}

Thus there are values of $a$ for which a front is pinned in the
direction $\sigmaStar$ and propagates in every sufficiently close direction
other than $\sigmaStar$. The approaching directions may be rational or
irrational. The gap in \eqref{eq:jump} may depend on $d$ and on
$(p,q)$. We give no quantitative estimate for its size and leave
open the behaviour of the endpoints at irrational directions.

\paragraph{Isolation by complex continuation.}
Our starting point is the observation of Hoffman and
Mallet-Paret~\cite{HoffmanMalletParet2010} that a sequence of tilted fronts can give
rise to a stationary transition along the front. Their uniqueness
assumption identifies the two ends of this transition as translates
of a single front. We allow several distinct discrete profiles
at the same endpoint, even up to translation. We retain the order
inherited from the tilted fronts and show that each of these
discrete profiles is isolated.

To establish this isolation, we use the same idea as in~\cite{HSS}.
We construct analytic parametrizations of curves associated with
each discrete profile. By allowing the parameter to take
complex values, we can use the identity theorem to turn an accumulation
of real profiles into a whole disk of complex solutions. This gives
us access to the maximum modulus principle.

In the one-dimensional problem of~\cite{HSS}, a front corresponds
to an intersection of the unstable manifold of $(0,0)$ and the
stable manifold of $(1,1)$. The cubic recurrence allows us to
construct explicit entire parametrizations $T,S:\C\to\C^2$ of
these curves. Near an intersection we can use one coordinate to
express one parameter in terms of the other. The identity theorem
applied to the remaining coordinate forces the two curves to
coincide locally if their intersections accumulate there. The scaling
laws for $S$ and $T$, together with the maximum modulus principle
and Liouville's theorem, exclude this coincidence.

Already for $(p,q)=(2,1)$, the stationary recurrence has order four
and the two manifolds are surfaces. To recover a curve, we allow
the stationary equation to fail at a single site. Near a discrete profile
at the upper endpoint this gives a local analytic parametrization
$t\mapsto V(t)$ of the full sequence. The residual at the exceptional
site is a scalar analytic function $b(t)$ whose zeros give precisely
the nearby stationary solutions. If these zeros accumulate at the
origin, $b$ vanishes identically near zero. We exclude the resulting disk of solutions by applying
a maximum principle to a function of finitely many lattice values.
For real $t$ the same curve supplies the comparison profiles used
to exclude a transverse transition. We need only the sign of $b(t)$,
with no restriction on its order of vanishing.

\paragraph{Outline.}
Section~\ref{sec:proof} gives the proof of Theorem~\ref{th:jump}
in terms of three propositions. Section~\ref{sec:preliminaries}
collects comparison principles and estimates on the tails.
Section~\ref{sec:defect} constructs the local curve and its scalar
defect. We then prove the three propositions in order in
{\S}\ref{sec:maximum}--{\S}\ref{sec:bend}.
Appendix~\ref{sec:interval} proves Proposition~\ref{prop:interval}
directly from the stationary equation.

\paragraph{Supplementary material.}
Lean certificates for all results
are available at the repository\\
\mbox{\url{https://github.com/hjhupkes/crystallographic-pinning}}.

\paragraph{Acknowledgments.}
The author acknowledges support from the Netherlands Organisation for Scientific
Research (NWO) through grant 10.61686/NMHBE05119.
The author also acknowledges the use of large language models (LLMs) and takes
full responsibility for the correctness of all statements, proofs and conclusions.

\section{Proof of crystallographic pinning}\label{sec:proof}

Throughout {\S}\ref{sec:proof}--{\S}\ref{sec:bend}, we fix $d>0$ and a primitive
pair $(p,q)$ with the associated direction $\sigmaStar$ given by \eqref{eq:direction}.
By Proposition~\ref{prop:interval} it suffices to prove a jump at
$A:=a^+(\sigmaStar)\in[1/2,1)$. We proceed in three steps.
\begin{enumerate}[label=\textup{(\roman*)},itemsep=2pt]
\item Prove complex isolation of each discrete profile at the upper endpoint $A$.
\item If the jump fails, find a transverse transition between distinct discrete profiles at $A$.
\item Rule out such a transition.
\end{enumerate}

We first identify the domain on which to study the profile equation.
For any direction $\sigma\in\sphere$, the projections $\sigma\cdot(i,j)$
are dense in $\R$ if $\sigma$ is irrational and form a lattice of
spacing $h_\sigma$ if $\sigma$ is rational. We write
\begin{equation}\label{eq:profile-domain}
 I_\sigma:=\overline{\sigma_1\Z+\sigma_2\Z}
 =\begin{cases}
 h_\sigma\Z,&\sigma\text{ rational},\\
 \R,&\sigma\text{ irrational},
 \end{cases}
 \qquad
 h_*:=h_{\sigmaStar}=\frac1{\sqrt{p^2+q^2}},\qquad
 \Z_{\sigmaStar}:=I_{\sigmaStar}=h_*\Z.
\end{equation}
Indeed, for $\sigma=\sigmaStar$ the integers $pi+qj$ fill $\Z$ by
primitivity.

We have $a\in\pin(\sigma)$ precisely when \eqref{eq:profile} has an
admissible solution on $I_\sigma$. For rational $\sigma$ we can restrict
a pinned profile to $I_\sigma$ and conversely extend $u\colon I_\sigma\to\R$ by
\[
 \phi(\xi):=u(n)\qquad(n\le\xi<n+h_\sigma,\quad n\in I_\sigma).
\]
Since both shifts are multiples of $h_\sigma$, they map each such
interval onto another. Restriction and extension thus preserve the
profile equation and the corresponding sub- and supersolution
inequalities. They also preserve admissibility and pointwise order.

By B\'ezout's identity we can choose (non-unique) integers $r,s$
with\footnote{We allow both signs of $ps-qr$ because
we need to tilt the front in both directions. Replacing $(r,s)$ by
$(-r,-s)$ leaves $n$ fixed and reverses $m$. We can therefore orient
$m$ on each side of $\sigmaStar$ so that the tilted profile is
nondecreasing in $m$.} \mbox{$ps-qr=\pm1$}. Writing \mbox{$\tau:=(r,s)$}, we set
\begin{equation}\label{eq:frame}
 n:=\sigmaStar\cdot(i,j),\qquad m:=\tau\cdot(i,j),\qquad
 \E:=\{\pm(\sigma_{*,\ell},\tau_\ell):\ell=1,2\}.
\end{equation}
The normal coordinate $n$ measures signed distance from the line
$pi+qj=0$, but the transverse coordinate $m$ has no canonical
interpretation. Since $n/\hs=pi+qj$, the determinant condition
makes $(i,j)\mapsto(n,m)$ a bijection from $\Z^2$ onto
$\grid$.\footnote{With the orthogonal coordinate $\widetilde m=qi-pj$,
the image of $(i,j)\mapsto(n,\widetilde m)$ is a sublattice of
$\grid$ of index $p^2+q^2$. For each $n$, $\widetilde m$ lies in a single
residue class modulo $p^2+q^2$, complicating the comparisons in~\eqref{eq:limitorder}.}

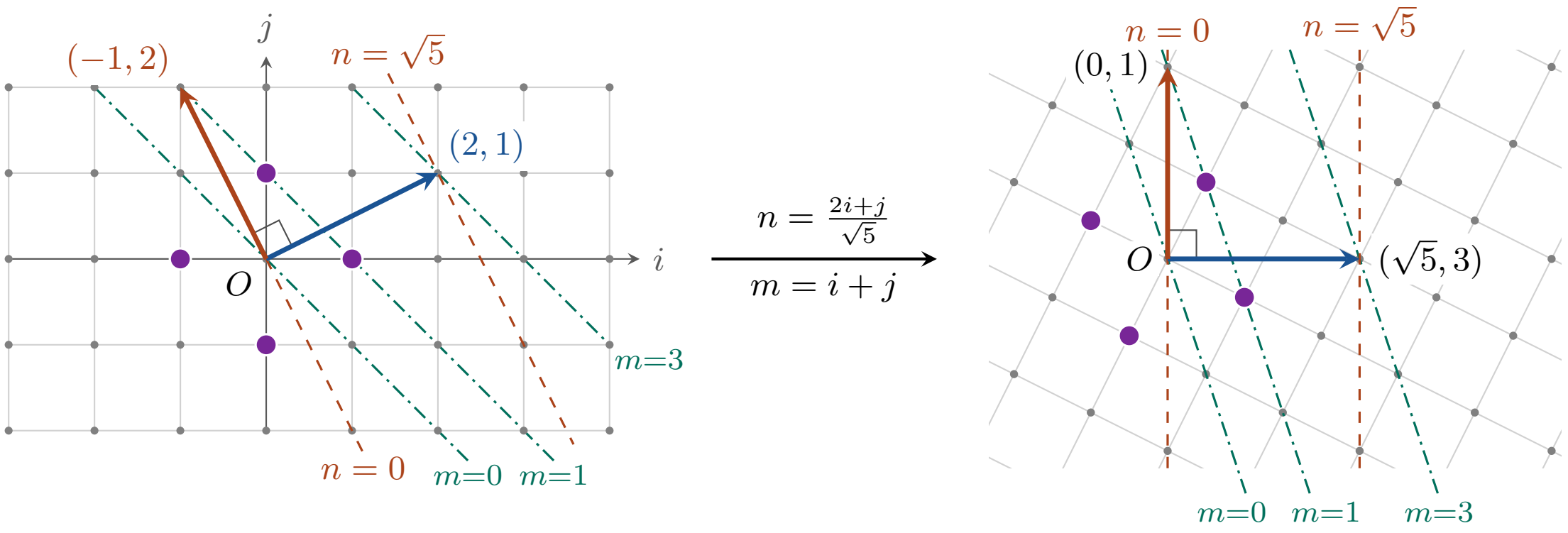
\begin{figure}[t]
\centering
\begin{tikzpicture}[>=stealth,font=\small]
\begin{scope}[x=.8cm,y=.8cm]
 \draw[lattice,step=.8cm] (-3,-2) grid (4,2);
 \draw[coordaxis] (-3,0)--(4.35,0) node[right] {$i$};
 \draw[coordaxis] (0,-2)--(0,2.36) node[above] {$j$};
 \foreach \m in {0,1}
   \draw[fixed m] ({\m-2},2)--({\m+2.35},-2.35)
     node[below,font=\footnotesize,inner sep=1pt] {$m{=}\m$};
 \draw[fixed m] (1,2)--(4,-1) node[below right,font=\footnotesize,inner sep=1pt] {$m{=}3$};
 \foreach \i in {-3,...,4} \foreach \j in {-2,...,2}
   \fill[black!50] (\i,\j) circle (1.05pt);
 \draw[transverse,dashed,semithick] (0,0)--(1.13,-2.26) node[below,inner sep=1pt] {$n=0$};
 \draw[transverse,dashed,semithick] (1.42,2.16) node[above,inner sep=1pt] {$n=\sqrt5$}--(3.58,-2.16);
 \draw[black!70] (.3,.15)--(.15,.45)--(-.15,.3);
 \draw[normal,vector] (0,0)--(2,1) node[above right,fill=white,inner sep=2pt] {$(2,1)$};
 \draw[transverse,vector] (0,0)--(-1,2) node[above left,fill=white,inner sep=2pt] {$(-1,2)$};
 \foreach \i/\j in {1/0,-1/0,0/1,0/-1}
   \node[nearest] at (\i,\j) {};
 \node[below left] at (0,0) {$O$};
\end{scope}
\draw[->,thick] (4.15,0)--node[above] {$n=\frac{2i+j}{\sqrt5}$} node[below] {$m=i+j$} (6.25,0);
\begin{scope}[shift={(8.4cm,0)},scale={.8/sqrt(5)}]
 \begin{scope}
  \clip (-4.65,-5.45) rectangle (10.25,5.45);
  \foreach \i in {-6,...,7}{
   \draw[lattice] ({2*\i-6},{-\i-12})--({2*\i+6},{-\i+12});
   \draw[lattice] ({\i-12},{2*\i+6})--({\i+12},{2*\i-6});
  }
  \foreach \i in {-6,...,7} \foreach \j in {-6,...,6}
    \fill[black!50] ({2*\i+\j},{2*\j-\i}) circle (3pt);
 \end{scope}
 \foreach \m/\offset in {0/-4,1/4,3/0}
   \draw[fixed m] ({(5*\m-5.45)/3},5.45)--({(5*\m+6.2)/3},-6.2)
     node[below,xshift=\offset pt,font=\footnotesize,inner sep=1pt] {$m{=}\m$};
 \foreach \n/\labeln in {0/0,5/{\sqrt5}}
   \draw[transverse,dashed,semithick] (\n,-5.45)--(\n,5.45)
      node[above,inner sep=2pt] {$n=\labeln$};
 \draw[black!70] (.75,0)--(.75,.75)--(0,.75);
 \draw[normal,vector] (0,0)--(5,0);
 \draw[transverse,vector] (0,0)--(0,5);
 \foreach \n/\m in {2/1,-2/-1,1/1,-1/-1}
   \node[nearest] at (\n,{5*\m-3*\n}) {};
 \begin{scope}[every node/.style={fill=white,inner sep=1.5pt}]
  \node[left=2pt] at (0,0) {$O$};
  \node[left=3pt] at (0,5) {$(0,1)$};
  \node[right=3pt] at (5,0) {$(\sqrt5,3)$};
 \end{scope}
\end{scope}
\end{tikzpicture}
\caption{For the propagation direction $(p,q)=(2,1)$ (blue) we choose
$\tau=(r,s)=(1,1)$, so $ps-qr=1$. The orange arrow joins consecutive sites
on $n=0$. On the right we rotate the lattice so that lines of constant
$n$ are vertical and lines of constant $m$ (green) are oblique.
The purple dots mark the four nearest neighbours of $O$ in both panels.
Their $(n,m)$ coordinates form $\E=\{\pm(2/\sqrt5,1),\pm(1/\sqrt5,1)\}$.}
\label{fig:frame}
\end{figure}

The set $\E$ consists of the four displacements $\nu=(\nu_1,\nu_2)$
to the nearest neighbours. A step to the right adds
$(\sigma_{*,1},\tau_1)$ to $(n,m)$ and a step upwards adds
$(\sigma_{*,2},\tau_2)$. Given a stationary solution of \eqref{eq:grid},
set $X_{n,m}:=u_{i,j}$. The sequence $X\colon\grid\to\R$ then satisfies
\begin{equation}\label{eq:array}
 \F(X;a)_{n,m}:=
 d\sum_{\ell=1}^2\big[X_{n+\sigma_{*,\ell},m+\tau_\ell}
 +X_{n-\sigma_{*,\ell},m-\tau_\ell}-2X_{n,m}\big]+g(X_{n,m};a)=0 .
\end{equation}
For a stationary planar front in the direction $\sigmaStar$ we have $X_{n,m}=u_n$.
Since both components of $\sigmaStar$ belong to $\Zs$, the operators
in \eqref{eq:profile} act directly on sequences on $\Zs$. Writing
$\D:=\D_{\sigmaStar}$ and $F:=F_{\sigmaStar}$, we obtain from
\eqref{eq:array} the discrete profile equation
\begin{equation}\label{eq:normal}
 F(u;a)=\D u+g(u;a)=0,\qquad
 (\D u)_n=d\sum_{\ell=1}^2
 \big[u_{n+\sigma_{*,\ell}}+u_{n-\sigma_{*,\ell}}-2u_n\big].
\end{equation}
Here $g(u;a)_n:=g(u_n;a)$ and each neighbour contributes once,
even when normal shifts coincide or vanish. In Figure~\ref{fig:frame}
the shifts are $\pm\hs$ and $\pm2\hs$, giving a fourth-order recurrence.

For real sequences $u,w$ on $\Zs$ we write $u\le w$ if $u_n\le w_n$
for every $n\in\Zs$, and $u<w$ if $u_n<w_n$ for every $n\in\Zs$.
We use the same pointwise order for real sequences indexed on $\grid$.

\begin{definition}[Discrete pinned profile]\label{def:front}
A \emph{discrete pinned profile} at $a$, or simply a \emph{discrete profile},
is an admissible sequence $U\colon\Zs\to\R$ satisfying \eqref{eq:normal}.
\end{definition}

By the restriction and extension argument following \eqref{eq:profile-domain},
a discrete profile exists at $a$ precisely when $a\in\pin(\sigmaStar)$.
Hence $A$ is the largest such parameter by Proposition~\ref{prop:interval}.

For $\mathbb K=\R$ or $\C$ we write $\seqK$ for the space of
bounded functions $\Zs\to\mathbb K$ with the sup norm.
We use counting measure on $\Zs$ for $\seqone{\mathbb K}$ and
$\seqtwo{\mathbb K}$.

\begin{definition}[Complex and ordered isolation]\label{def:isolation}
\leavevmode
\begin{enumerate}[label=\textup{(\roman*)},itemsep=2pt]
\item A discrete profile $U$ at $a$ is \emph{$\C$-isolated} if there is an
$\eta>0$ such that every solution $u\in\seqC$ of
\eqref{eq:normal} at $a$ with $\norm{u-U}_\infty<\eta$ equals $U$.
\item We say that \emph{ordered isolation} holds at $a$ if for each discrete
profile $U$ at $a$ there is an $\eta>0$ such that every discrete profile
$u$ at $a$ with $u\le U$ and $\norm{u-U}_\infty<\eta$ equals $U$.
\end{enumerate}
\end{definition}

Complex isolation concerns all nearby bounded complex solutions.
For the extraction and exclusion arguments in {\S}\ref{sec:limit}
and~{\S}\ref{sec:bend}, it suffices to rule out distinct nearby
discrete profiles below $U$.

\begin{proposition}[Endpoint isolation, see {\S}\ref{sec:maximum}]\label{prop:order}
Every discrete profile at $A$ is $\C$-isolated.
In particular, ordered isolation holds at $A$.
\end{proposition}

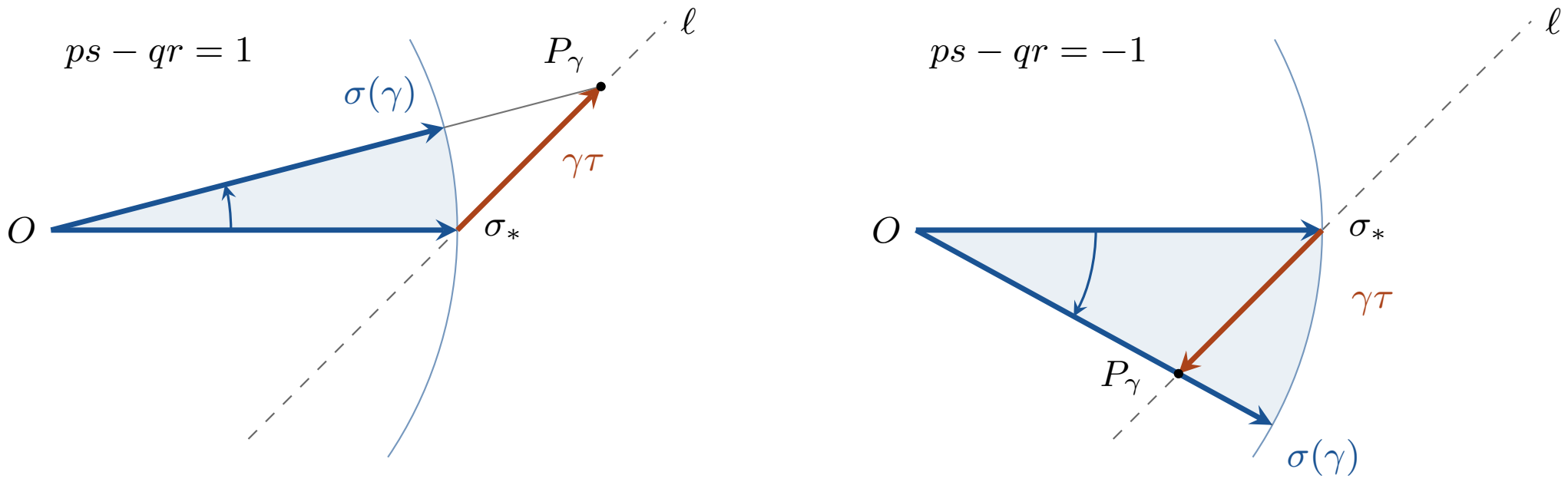
\begin{figure}[t]
\centering
\begin{tikzpicture}[>=stealth,font=\small]
\def\unitradius{3.5}
\foreach \offset/\sign in {0/1,7.45/-1}{
 \begin{scope}[xshift=\offset cm]
  \pgfmathsetmacro{\dispT}{\sign*\unitradius/(2*sqrt(2))}
  \pgfmathsetmacro{\angleT}{atan2(\dispT,\unitradius+\dispT)}
  \coordinate (T) at ({\unitradius+\dispT},\dispT);
  \coordinate (A) at (\unitradius,0);
  \coordinate (B) at (\angleT:\unitradius);
  \fill[normal!9] (0,0)--(A) arc(0:\angleT:\unitradius)--cycle;
  \draw[black!60,dashed] (1.7,-1.8)--(5.3,1.8) node[right,black] {$\ell$};
  \draw[normal!60,thin] (-34:\unitradius) arc(-34:28:\unitradius);
  \draw[black!55,thin] (B)--(T);
  \draw[normal,vector] (0,0)--(A);
  \draw[normal,vector] (0,0)--(B);
  \draw[normal,->,semithick] (1.55,0) arc(0:\angleT:1.55);
  \draw[transverse,vector] (A)--(T);
  \fill (T) circle (1.15pt);
  \node[left] at (0,0) {$O$};
  \node[anchor=west] at (0,1.52) {$ps-qr=\sign$};
  \node[right=3pt] at (A) {$\sigmaStar$};
  \ifnum\sign=1
   \node[normal,above left,xshift=-3pt] at (B) {$\sigma(\gamma)$};
   \node[above left] at (T) {$P_\gamma$};
   \node[transverse,right] at (4.28,.55) {$\gamma\tau$};
  \else
   \node[normal,below right] at (B) {$\sigma(\gamma)$};
   \node[left=5pt,yshift=-1pt] at (T) {$P_\gamma$};
   \node[transverse,right] at (3.63,-.63) {$\gamma\tau$};
  \fi
 \end{scope}
}
\end{tikzpicture}
\caption{For $(p,q)=(1,1)$ we take $\gamma=1/2$ and \mbox{$\tau=(r,s)=(0,\pm1)$}.
The orange arrow takes $\sigmaStar$ to $P_\gamma$ along $\ell$.
The blue arrows end on the unit circle about $O$.
Reversing $\tau$ reverses the rotation.}
\label{fig:tilt}
\end{figure}

To tilt the front as in Figure~\ref{fig:tilt}, move $\sigmaStar$ along
the line $\ell:=\sigmaStar+\R\tau$ and set
\[
 P_\gamma:=\sigmaStar+\gamma\tau,\qquad
 \sigma(\gamma):=\frac{P_\gamma}{\norm{P_\gamma}}.
\]
For $\gamma>0$,
the normal turns counterclockwise if $ps-qr=1$ and clockwise if
$ps-qr=-1$.

To prove the crystallographic pinning conjecture, we must show that
even an arbitrarily small rotation to either side of $\sigmaStar$
lowers the upper endpoint by a uniform positive amount. It thus
suffices to establish, for each of the choices $\tau$ and $-\tau$,
the one-sided gap
\begin{equation}\label{eq:oneside}
 \exists\,\eta>0 \quad a^+(\sigma(\gamma))\le A-\eta
 \quad\text{for all }0<\gamma<\eta .
\end{equation}

To centre the tilted fronts, we will vary the phase $\xi_0\in\R$.
We therefore work here with profiles defined on all of $\R$.
Every pinned profile $\phi$ in the direction $\sigma$ gives a stationary planar
front $u_{i,j}=\phi(\xi_0+\sigma\cdot(i,j))$ for each $\xi_0$.
Conversely, if an admissible $\phi$ gives such fronts for all $\xi_0$,
\eqref{eq:grid} at $(0,0)$ gives \eqref{eq:profile} everywhere.

We keep $(n,m)$ fixed as in \eqref{eq:frame} and first take $\xi_0=0$.
For any $\gamma>0$, whether the direction $\sigma(\gamma)$ is rational
or irrational, a pinned profile $\phi_\gamma$ in that direction gives
the tilted front
\begin{equation}\label{eq:tilted-front}
 Y^\gamma_{n,m}:=\phi_\gamma\big(\sigma(\gamma)\cdot(i,j)\big)
 =\phi_\gamma\!\left(\frac{n+\gamma m}{\norm{P_\gamma}}\right).
\end{equation}
For fixed $n$, $m\mapsto Y^\gamma_{n,m}$ is admissible since $\gamma>0$.
As $\gamma\downarrow0$, the arguments for fixed $m,m'$ coalesce,
but the values need not, since $\phi_\gamma$ may jump.

Before passing to the limit, we may translate each front in the
transverse direction. For any choice of integers $m_\gamma$ we set
\begin{equation}\label{eq:translated-front}
 \widetilde Y^\gamma_{n,m}:=Y^\gamma_{n,m+m_\gamma}.
\end{equation}
By \eqref{eq:tilted-front} such a translation corresponds to a phase
shift of the pinned profile. Along any sequence $\gamma_j\downarrow0$
for which the translated fronts converge pointwise, we write
\[
 \widetilde X_{n,m}:=\lim_{j\to\infty}\widetilde Y^{\gamma_j}_{n,m},
 \qquad (n,m)\in\grid.
\]
For fixed $n<n'$ in $\Zs$ and $m,m'\in\Z$ we eventually have
$n+\gamma_j m<n'+\gamma_j m'$. Adding the same shift to $m$ and $m'$
preserves this inequality, so monotonicity and passage to the limit give
\[
 \sup_{m\in\Z}\widetilde X_{n,m}\le\inf_{m'\in\Z}\widetilde X_{n',m'}
 \qquad(n<n').
\]
Thus the intervals of transverse variation at consecutive normal sites
can meet only at an endpoint.

The main difficulty is to choose the translations $m_\gamma$ so that
$\widetilde X$ retains some dependence on $m$. In {\S}\ref{sec:limit}
we do this by varying a prescribed crossing level. We first describe
the resulting transition between two discrete profiles.

\begin{definition}[Transverse transition]\label{def:transition}
A \emph{transverse transition} at $a$ is a solution $X\colon\grid\to\R$
of \eqref{eq:array}, nondecreasing in $m$ for each $n$, for which two
discrete profiles $Q<U$ at $a$ satisfy
\begin{equation}\label{eq:interlace}
 Q_n=\lim_{k\to-\infty}X_{n,k}\le X_{n,m}\le
 \lim_{k\to+\infty}X_{n,k}=U_n\le Q_{n'}
\end{equation}
for all $n,n'\in\Zs$ with $n<n'$ and all $m\in\Z$.
\end{definition}

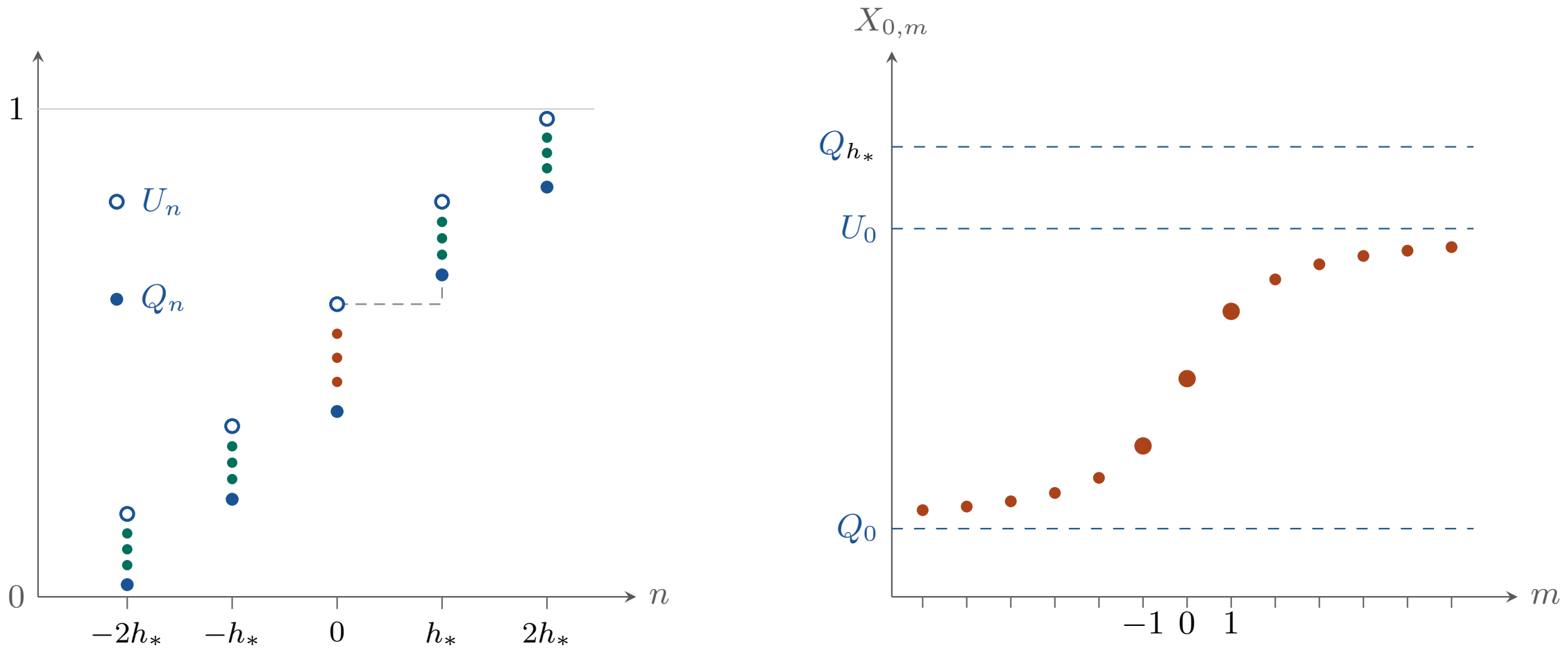
\begin{figure}[t]
\centering
\begin{tikzpicture}[>=stealth,font=\small]
\def\sampleheight#1#2#3{(#1)+((#2)-(#1))*(.5+atan(.85*(#3))/180)}
\begin{scope}[x=1cm,y=4.65cm]
 \draw[coordaxis] (-2.85,0)--(2.85,0) node[right] {$n$};
 \draw[coordaxis] (-2.85,0) node[left] {$0$}--(-2.85,1.12);
 \draw[lattice] (-2.85,1) node[left,black] {$1$}--(2.45,1);
 \foreach \n/\tick in {-2/{-2\hs},-1/{-\hs},0/0,1/{\hs},2/{2\hs}}
    \draw[black!60] (\n,0)--(\n,-.025) node[below,black,font=\footnotesize] {$\tick$};
 \draw[black!50,densely dashed] (0,.60)--(1,.60)--(1,.66);
 \foreach \n/\lo/\hi/\shadecolor in {-2/.025/.17/mlevel,-1/.20/.35/mlevel,
      0/.38/.60/transverse,1/.66/.81/mlevel,2/.84/.98/mlevel}{
   \fill[normal] (\n,\lo) circle (1.75pt);
   \draw[normal,thick,fill=white] (\n,\hi) circle (1.75pt);
   \foreach \m in {-1,0,1}
     \fill[\shadecolor] (\n,{\sampleheight{\lo}{\hi}{\m}}) circle (1.4pt);
 }
 \fill[normal] (-2.1,.61) circle (1.75pt) node[right=3pt] {$Q_n$};
 \draw[normal,thick,fill=white] (-2.1,.81) circle (1.75pt) node[right=3pt] {$U_n$};
\end{scope}
\begin{scope}[shift={(8.1cm,-4.29cm)},x=.42cm,y=13cm]
 \draw[coordaxis] (-6.7,.33)--(7.5,.33) node[right] {$m$};
 \draw[coordaxis] (-6.7,.33)--(-6.7,.73) node[above] {$X_{0,m}$};
 \foreach \height/\level in {.66/{Q_{\hs}},.60/U_0,.38/Q_0}
   \draw[normal,thin,dashed] (-6.7,\height) node[left] {$\level$}--(6.5,\height);
 \foreach \m in {-6,...,6}{
   \draw[black!60] (\m,.33)--(\m,.322);
   \fill[transverse] (\m,{\sampleheight{.38}{.60}{\m}}) circle (1.6pt);
 }
 \foreach \m in {-1,0,1}{
   \fill[transverse] (\m,{\sampleheight{.38}{.60}{\m}}) circle (2.35pt);
   \node[below,inner sep=1pt] at (\m,.322) {$\m$};
 }
\end{scope}
\end{tikzpicture}
\caption{A hypothetical transverse transition with $Q_n<U_n\le Q_{n+\hs}$.
On the left, the three dots between $Q_n$ and $U_n$ show $X_{n,m}$
for $m=-1,0,1$ in increasing order. They are orange at $n=0$ and
green elsewhere. The right panel shows the same three orange dots
in a longer stretch of the sequence $m\mapsto X_{0,m}$.}
\label{fig:transition}
\end{figure}

As we move along the front, the sequence $X_{\cdot,m}$ thus changes
from $Q$ to $U$ (Figure~\ref{fig:transition}).
Taking $n'=n+\hs$ gives $U_n\le Q_{n+\hs}$, so the change is
confined to the interval between $Q$ and its translate by one
lattice spacing. The next proposition shows that
some transverse variation must survive if the gap fails.

\begin{proposition}[Extraction, see {\S}\ref{sec:limit}]\label{prop:extract}
Assume ordered isolation at $A$. If \eqref{eq:oneside} fails,
there is a transverse transition at $A$.
\end{proposition}

The profiles $Q$ and $U$ need not be translates of one another.
Our final proposition excludes a transverse transition even when
$Q_n<U_n<Q_{n+\hs}$ for every $n\in\Zs$.

\begin{proposition}[Exclusion, see {\S}\ref{sec:bend}]\label{prop:exclude}
Assume ordered isolation at $A$. Then there is no transverse
transition at $A$.
\end{proposition}

\begin{proof}[Proof of Theorem~\ref{th:jump}]
Proposition~\ref{prop:order} supplies the hypothesis of
Propositions~\ref{prop:extract} and~\ref{prop:exclude}.
Together they imply \eqref{eq:oneside}. Replacing $\tau$ by
$-\tau$ gives the opposite side. Since $ps-qr=\pm1$,
the map $\gamma\mapsto\sigma(\gamma)$ parametrizes a neighbourhood
of $\sigmaStar$ on the unit circle.
Taking the smaller gap gives the first inequality in \eqref{eq:jump}.
By Proposition~\ref{prop:interval}, $a^-(\sigma)=1-a^+(\sigma)$ gives the second,
and $a^+(\sigma)\ge1/2$ in every direction gives $a^+(\sigmaStar)>1/2$.
Hence $a^-(\sigmaStar)<1/2$.
\end{proof}

\section{Preliminaries}\label{sec:preliminaries}

We collect several useful comparison principles and tail estimates for \eqref{eq:normal}.
These allow us to study solutions near a discrete profile in
{\S}\ref{sec:defect} and~{\S}\ref{sec:maximum} and to identify the limiting
discrete profiles in {\S}\ref{sec:limit}. We conclude with a
subsequence selection lemma used in {\S}\ref{sec:limit} and
Appendix~\ref{sec:interval}.

\subsection{Order and end states}\label{sec:endstates}

A pointwise limit of admissible sequences is nondecreasing, but it may
lose one or both end states. We establish a strong comparison principle
and use it to show that any nonconstant limit solving \eqref{eq:normal}
at $0<a\le1$ is strictly increasing and connects zero to one
as in \eqref{eq:endstates}.

\begin{lemma}[Strong comparison]\label{lem:comparison}
Let $u\le w$ be real solutions of \eqref{eq:normal} at the same
parameter $a$. If $u_n=w_n$ at one site $n$, then $u=w$.
\end{lemma}
\begin{proof}
Subtracting the equations at $n$ gives
$\sum_{\nu\in\E}(w_{n+\nu_1}-u_{n+\nu_1})=0$. Each term is nonnegative,
so equality holds at all neighbours. Since $\sigma_{*,1},\sigma_{*,2}$ generate $\Zs$,
equality propagates to every site.
\end{proof}

\begin{lemma}[End states]\label{lem:ends}
Let $0<a\le1$ and suppose that there exists a nonconstant
nondecreasing solution $u\colon\Zs\to[0,1]$ of \eqref{eq:normal}.
Then $a<1$ and $u$ is a strictly increasing discrete profile at $a$.
\end{lemma}
\begin{proof}
Applying Lemma~\ref{lem:comparison} to $u$ and its translate by $\hs$
gives $u_n<u_{n+\hs}$ for every $n$. Passing to the limit in
\eqref{eq:normal} at either end shows that both limits are roots
of $g(\cdot;a)$.

For $s=|\sigma_{*,\ell}|$ and $N\in\Zs$ with $N>s$, the contributions
from opposite shifts cancel except at the two ends of the interval,
\[
 \sum_{|n|\le N}(u_{n+s}+u_{n-s}-2u_n)
 =\sum_{N-s<n\le N}(u_{n+s}-u_n)
  +\sum_{-N\le n<-N+s}(u_{n-s}-u_n).
\]
Each sum on the right has $s/\hs$ terms, all tending to zero as
$N\to\infty$. Summing \eqref{eq:normal} therefore gives
\[
 \sum_{|n|\le N}g(u_n;a)=-\sum_{|n|\le N}(\D u)_n\longrightarrow0.
\]
If the limits were consecutive distinct roots, strict monotonicity
would place every $u_n$ strictly between them. All summands on the
left would have the same sign, so the absolute value of the sum
would be at least $|g(u_0;a)|>0$. This excludes $a=1$ and leaves
zero and one as the only possible end states.
\end{proof}

\subsection{Estimates on the tails}\label{sec:tails}

The stability of the two end states gives a common estimate for
differences of solutions and for the linearized equation.
Primes on $g$ denote derivatives with respect to the state variable.
For $x,y\in\C$ we use the divided difference
\[
 g[x,y;a]:=
 \begin{cases}
 \dfrac{g(x;a)-g(y;a)}{x-y},&x\ne y,\\[4pt]
 g'(x;a),&x=y.
 \end{cases}
\]
This is a polynomial in $x,y,a$. For distinct real $x,y$ it is the
slope of the line joining $(x,g(x;a))$ and $(y,g(y;a))$.

\begin{lemma}[Divided differences on the tails]\label{lem:sec}
Let $U$ be a discrete profile at $a_0\in(0,1)$. There exist
$\mu_0,\delta_0,N_0>0$ with the following property.
For every $n\in\Zs$ with $|n|>N_0$ and all $a\in\R$ and $x,y\in\C$ satisfying
\[
 \max\{|a-a_0|,|x-U_n|,|y-U_n|\}\le\delta_0,
\]
we have the bound
\begin{equation}\label{eq:sec}
 |1+g[x,y;a]|\le1-\mu_0.
\end{equation}
In particular, $g[x,y;a]\le-\mu_0$ for real $x,y$.
\end{lemma}
\begin{proof}
Set $\mu_0=\tfrac12\min\{a_0,1-a_0\}$. At the two end states we have
\[
 g[0,0;a_0]=-a_0,\qquad g[1,1;a_0]=a_0-1.
\]
Hence $|1+g[j,j;a_0]|\le1-2\mu_0$ for $j=0,1$.
By continuity, choose $\delta_0>0$ so that
\mbox{$|1+g[x,y;a]|\le1-\mu_0$} whenever $\max\{|a-a_0|,|x-j|,|y-j|\}\le2\delta_0$
for the same $j\in\{0,1\}$. Choose $N_0$ so that $|U_n|<\delta_0$
for $n<-N_0$ and $|U_n-1|<\delta_0$ for $n>N_0$. The triangle
inequality gives~\eqref{eq:sec}.
\end{proof}

For $z\in\seqR$ write $m_z:=\inf_n z_n$ and $M_z:=\sup_n z_n$.
We call a sequence $(n_j)$ in $\Zs$ \emph{minimizing} for $z$ if
$z_{n_j}\to m_z$ and \emph{maximizing} if $z_{n_j}\to M_z$.

\begin{lemma}[Bounds for the discrete diffusion operator]\label{lem:extrema}
For every $z\in\seqR$ and $n\in\Zs$ the operator $\D$ in
\eqref{eq:normal} satisfies
\begin{equation}\label{eq:extrema}
 4d(m_z-z_n)\le(\D z)_n\le 4d(M_z-z_n).
\end{equation}
If $(n_j)$ is minimizing and $(k_j)$ is maximizing for $z$, then
\[
 \liminf_{j\to\infty}(\D z)_{n_j}\ge0,\qquad
 \limsup_{j\to\infty}(\D z)_{k_j}\le0.
\]
\end{lemma}
\begin{proof}
Each of the four neighbour values in \eqref{eq:normal} lies between
$m_z$ and $M_z$, which gives \eqref{eq:extrema}. The lower bound
tends to zero along $(n_j)$ and the upper bound along $(k_j)$.
\end{proof}

For $\mathbb K\in\{\R,\C\}$ and a sequence $\alpha\in\seqK$ define
$\mathcal B:=\D+\alpha$ on $\seqK$ by
\[
 (\mathcal B z)_n:=(\D z)_n+\alpha_n z_n.
\]
For $u,w\in\seqK$ we have $F(u;a)-F(w;a)=\mathcal B(u-w)$ with
$\alpha_n=g[u_n,w_n;a]$. Taking $w=u$ in this coefficient gives
$\alpha_n=g'(u_n;a)$ and hence the linearization at $u$.

In both cases \eqref{eq:sec} motivates the following condition on $\alpha$.
For some $\mu>0$ and some finite set $I_0\subset\Zs$ we require
\begin{equation*}\tag{h$\alpha$}\label{hyp:alpha}
 |1+\alpha_n|\le 1-\mu\qquad(n\in\Zs\setminus I_0).
\end{equation*}
To obtain the same bound at every site, we replace $\alpha_n$ by $-1$
for $n\in I_0$. Writing $\widetilde\alpha$ for the modified sequence,
we decompose $\mathcal B$ as
\begin{equation}\label{eq:split}
 \mathcal B=T+M_\alpha,\qquad T:=\D+\widetilde\alpha,\qquad
 (M_\alpha z)_n:=
 \begin{cases}
 (1+\alpha_n)z_n,&n\in I_0,\\
 0,&n\notin I_0.
 \end{cases}
\end{equation}

Under \eqref{hyp:alpha}, comparison extends from $I_0$ to $\Zs$ and
injectivity implies invertibility. Part~\textup{(iii)} gives the
summability needed for the transverse corrections in {\S}\ref{sec:correction}.

\begin{samepage}
\begin{lemma}[Comparison and linear estimates]\label{lem:split}
Suppose $\alpha$ satisfies \eqref{hyp:alpha} and let $\mathcal B=\D+\alpha$.
\begin{enumerate}[label=\textup{(\roman*)},itemsep=2pt]
\item For $\mathbb K=\R$, if $z\in\seqR$ satisfies
\[
 z_n\le0\quad(n\in I_0),\qquad (\mathcal B z)_n\ge0\quad(n\in\Zs\setminus I_0),
\]
then $z_n\le0$ for every $n\in\Zs$.
\item In \eqref{eq:split}, $T$ is invertible on $\seqK$ and
$\operatorname{rank}M_\alpha\le |I_0|$. In particular, if $\mathcal B$ is injective,
then it is invertible.\footnote{As a finite-rank perturbation of the
invertible operator $T$, $\mathcal B$ is Fredholm of index zero.
We did not certify this statement in Lean.}
\item If $z\in\seqK$ and $\mathcal B z\in\seqone{\mathbb K}$, then $z\in\seqone{\mathbb K}$.
\end{enumerate}
\end{lemma}
\end{samepage}
\begin{proof}
For \textup{(i)}, suppose $M_z>0$ and choose $n_j$ with $z_{n_j}\to M_z$.
Eventually $z_{n_j}>0$, so $n_j\notin I_0$ and $\alpha_{n_j}\le-\mu$.
By \eqref{eq:extrema},
\[
 0\le (\mathcal B z)_{n_j}\le 4d(M_z-z_{n_j})-\mu z_{n_j}\longrightarrow -\mu M_z<0.
\]

For \textup{(ii)}, since $|1+\widetilde\alpha_n|\le1-\mu$ for every $n$,
we have $\norm{T+(4d+1)I}\le4d+1-\mu$. Thus $T$ is invertible by a
Neumann series. Every sequence in the range of $M_\alpha$ is supported on
$I_0$, giving the rank bound. If $\mathcal B$ is injective, then so is
$T^{-1}\mathcal B=I+K$ with $K=T^{-1}M_\alpha$. Its restriction to the finite-dimensional
range of $K$ is therefore bijective. For any $y\in\seqK$ we can thus
solve $(I+K)z=Ky$ in this range. Since $(I+K)(y-z)=y$, it follows
that $I+K$ is surjective and hence $\mathcal B$ is invertible.

For \textup{(iii)}, put $f=\mathcal B z$. Set $H_n=|f_n|$
outside $I_0$ and $H_n=(4d+\mu)|z_n|$ on $I_0$. Then $H\in\seqone{\R}$
and $|4d-\alpha_n|\ge4d+\mu$ outside $I_0$, so
\[
 (4d+\mu)|z_n|\le d\sum_{\nu\in\E}|z_{n+\nu_1}|+H_n
\]
everywhere. For any finite $J\subset\Zs$ put
$M_J:=\sup_{l\in\Zs}\sum_{n\in J}|z_{n+l}|$. Summing over $J+l$ and
taking the supremum over $l$ gives $(4d+\mu)M_J\le4dM_J+\norm H_1$.
Since $M_J$ is finite, we obtain
\[
 \sum_{n\in J}|z_n|\le M_J\le\frac{\norm H_1}{\mu}.
\]
Taking the supremum over all finite $J$ gives $z\in\seqone{\mathbb K}$.
\end{proof}

\subsection{Subsolutions at the upper endpoint}\label{sec:subsolutions}

We set out to show that every discrete profile at $A$ has a neighbourhood
in $\seqR$ that contains no subsolution at $A$ with a uniformly positive residual.
Given such a subsolution, we use Perron's method to construct a discrete
profile at some $a>A$, contradicting the definition of $A$.

We formulate Perron's method on the profile domain $I_\sigma$ from
\eqref{eq:profile-domain} for arbitrary directions, since we also use it
in the proof of Proposition~\ref{prop:interval}.
A function $u\colon I_\sigma\to\R$ is a subsolution if $F_\sigma(u;a)\ge0$
and a supersolution if $F_\sigma(u;a)\le0$, with both inequalities
understood pointwise.

\begin{samepage}
\begin{lemma}[Greatest subsolution]\label{lem:perron}
Fix $a\in(0,1)$ and any direction $\sigma\in\sphere$.
Let $W\colon I_\sigma\to[0,1]$ be a nondecreasing supersolution at $a$.
Then there exists a function $u\colon I_\sigma\to[0,1]$ with the following
properties.
\begin{enumerate}[label=\textup{(\roman*)},itemsep=2pt]
\item $u$ is nondecreasing and $u\le W$.
\item $F_\sigma(u;a)=0$.
\item Every subsolution $w$ with $w\le W$ satisfies $w\le u$.
\end{enumerate}
\end{lemma}
\end{samepage}
\begin{proof}
Consider the set of all subsolutions bounded above by $W$,
\begin{equation}\label{eq:subsolutions}
 \mathcal S:=\big\{w\colon I_\sigma\to\R \,\big|\,
 w\le W,\quad F_\sigma(w;a)\ge0\big\}.
\end{equation}
Set $u(\xi):=\sup_{w\in\mathcal S}w(\xi)$. Then \textup{(iii)} holds by
construction and $0\le u\le W$ since $0\in\mathcal S$.

To show that $u\in\mathcal S$, fix $\xi\in I_\sigma$ and choose
$w_j\in\mathcal S$ with $w_j(\xi)\to u(\xi)$. Bounding the four
neighbour values of $w_j$ by those of $u$ gives
\[
 0\le F_\sigma(w_j;a)(\xi)\le
 (\D_\sigma u)(\xi)+4d\big(u(\xi)-w_j(\xi)\big)+g(w_j(\xi);a).
\]
Letting $j\to\infty$ gives $F_\sigma(u;a)(\xi)\ge0$.

If the inequality were strict at some $\xi$, then $u(\xi)<W(\xi)$, since
equality would give $F_\sigma(u;a)(\xi)\le F_\sigma(W;a)(\xi)\le0$.
By continuity we could then increase $u(\xi)$ slightly while keeping
$u\le W$ and the residual positive at $\xi$. At every other point the
residual can only increase. The resulting function would still belong
to $\mathcal S$, contradicting the definition of $u(\xi)$. This proves \textup{(ii)}.

For $h\in I_\sigma$ with $h>0$, we have $W(\cdot-h)\le W$, so
$u(\cdot-h)\in\mathcal S$. Hence $u(\cdot-h)\le u$, proving \textup{(i)}.
\end{proof}

We call $w\in\seqR$ a \emph{uniformly strict subsolution} at $a$ if
$F(w;a)\ge\epsilon\one$ for some $\epsilon>0$, where $\one$ denotes
the constant sequence with value one. To apply Lemma~\ref{lem:perron}
above $A$, we seek a translate of a discrete profile $U$ that dominates
$w$. The next lemma shows that $w$ can exceed $U$ at only finitely many sites.

\begin{lemma}[Bounds for uniformly strict subsolutions]\label{lem:strict-tail}
Let $U$ be a discrete profile at $a_0\in(0,1)$ and take $\delta_0$
from Lemma~\ref{lem:sec}. If $w$ is a uniformly strict subsolution
at $a_0$ with $\norm{w-U}_\infty\le\delta_0$, then
\[
 \sup_{n\in\Zs}w_n<1,\qquad
 w_n\le U_n\quad\text{for all but finitely many }n\in\Zs.
\]
\end{lemma}
\begin{proof}
Fix $\epsilon>0$ with $F(w;a_0)\ge\epsilon\one$ and choose $n_j$
with $w_{n_j}\to M_w$.
By Lemma~\ref{lem:extrema} and continuity of $g$,
$\epsilon\le\limsup_j F(w;a_0)_{n_j}\le g(M_w;a_0)$.
Thus $M_w<1$ since $g(x;a_0)\le0$ for $x\ge1$.

Put $z=w-U$ and $J=[-N_0,N_0]\cap\Zs$ with $N_0$ from
Lemma~\ref{lem:sec}. If $n\notin J$ and $z_n>0$, then \eqref{eq:sec} gives
\[
 (\D z)_n=F(w;a_0)_n-g[w_n,U_n;a_0]z_n\ge\epsilon.
\]
For some $\nu\in\E$ we therefore have
$z_{n+\nu_1}\ge z_n+\epsilon/(4d)$. Repeating this step must bring us
into $J$ within $4d\norm z_\infty/\epsilon$ steps, since $z$ is
bounded. Each step has length at most one, so only
finitely many sites have $w_n>U_n$.
\end{proof}

\begin{lemma}[Exclusion of uniformly strict subsolutions]\label{lem:margin}
Let $U$ be a discrete profile at $A$. There exists $\delta>0$ such
that no uniformly strict subsolution $w$ at $A$ satisfies
$\norm{w-U}_\infty<\delta$.
\end{lemma}
\begin{proof}
Take $a_0=A$ in Lemma~\ref{lem:sec} and fix $0<\delta<\min\{\delta_0,U_0\}$.
Suppose $\norm{w-U}_\infty<\delta$ and $F(w;A)\ge\epsilon\one$
for some $\epsilon>0$. By Lemma~\ref{lem:strict-tail}, $M_w<1$ and
$w_n>U_n$ at only finitely many sites. Since $U_n\to1$ as $n\to+\infty$,
we can choose $k\in\Zs$ with $k\ge0$ so that $W_n:=U_{n+k}\ge w_n$
at these sites. Monotonicity of $U$ gives $W\ge U$, so $W\ge w$ everywhere.

For any bounded sequence $v$ we have
$F(v;a)=F(v;A)-(a-A)v(1-v)$. Choose $A<a<1$ with $a-A<4\epsilon$.
Since $w_n(1-w_n)\le1/4$, we have $F(w;a)\ge0$, while
$F(W;a)\le0$ since $0\le W\le1$.
Lemma~\ref{lem:perron} with $\sigma=\sigmaStar$ gives a nondecreasing solution $w\le u\le W$
with $0\le u\le1$. Its left limit is zero and $u_0\ge w_0>0$.
Lemma~\ref{lem:ends} gives a discrete profile at $a>A$, a contradiction.
\end{proof}

\subsection{Real solutions near a discrete profile}\label{sec:nearby}

Let $U$ be a discrete profile at $a_0\in(0,1)$. We first show that
two solutions at the same parameter inherit their strict order on the
tails from a finite interval, provided both tails stay close to those of $U$.

\begin{lemma}[Order from a finite interval]\label{lem:finiteorder}
Let $U$ be a discrete profile at $a_0\in(0,1)$.
Take $\mu_0,\delta_0,N_0$ from Lemma~\ref{lem:sec} and put
$J=[-N,N]\cap\Zs$ with $N\ge N_0$. Suppose $u,w\in\seqR$
solve \eqref{eq:normal} at the same parameter $a$ and satisfy
\[
 \max\{|a-a_0|,|u_n-U_n|,|w_n-U_n|\}\le\delta_0\qquad(n\notin J).
\]
If $u<w$ on $J$, then $u<w$ on $\Zs$.
\end{lemma}
\begin{proof}
Put $z=u-w$. Subtracting the two equations gives
\[
 0=(\D z)_n+g(u_n;a)-g(w_n;a)
   =(\D z)_n+\alpha_n z_n,\qquad \alpha_n:=g[u_n,w_n;a].
\]
By \eqref{eq:sec}, $\alpha$ satisfies \eqref{hyp:alpha} with $\mu=\mu_0$ and $I_0=J$.
Since $z<0$ on $J$, Lemma~\ref{lem:split}\textup{(i)} gives $z\le0$
everywhere. Equality at any site would give $u=w$ by
Lemma~\ref{lem:comparison}, contradicting strict order on $J$.
\end{proof}

The increments $U_{n+\hs}-U_n$ tend to zero on both tails but have a
positive minimum on each finite interval. Uniform closeness to $U$
therefore ensures $u_n<u_{n+\hs}$ on a fixed finite interval.
Lemma~\ref{lem:finiteorder} extends this inequality to the tails.
At $a=a_0$ we can also compare $u$ directly with $U$.

\begin{lemma}[Nearby solutions and their order]\label{lem:nearby}
Let $U$ be a discrete profile at $a_0\in(0,1)$. There exist $\delta>0$
and a finite interval $J$ containing zero so that every $u\in\seqR$
that satisfies
\[
 F(u;a)=0,\qquad \max\{|a-a_0|,\norm{u-U}_\infty\}<\delta
\]
is a discrete profile at $a$. If also $a=a_0$ and $u<U$ on $J$,
then $u<U$ on $\Zs$.
\end{lemma}
\begin{proof}
With the constants of Lemma~\ref{lem:sec}, choose $N\ge N_0$ so that
$U_{n+\hs}-U_n<\delta_0/2$ outside $J=[-N,N]\cap\Zs$. By the strict
increase of $U$ from Lemma~\ref{lem:ends}, we can choose
\[
 0<\delta<\min\Big\{a_0,1-a_0,\tfrac12\delta_0,
                    \tfrac12\min_{n\in J}(U_{n+\hs}-U_n)\Big\}.
\]
Let $u$ satisfy the stated conditions. Its translate
$w_n=u_{n+\hs}$ solves the same equation. On $J$ we have
$w_n-u_n\ge U_{n+\hs}-U_n-2\delta>0$, while for $n\notin J$ we have
\[
 |w_n-U_n|\le |u_{n+\hs}-U_{n+\hs}|+U_{n+\hs}-U_n<\delta_0.
\]
Lemma~\ref{lem:finiteorder} gives $u_n<u_{n+\hs}$ for every $n$.
Applying Lemma~\ref{lem:extrema} along minimizing and maximizing sequences
gives $g(m_u;a)\le0$ and $g(M_u;a)\ge0$. Since $g(x;a)>0$ for $x<0$
and $g(x;a)<0$ for $x>1$, we have $0\le u\le1$. Lemma~\ref{lem:ends}
now gives a discrete profile. If $a=a_0$ and $u<U$ on $J$, a second
application of Lemma~\ref{lem:finiteorder} with $w=U$ gives $u<U$ on $\Zs$.
\end{proof}

\subsection{Pointwise limits of monotone functions}\label{sec:selection}

In {\S}\ref{sec:limit} we compare tilted fronts translated to
different crossing levels. We need a single subsequence along which
the values at every lattice site converge for every level. The same
selection argument applies to the profiles in Appendix~\ref{sec:interval}.

\begin{lemma}[A common subsequence]\label{lem:selection}
Let $\mathcal I$ be countable and let $I\subseteq\R$ be an open interval.
For each $i\in \mathcal I$ let $(f_{j,i})_{j\ge0}$ be a sequence of
nondecreasing functions from $I$ to $[0,1]$. There is a subsequence
$(j_k)$ such that $f_{j_k,i}(l)$ converges for every $i\in \mathcal I$
and every $l\in I$.
\end{lemma}
\begin{proof}
List the pairs $(i,r)\in \mathcal I\times(I\cap\mathbb Q)$. For each pair
in turn, take a further subsequence along which $f_{j,i}(r)$
converges. Taking the $k$-th index of the $k$-th subsequence gives
indices $s_k$ for which all the limits
\[
 b_i(r):=\lim_{k\to\infty}f_{s_k,i}(r)
 \qquad(i\in \mathcal I,\ r\in I\cap\mathbb Q)
\]
exist. Fix $i\in \mathcal I$. For each irrational $l\in I$, monotonicity gives
\[
 \sup_{r<l} b_i(r)\le\liminf_k f_{s_k,i}(l)
 \le\limsup_k f_{s_k,i}(l)\le\inf_{r>l} b_i(r),
\]
where $r$ ranges over $I\cap\mathbb Q$. If the outer bounds agree,
we have convergence. Otherwise the open interval between them
contains a rational number. For this fixed $i$, these intervals are
disjoint for distinct $l$, so only countably many levels remain.
Since $\mathcal I$ is countable, a second diagonal selection from $(s_k)$
gives convergence at all remaining pairs $(i,l)$.
\end{proof}

\section{The local curve and its scalar defect}\label{sec:defect}

Fix a discrete profile $U$ at $A$. We construct a holomorphic curve
$t\mapsto V(t)$ through $U$ along which the discrete profile equation
\eqref{eq:normal} holds at every site except possibly $n=0$.
The residual at this site is a scalar function $b(t)$, which we
call the \emph{defect}. In {\S}\ref{sec:maximum} we use the
complex zeros of $b$ to study isolation. In {\S}\ref{sec:bend}
we use its sign for real $t$ to construct supersolutions.

In {\S}\ref{sec:defect}--{\S}\ref{sec:maximum}, we work with holomorphic maps
between $\C$, $\C^n$ and $\seqC$. We use the absolute value on $\C$
and the supremum norm on the other two spaces. We write $B_r(u)$ and
$\overline B_r(u)$ for the open and closed balls of radius $r$ centred at $u$.

Let $X,Y$ be any two of these spaces and let $O\subset X$ be open.
A map $G\colon O\to Y$ is \emph{holomorphic} if at each $u\in O$ there
is a bounded complex-linear map $G'(u)\colon X\to Y$ such that
\[
 \norm{G(u+h)-G(u)-G'(u)h}_Y=o(\norm h_X)
 \qquad(\norm h_X\to0).
\]
For $X=\C$ we identify $G'(u)$ with its value at $1$.
A \emph{biholomorphic} map is a holomorphic bijection between open
sets whose inverse is also holomorphic.

To see why we modify the equation at site zero, consider the
linearization of \eqref{eq:normal}. For $u\in\seqK$ with
$\mathbb K=\R$ or $\C$, it is given by
\begin{equation}\label{eq:linearization}
 \mathcal L(u;a):=D_uF(u;a)=\D+g'(u;a),\qquad
 [\mathcal L(u;a)z]_n=(\D z)_n+g'(u_n;a)z_n.
\end{equation}
At the fixed profile $U$ we write $L:=\mathcal L(U;A)$.
As we show in {\S}\ref{sec:linear}, the kernel of $L$ is spanned
by a strictly positive sequence $v$,
which we normalize by $v_0=1$. Along $U+tv$ the value at zero then changes
by $t$, while $Lv=0$ gives $F(U+tv;A)=O(t^2)$. To detect this variation
to first order, we subtract $u_0$ from the equation at zero.
With $e^{(0)}$ the unit sequence at zero, we set
\[
 \Pi u:=u_0e^{(0)},\qquad
 \mathcal G\colon\seqC\to\seqC,\qquad
 \mathcal G(u):=F(u;A)-\Pi u .
\]
Pointwise multiplication on $\seqC$ is continuous since
$\norm{uw}_\infty\le\norm u_\infty\norm w_\infty$. Hence the cubic
map $u\mapsto g(u;A)$ is holomorphic, and so is $\mathcal G$ since
$\D$ and $\Pi$ are bounded and complex-linear.

Since $\Pi v=e^{(0)}$, we obtain
\[
 \mathcal G(U+tv)=\mathcal G(U)-t e^{(0)}+O(t^2).
\]
Thus $\mathcal G'(U)$ maps $v$ to $-e^{(0)}$, which we show lies
outside the range of $L$. This makes $\mathcal G'(U)$ invertible.
Applying the local inverse to $\mathcal G(U)-t e^{(0)}$ then gives
$V(t)=U+tv+O(t^2)$.

In {\S}\ref{sec:correction} we will also use $\mathcal G'(V(t))^{-1}$
to construct the transverse corrections. Differentiating the equation
for $V(t)$ gives $V'(t)=-\mathcal G'(V(t))^{-1}e^{(0)}$. We show that
this inverse preserves absolute summability so that we can pair $V'(t)$
with bounded sequences.

\begin{proposition}[The modified equation, see {\S}\ref{sec:linear}]\label{prop:family}
Let $U$ be a discrete profile at $A$. There exist $0<r<R$ with the
following properties.
\begin{enumerate}[label=\textup{(\roman*)},itemsep=2pt]
\item $\mathcal G$ maps $B_R(U)$ biholomorphically onto an open set
containing $B_r(\mathcal G(U))$. For each $u\in B_R(U)$,
$\mathcal G'(u)^{-1}$ maps $\seqone{\C}$ into itself.
\item For $t\in\C$ with $|t|<r$, the equation
\begin{equation}\label{eq:gauge}
 \mathcal G(u)=\mathcal G(U)-t e^{(0)}
\end{equation}
has a unique solution $u=V(t)$ in $B_R(U)$. The map $V$ is
holomorphic, is real for real $t$ and satisfies $V(0)=U$.
\item The tangent $v=V'(0)\in\seqone{\R}$ satisfies
\[
 Lv=0,\qquad v_0=1,\qquad v_n>0\quad(n\in\Zs).
\]
On $\seqK$ we have $\ker L=\operatorname{span}_{\mathbb K}\{v\}$
for $\mathbb K=\R$ or $\C$.
\end{enumerate}
\end{proposition}

By \eqref{eq:gauge}, the value of the correction $V(t)-(U+tv)$ at
site zero is exactly the defect $b(t)$. In particular, we have
$b(t)=O(t^2)$. We do not assume that its quadratic coefficient is nonzero.

\begin{proposition}[Reduction to a scalar equation, see {\S}\ref{sec:linear}]\label{prop:defect}
Let $U$ be a discrete profile at $A$ and let $V$ and $r$ be as in
Proposition~\ref{prop:family}\textup{(ii)}. For $|t|<r$ we have
\begin{equation}\label{eq:family}
 F(V(t);A)=b(t)e^{(0)},\qquad b(t):=V_0(t)-U_0-t .
\end{equation}
Every solution $u\in B_r(U)$ of $F(u;A)=0$ is of the form $V(t)$
with $t=u_0-U_0$ and $b(t)=0$. If $U$ is not $\C$-isolated,
then $b$ vanishes identically on $|t|<r$.
\end{proposition}

The first two propositions hold for every discrete profile at $A$.
Under ordered isolation we can also determine the sign of $b$
on both sides of zero.

\begin{proposition}[Sign of the defect, see {\S}\ref{sec:sign}]\label{prop:sign}
Assume ordered isolation at $A$. Let $U$ be a discrete profile at $A$
and let $b$ be its defect from Proposition~\ref{prop:defect}.
Then $b(t)<0$ for all sufficiently small real $t\ne0$.
\end{proposition}

Since $b$ is analytic and $b(0)=0$, Proposition~\ref{prop:sign} implies
$b(t)=-\beta_{2k}t^{2k}+O(t^{2k+1})$ for some integer $k\ge1$
and $\beta_{2k}>0$. The construction in {\S}\ref{sec:correction} uses
only the sign of $b$ and thus also covers $k>1$.

\subsection{The local curve and the scalar reduction}\label{sec:linear}

To prove Proposition~\ref{prop:family}, we show that $\mathcal G'(U)$
is invertible and identify the tangent $V'(0)$. We first use
Lemma~\ref{lem:nearby} to continue discrete profiles
whenever the linearization is invertible.

\begin{lemma}[Continuation in the parameter]\label{lem:continue}
Let $a_0\in(0,1)$ and let $U\in\seqR$ solve \mbox{$F(U;a_0)=0$}.
Suppose that $\mathcal L(U;a_0)$ is invertible on $\seqR$.
Then there exist $r>0$ and a continuous map
$u\colon(a_0-r,a_0+r)\to\seqR$ such that
\[
 u(a_0)=U,\qquad F(u(a);a)=0\quad (|a-a_0|<r).
\]
If $U$ is a discrete profile at $a_0$, then $u(a)$ is a discrete profile
at $a$ for every $|a-a_0|<r$.
\end{lemma}
\begin{proof}
On $\seqR\times\R$ consider the polynomial map
$\Psi(w;a):=(F(w;a),a)$. Its derivative at $(U,a_0)$ is
\[
 (z,h)\longmapsto\big(\mathcal L(U;a_0)z-hU(1-U),h\big).
\]
Given $(f,h)$, we recover $z=\mathcal L(U;a_0)^{-1}(f+hU(1-U))$,
so the derivative is invertible. The inverse function theorem
gives a continuous local inverse near $\Psi(U;a_0)=(0,a_0)$.
For $a$ close to $a_0$ write $\Psi^{-1}(0;a)=(u(a),a)$.
Then $u(a_0)=U$ and $F(u(a);a)=0$.

If $U$ is a discrete profile, take $\delta$ from Lemma~\ref{lem:nearby}.
By continuity we can choose $0<r<\delta$ so that
$\norm{u(a)-U}_\infty<\delta$ whenever $|a-a_0|<r$.
Thus $u(a)$ is a discrete profile throughout this interval.
\end{proof}

\begin{lemma}[Nontrivial kernel]\label{lem:kernel}
Let $U$ be a discrete profile at $A$. Then the linearization $L$
from \eqref{eq:linearization} has a nontrivial kernel on $\seqR$.
\end{lemma}
\begin{proof}
Suppose $L$ is injective. As $n\to-\infty$ and $n\to+\infty$,
$g'(U_n;A)$ tends to $-A$ and $A-1$, respectively. Both limits
lie in $(-1,0)$, so Lemma~\ref{lem:split}\textup{(ii)} gives invertibility of $L$.
Lemma~\ref{lem:continue} with $a_0=A$ then gives a discrete profile
at every $a\in(A,A+r)$ for some $r>0$,
contradicting the maximality of $A$.
\end{proof}

The maximality of $A$ also restricts the range of $L$. If $Lz\ge0$
with strict inequality at some site, we can spread this positivity
over a finite interval and then use the stability of the end states to
obtain a uniformly strict subsolution near $U$.

\begin{lemma}[Nonnegative elements in the range]\label{lem:range}
Let $U$ be a discrete profile at $A$.
If $z\in\seqR$ satisfies $Lz\ge0$, then $Lz=0$.
\end{lemma}
\begin{proof}
Suppose $Lz\ge0$ with $(Lz)_{n_0}>0$. By Lemma~\ref{lem:sec}, we can
choose a finite interval $J\subset\Zs$ containing $n_0$ and a number
$\mu>0$ such that $g'(U_n;A)\le-\mu$ for $n\notin J$.
Set $L_C:=L+CI$ with $C\ge4d+\norm{g'(U;A)}_\infty$, so that
$L_C$ has nonnegative entries.
Each shift in $\{\pm\sigma_{*,1},\pm\sigma_{*,2}\}$ contributes with
coefficient $d>0$, so $(L_C^jLz)_n>0$ whenever $n$ can be reached
from $n_0$ in $j$ such steps.

Since these shifts generate $\Zs$ and $J$ is finite, we can choose $k$
so that every site of $J$ is reachable in at most $k$ steps. As $L_C$
commutes with $L$, the sequence $y:=\sum_{j=0}^k L_C^jz$ satisfies
\[
 Ly=\sum_{j=0}^k L_C^jLz\ge0,\qquad (Ly)_n>0\quad(n\in J).
\]
Put $h=y-\eta\one$. Since $L\one=g'(U;A)$, we have
$(Lh)_n\ge\mu\eta$ for $n\notin J$, while $(Lh)_n>0$ for $n\in J$
provided $\eta>0$ is sufficiently small. Hence $\mu_h:=\inf_n(Lh)_n>0$.
A Taylor expansion in the sup norm gives
\[
 F(U+th;A)=tLh+O(t^2)\ge\tfrac12t\mu_h\one
\]
for all sufficiently small $t>0$, contrary to Lemma~\ref{lem:margin}.
\end{proof}

We apply Lemma~\ref{lem:range} to the absolute value of a real null
vector. We will see that a null vector that vanishes at one site
vanishes everywhere, so its value at zero determines it uniquely.

\begin{lemma}[Positivity and simplicity]\label{lem:simple}
Let $U$ be a discrete profile at $A$. The kernel of $L$ on $\seqR$
is spanned by a strictly positive $v\in\seqone{\R}$ with $v_0=1$.
\end{lemma}
\begin{proof}
Let $z$ be a real null vector. Since $|z|\ge\pm z$ and equality
holds at $n$ for one of the two signs, we have
$(L|z|)_n\ge\pm(Lz)_n=0$ for that sign. Thus $L|z|=0$ by
Lemma~\ref{lem:range}. If $z_n=0$ at some site $n$, then
\[
 0=(L|z|)_n=d\sum_{\nu\in\E}|z_{n+\nu_1}|.
\]
Every summand is nonnegative, so $z_{n+\nu_1}=0$ for every $\nu\in\E$.
The normal shifts generate $\Zs$, so repeating the argument gives $z=0$.

Take a nonzero real null vector $z$ from Lemma~\ref{lem:kernel}
and put $v=|z|/|z_0|$.
Then $v>0$ and $v_0=1$. For any real null vector $w$, the null vector
$w-w_0v$ vanishes at zero and hence everywhere.

Finally, \eqref{eq:sec} with $x=y=U_n$ and $a=a_0=A$ gives
$|1+g'(U_n;A)|\le1-\mu_0$ for large $|n|$. Since $Lv=0$,
Lemma~\ref{lem:split}\textup{(iii)} gives $v\in\seqone{\R}$.
\end{proof}

Lemma~\ref{lem:range} rules out $Lz=e^{(0)}$,
since $e^{(0)}$ is nonnegative and nonzero. Thus $(L-\Pi)v=-e^{(0)}$
lies outside the range of $L$, as claimed at the start of this section.

\begin{lemma}[Invertibility after modification at one site]\label{lem:modified}
Let $U$ be a discrete profile at $A$.
Then $L-\Pi$ is invertible on both $\seqR$ and $\seqC$.
\end{lemma}
\begin{proof}
Suppose $(L-\Pi)w=0$ with $w\in\seqR$. Then $Lw=w_0e^{(0)}$.
Since $e^{(0)}$ lies outside the range of $L$, we have $w_0=0$.
Hence $Lw=0$ and Lemma~\ref{lem:simple} gives $w=w_0v=0$.
Applying this to real and imaginary parts gives injectivity over $\C$ as well.

Write $L-\Pi=\D+\beta$ with $\beta_n=g'(U_n;A)-e^{(0)}_n$.
Only the coefficient at zero has changed, so $\beta_n$ still tends
to $-A$ and $A-1$ at the two ends. Both limits lie in $(-1,0)$,
so Lemma~\ref{lem:split}\textup{(ii)} gives invertibility on both spaces.
\end{proof}

\begin{proof}[Proof of Proposition~\ref{prop:family}]
Since $\mathcal G'(U)=L-\Pi$ is invertible by Lemma~\ref{lem:modified},
the analytic inverse function theorem gives a ball $B_R(U)$ on which
$\mathcal G$ has a holomorphic inverse on its open image. Take
$R\le\delta_0$ with $\delta_0$ as in Lemma~\ref{lem:sec} at $a_0=A$. For each $u$ in
this ball, $\mathcal G'(u)=\mathcal L(u;A)-\Pi$ is invertible, and
\eqref{eq:sec} with $x=y=u_n$ gives $|1+g'(u_n;A)|\le1-\mu_0$ off
$[-N_0,N_0]$. Since $\Pi$ changes only the coefficient at zero,
Lemma~\ref{lem:split}\textup{(iii)} shows that $\mathcal G'(u)^{-1}$
maps $\seqone{\C}$ into itself.

Choose $0<r<R$ so that the image contains $B_r(\mathcal G(U))$. Then
$V(t)=\mathcal G^{-1}(\mathcal G(U)-t e^{(0)})$ and $V(0)=U$.
For real $t$, $\overline{V(t)}$ solves the same equation in $B_R(U)$,
so uniqueness gives $\overline{V(t)}=V(t)$. Differentiating
\eqref{eq:gauge} at zero gives
\[
 (L-\Pi)V'(0)=-e^{(0)}=(L-\Pi)v,
\]
where $v$ is the normalized null vector of Lemma~\ref{lem:simple}.
Hence $V'(0)=v$, with the claimed positivity and summability.
Lemma~\ref{lem:simple} gives the kernel identity over $\R$.
Applying it to the real and imaginary parts of a complex null vector
gives the identity over $\C$.
\end{proof}

\begin{proof}[Proof of Proposition~\ref{prop:defect}]
Adding $\Pi V(t)$ to both sides of \eqref{eq:gauge} gives
\eqref{eq:family}. Conversely, if $F(u;A)=0$ and $\norm{u-U}_\infty<r$,
then $\mathcal G(u)=-u_0e^{(0)}$. Hence $u$ solves \eqref{eq:gauge}
with $t=u_0-U_0$ and $|t|<r$. Uniqueness gives $u=V(t)$, so $b(t)=0$.
If $U$ is not $\C$-isolated, distinct solutions converging to $U$
yield distinct zeros of $b$ converging to zero. The identity theorem
for the holomorphic function $b$ gives the conclusion.
\end{proof}

\subsection{The sign of the defect}\label{sec:sign}

To prove Proposition~\ref{prop:sign}, fix a discrete profile $U$ at $A$
and let $V,b$ be as in Proposition~\ref{prop:defect}. We first use
the maximality of $A$ to prove nonpositivity. We then use ordered
isolation to exclude further zeros near $t=0$.

If $b(t)>0$, then $F(V(t);A)$ is positive at site zero but vanishes
at every other site. By perturbing the right-hand side of
\eqref{eq:gauge} by a small positive constant, we can make the residual
uniformly positive at all other sites while retaining positivity at zero.
This would contradict Lemma~\ref{lem:margin}.

\begin{lemma}[Nonpositivity of the defect]\label{lem:nonpos}
For all sufficiently small real $t$ we have $b(t)\le0$.
\end{lemma}
\begin{proof}
Choose $t$ so small that $\norm{V(t)-U}_\infty<\delta/2$, with
$\delta$ from Lemma~\ref{lem:margin}. Suppose $b(t)>0$.
By Proposition~\ref{prop:family}\textup{(i)}, the local inverse of $\mathcal G$
near $\mathcal G(U)$ maps real sequences to real sequences by uniqueness.
We can thus solve
$\mathcal G(w)=\mathcal G(V(t))+\eta\one$ for small $\eta>0$.
By \eqref{eq:family},
\[
 F(w;A)=\eta\one+\big[b(t)+w_0-V_0(t)\big]e^{(0)} .
\]
As $\eta\downarrow0$, $w\to V(t)$ in the sup norm. Hence for small
$\eta>0$ the bracket is positive and $\norm{w-U}_\infty<\delta$.
This gives $F(w;A)\ge\eta\one$, contrary to Lemma~\ref{lem:margin}.
\end{proof}

Ordered isolation concerns discrete profiles below $U$. It is therefore useful
to consider zeros of $b$ on the negative side of the parameter interval.

\begin{lemma}[Order at negative parameters]\label{lem:negativezero}
If $t<0$ is sufficiently close to zero and $b(t)=0$, then $V(t)$
is a discrete profile at $A$ with $V(t)<U$.
\end{lemma}
\begin{proof}
Take $J,\delta$ from Lemma~\ref{lem:nearby} at $a_0=A$.
Since $V(0)=U$ and $V'_n(0)>0$ on the finite interval $J$, for
all sufficiently small negative $t$ we have $V(t)<U$ on $J$ and
$\norm{V(t)-U}_\infty<\delta$. If $b(t)=0$, then
\eqref{eq:family} gives $F(V(t);A)=0$. Both conclusions now
follow from Lemma~\ref{lem:nearby}.
\end{proof}

\begin{proof}[Proof of Proposition~\ref{prop:sign}]
By Lemma~\ref{lem:nonpos} it suffices to exclude nonzero real zeros
of $b$ accumulating at zero. Such an accumulation would give
$b\equiv0$ near zero by analyticity. Lemma~\ref{lem:negativezero}
would then give discrete profiles $V(t)<U$ converging to $U$ in the sup norm
as $t\uparrow0$, contradicting ordered isolation.
\end{proof}

\section{Isolation at the upper endpoint}\label{sec:maximum}

To prove Proposition~\ref{prop:order}, fix a discrete profile $U$ at $A$
and consider the set of bounded complex solutions
\begin{equation}\label{eq:solutions}
 \mathcal Z:=\{u\in\seqC:F(u;A)=0\}.
\end{equation}
By Definition~\ref{def:isolation}\textup{(i)}, $\C$-isolation of $U$ means that
$U$ is an isolated point of $\mathcal Z$. We must therefore show that
$B_\eta(U)\cap\mathcal Z=\{U\}$ for some $\eta>0$.
If this fails, Propositions~\ref{prop:family} and~\ref{prop:defect}
give $b\equiv0$ and hence $V(t)\in\mathcal Z$ for all $|t|<r$.

We then construct a compact set $K\subset\mathcal Z$ containing
$U=V(0)$ and $V(\Omega)$, where $\Omega$ is a small disk centred at
$i\beta$ with $\beta>0$. We choose a holomorphic polynomial $P$ with
$P(U)=0$ and $\operatorname{Re}P>0$ on $V(\Omega)$, so $0\notin\Omega$.
Yet $\operatorname{Re}P\le0$ on the relative boundary of $K$, and
the maximum principle below extends this bound to $V(\Omega)$,
giving a contradiction.

\begin{samepage}
To make these notions precise, we first consider an arbitrary set
$K\subset\mathcal Z$. We take both the interior and the boundary of $K$
relative to $\mathcal Z$.
A point $u\in K$ is an interior point if every $w\in\mathcal Z$
sufficiently close to $u$ lies in $K$.
A point $u\in\mathcal Z$ belongs to the relative
boundary $\partial_{\mathcal Z}K$ if every neighbourhood of $u$ meets
both $K$ and $\mathcal Z\setminus K$. For compact $K$, this boundary
consists precisely of the points of $K$ that are not interior points.\par
\end{samepage}

A bound on $\partial_{\mathcal Z}K$ need not extend to all of $K$.
For example, if $u$ is isolated in $\mathcal Z$, the singleton
$K=\{u\}$ is open in $\mathcal Z$ and has empty relative boundary.
We circumvent this issue by restricting the conclusion of the maximum
principle to disks of solutions in $K$, since no such disk can contain
an isolated point of $\mathcal Z$.

\begin{definition}[Disks in the solution set]\label{def:disk}
Let $K\subset\mathcal Z$. A \emph{disk in $K$} is a set of the form
$\Phi(\Omega)\subset K$, where $\Omega\subset\C$ is an open disk
and $\Phi\colon\Omega\to\seqC$ is injective and holomorphic.\footnote{A disk has the
smallest positive complex dimension. Even when several local complex
coordinates are available, varying just one suffices to rule out a
strict interior maximum of the modulus of a holomorphic function.}
\end{definition}

For a finite set $J\subset\Zs$ write $\pi_J u:=(u_n)_{n\in J}$.
The restriction map $\pi_J$ is
\emph{injective on $K$} if any two sequences in $K$ that agree on
$J$ agree everywhere.

\begin{proposition}[Maximum principle, see {\S}\ref{sec:peak}]\label{prop:maximum}
Let $K\subset\mathcal Z$ be compact and suppose that $\pi_J$ is
injective on $K$ for some finite $J\subset\Zs$. Assume that for each $u\in K$
the linearization $\mathcal L(u;A)$ is the sum of an invertible operator
and a finite-rank operator.
If $P\colon\seqC\to\C$ is holomorphic and
$\operatorname{Re}P\le0$ on $\partial_{\mathcal Z}K$, then
$\operatorname{Re}P\le0$ on every disk in $K$.
\end{proposition}

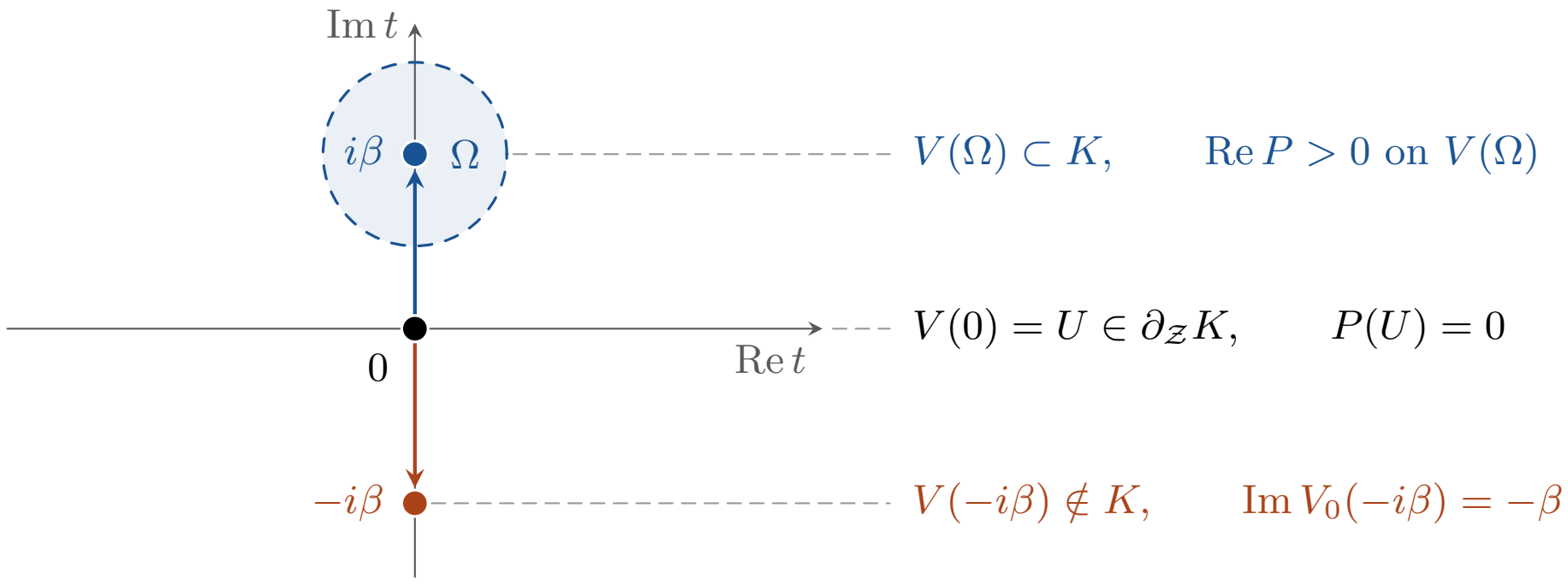
\begin{figure}[t]
\centering
\begin{tikzpicture}[>=stealth,font=\small,line cap=round]
\tikzset{parameter/.style={circle,inner sep=0pt,minimum size=5.8pt,
  draw=white,semithick,fill=#1},
  guide/.style={densely dashed,thin,black!40}}
\fill[normal!9] (0,1.35) circle (.71);
\draw[->,black!65] (-3.15,0)--(3.15,0) node[below left] {$\operatorname{Re}t$};
\draw[->,black!65] (0,-1.92)--(0,2.36) node[left] {$\im t$};
\draw[normal,dashed,semithick] (0,1.35) circle (.71);
\node[normal] at (.39,1.35) {$\Omega$};
\draw[->,normal,thick] (0,.09)--(0,1.23);
\draw[->,transverse,thick] (0,-.09)--(0,-1.23);
\node[parameter=normal,label={[normal]left:$i\beta$}] at (0,1.35) {};
\node[parameter=black,label=below left:$0$] at (0,0) {};
\node[parameter=transverse,label={[transverse]left:$-i\beta$}] at (0,-1.35) {};
\draw[guide] (.76,1.35)--(3.67,1.35);
\draw[guide] (3.23,0)--(3.67,0);
\draw[guide] (.13,-1.35)--(3.67,-1.35);
\node[right,normal] at (3.72,1.35) {$V(\Omega)\subset K,\qquad
  \operatorname{Re}P>0\ \text{on }V(\Omega)$};
\node[right] at (3.72,0) {$V(0)=U\in\partial_{\mathcal Z}K,\qquad P(U)=0$};
\node[right,transverse] at (3.72,-1.35) {$V(-i\beta)\notin K,\qquad
  \im V_0(-i\beta)=-\beta$};
\end{tikzpicture}
\caption{Choosing the disk $\Omega$ in the complex $t$-plane for
Proposition~\ref{prop:interior}\textup{(ii)}, with $K=K_J(U,\delta)$.
The derivative of $\operatorname{Re}P(V(i\beta))$ at $\beta=0$ is positive.
For small $\beta>0$ we can therefore choose a disk $\Omega$ centred at
$i\beta$ such that $V(\Omega)$ lies in the relative interior of $K$
and $\operatorname{Re}P>0$ on $V(\Omega)$.}
\label{fig:parameter-disk}
\end{figure}

To apply Proposition~\ref{prop:maximum}, we need a compact set of
solutions on which finitely many coordinates determine both tails.
We control the tails by keeping them close to those of $U$.
Since $V'(0)>0$, we follow the curve in the direction $t=i\beta$
with $\beta>0$ and require all imaginary parts to be nonnegative.
For $\delta>0$ and $J=[-N,N]\cap\Zs$ we put
\begin{equation}\label{eq:box}
 K_J(U,\delta):=\{u\in\mathcal Z:\im u_n\ge0\ (n\in\Zs),\quad
                    |u_n-U_n|\le\delta\ (n\notin J)\}.
\end{equation}
Suppose $b\equiv0$. Since $V_0(t)=U_0+t$ by \eqref{eq:family},
we have $V(-i\beta)\notin K_J(U,\delta)$ for $0<\beta<r$.
These solutions converge to $U=V(0)\in K_J(U,\delta)$ as $\beta\downarrow0$,
so $U$ lies on the relative boundary. For small $\delta$ and large $N$
we will show that $V(i\beta)$ lies in the relative interior for all
sufficiently small $\beta>0$. We will also construct a holomorphic
polynomial whose real part increases from zero at $U$ to positive
values at $V(i\beta)$ (Figure~\ref{fig:parameter-disk}).

A \emph{holomorphic polynomial} $P\colon\seqC\to\C$ is a constant plus
a finite sum of terms $B_k(u,\ldots,u)$ with $B_k$ a continuous complex
$k$-linear form. Since each map $u\mapsto u_n$ is bounded and complex-linear,
any polynomial in finitely many coordinates $u_n$ is of this type.

Part~\textup{(i)} of the next proposition verifies the hypotheses of
Proposition~\ref{prop:maximum} for $K_J(U,\delta)$. For each
$u\in K_J(U,\delta)$ we obtain the decomposition $\mathcal L(u;A)=T+M_\alpha$
from \eqref{eq:split} with $\alpha_n=g'(u_n;A)$ and $I_0=J$.
If $b\equiv0$, part~\textup{(ii)} gives a polynomial whose real part is positive
on a disk of the curve $V$ and nonpositive on the relative boundary
of $K_J(U,\delta)$.

\begin{samepage}
\begin{proposition}[Finite control and an interior disk, see {\S}\ref{sec:compact}]\label{prop:interior}
Let $U$ be a discrete profile at $A$, let $V,r$ be as in
Proposition~\ref{prop:family}\textup{(ii)} and let $b$ be given by \eqref{eq:family}.
For every sufficiently small $\delta>0$ there exists $N_\delta>0$
such that the following hold for all $N\ge N_\delta$.
\begin{enumerate}[label=\textup{(\roman*)},itemsep=2pt]
\item $K_J(U,\delta)$ is compact and $\pi_J$ is injective on $K_J(U,\delta)$.
At each $u\in K_J(U,\delta)$ the linearization $\mathcal L(u;A)$ is the sum
of an invertible operator and a finite-rank operator.
\item If $b$ vanishes identically on $|t|<r$, there are a holomorphic
polynomial $P\colon\seqC\to\C$ and an open disk
$\Omega\subset\{|t|<r\}$ such that
\[
 \operatorname{Re}P\le0\ \text{on }\partial_{\mathcal Z}K_J(U,\delta),\qquad
 V(\Omega)\subset K_J(U,\delta),\qquad \operatorname{Re}P>0\ \text{on }V(\Omega).
\]
\end{enumerate}
\end{proposition}
\end{samepage}

\begin{proof}[Proof of Proposition~\ref{prop:order}]
If $U$ were not $\C$-isolated, Proposition~\ref{prop:defect} would give
$b\equiv0$ and hence $V_0(t)=U_0+t$ for $|t|<r$. In particular, $V$
is injective. Choose $\delta,N$ as in Proposition~\ref{prop:interior}
and take $P$ and $\Omega$ from part~\textup{(ii)}. By part~\textup{(i)} we can
apply Proposition~\ref{prop:maximum} to $K_J(U,\delta)$. Since
$\operatorname{Re}P\le0$ on its relative boundary, the same inequality
holds on $V(\Omega)$, contradicting part~\textup{(ii)}.
Thus every discrete profile at $A$ is
$\C$-isolated. Ordered isolation follows by restricting to
discrete profiles.
\end{proof}

\subsection{A maximum principle at singular solutions}\label{sec:peak}

Fix $K,J,P$ as in Proposition~\ref{prop:maximum}. To treat all disks
in $K$ at once, we work on the largest subset of $K$ without isolated
points.

\begin{definition}[Perfect kernel]\label{def:perfect}
For a compact set $K\subset\seqC$ we define its
\emph{perfect kernel} by
\begin{equation}\label{eq:perfect}
 S:=\bigcup\{E\subseteq K:E\text{ has no isolated points}\}.
\end{equation}
Here $E$ has no isolated points if for every $u\in E$ and every
$\varepsilon>0$ there is a $w\in E$ with $0<\norm{w-u}_\infty<\varepsilon$.
\end{definition}

Every disk in $K$ lies in $S$ by continuity and injectivity of its
parametrization. Each $u\in S$ belongs to some $E$ in \eqref{eq:perfect},
so $S$ itself has no isolated points. Its closure also has no isolated
points and lies in $K$, so $\overline S\subseteq S$ by \eqref{eq:perfect}.
Thus $S$ is compact.

To show that $\operatorname{Re}P\le0$ throughout $S$, we study strict
local maxima of the modulus of a holomorphic function. We call $u\in S$ a
\emph{peak point} if there exist $r>0$ and a holomorphic function
$f\colon B_r(u)\to\C$ on the open ball in $\seqC$ such that
\[
 |f(w)|<|f(u)|\qquad (w\in S,\quad 0<\norm{w-u}_\infty<r).
\]
Suppose $\operatorname{Re}P$ has a positive maximum on $S$.
By the boundary hypothesis every maximizer lies in the relative
interior of $K$. If the maximum is strict, we can simply take $f=e^P$
in the definition above. However, $\operatorname{Re}P$ could attain
its maximum along a whole curve. To obtain a strict maximum, we first
perturb $\operatorname{Re}P$ by adding a small positive multiple of
the squared Euclidean norm of $\pi_J w$,
\begin{equation}\label{eq:NJ}
 N_J(w):=\sum_{n\in J}|w_n|^2,\qquad w\in\seqC.
\end{equation}
Since $\pi_J$ is injective on $K$, we have $N_J(w-u)>0$ for
distinct $u,w\in S$.

\begin{lemma}[Producing a peak]\label{lem:produce}
If $\operatorname{Re}P$ is positive somewhere on $S$, there is
a peak point $u\in S$ with $\operatorname{Re}P(u)>0$.
\end{lemma}
\begin{proof}
Choose $\alpha>0$ so small that $\alpha\max_S N_J<\max_S\operatorname{Re}P$
and let $u$ maximize $G=\operatorname{Re}P+\alpha N_J$ on the compact
set $S$. Although the maximizer may have moved, we still have
\[
 \operatorname{Re}P(u)=G(u)-\alpha N_J(u)
 \ge\max_S\operatorname{Re}P-\alpha\max_S N_J>0.
\]
The real affine tangent to $N_J$ at $u$ is
\[
 T_u(w):=N_J(u)+2\operatorname{Re}\sum_{n\in J}\overline{u_n}(w_n-u_n).
\]
Expanding the squares gives
\[
 N_J(w)-T_u(w)=\sum_{n\in J}|w_n-u_n|^2=N_J(w-u).
\]
Replacing $N_J$ by $T_u$ therefore leaves the value at $u$ unchanged
and makes the maximum strict. Indeed, for $w\in S\setminus\{u\}$,
\[
 \operatorname{Re}P(w)+\alpha T_u(w)
 =G(w)-\alpha N_J(w-u)<G(u).
\]
The left-hand side is $\log|f(w)|$ for the holomorphic function
\[
 f(w):=\exp\left(P(w)+\alpha N_J(u)
       +2\alpha\sum_{n\in J}\overline{u_n}(w_n-u_n)\right).
\]
Since $\log|f(u)|=G(u)$, we have $|f(w)|<|f(u)|$ for every
$w\in S\setminus\{u\}$. Thus $u$ is a peak point.
\end{proof}

It remains to exclude peak points in the relative interior of $K$.
At such a point the kernel of the linearization may have dimension
greater than one, and we cannot assume that the nearby solutions form
a smooth manifold. We therefore look for an interior peak point at
which the nearby elements of $S$ can be recovered from as few complex
parameters as possible.

To eliminate a parameter by the implicit function theorem, we will
need a partial derivative to be nonzero at a peak point. If it vanishes
there, the next lemma allows us to move the peak to a point where it
is nonzero, provided such points occur arbitrarily close in $S$.

\begin{lemma}[Moving a peak]\label{lem:relocate}
Let $u\in S$ be a peak point and let $h\colon O\to\C$ be holomorphic
on an open neighbourhood $O$ of $u$ in $\seqC$.
If $h$ is nonzero at points of $S$ arbitrarily
close to $u$, then there are peak points $z\in S$ arbitrarily close
to $u$ with $h(z)\ne0$.
\end{lemma}
\begin{proof}
Choose $f$ holomorphic near $u$ such that $|f|$ has a strict local
maximum at $u$ relative to $S$. Take $r>0$ arbitrarily small so that
$f,h$ are holomorphic near $\overline B_r(u)$ and $|f(w)|<|f(u)|$
for every $w\in S\cap\overline B_r(u)$ with $w\ne u$.
By compactness, $|f|\le m<|f(u)|$
on $S\cap\partial B_r(u)$ for some $m\ge0$. Choose $w\in S\cap B_r(u)$
with $|f(w)|>m$ and $h(w)\ne0$. For large $j$ the function $H=f^j h$
satisfies $|H(w)|>m^j\max_{S\cap\overline B_r(u)}|h|$.
Hence for small $\alpha>0$ a maximizer $z$ of $|H|^2+\alpha N_J$ on
$S\cap\overline B_r(u)$ lies in $B_r(u)$ and satisfies $H(z)\ne0$.
In particular, $h(z)\ne0$. Write $G=|H|^2+\alpha N_J$ and put
\[
 \widetilde f(w):=\exp\left(2\overline{H(z)}H(w)
       +2\alpha\sum_{n\in J}\overline{z_n}w_n\right).
\]
Expanding both squares gives
\[
 \log|\widetilde f(w)|-\log|\widetilde f(z)|
 =G(w)-G(z)-|H(w)-H(z)|^2-\alpha N_J(w-z).
\]
For $z\ne w\in S\cap B_r(u)$ we have $G(w)\le G(z)$
and $N_J(w-z)>0$, so $|\widetilde f(w)|<|\widetilde f(z)|$.
Thus $z$ is a peak point.
\end{proof}

\begin{samepage}
We now use the finite-rank part of the linearization at $u$ to
assign finitely many parameters $\Theta(w)$ to each nearby $w\in S$.
The next lemma shows that a holomorphic map $R$ recovers $w$ from
these parameters. We do not claim that $R$ maps its entire domain into $S$.

\begin{lemma}[Recovery from finitely many parameters]\label{lem:finite}
For every $u\in S$ there exist an integer $n\ge0$, an open
neighbourhood $O$ of $u$ in $\seqC$, an open set
$Y\subset\C^n$ and holomorphic maps $\Theta\colon O\to Y$ and
$R\colon Y\to\seqC$ such that
\begin{equation}\label{eq:chart}
 R(\Theta(w))=w\qquad(w\in S\cap O).
\end{equation}
\end{lemma}
\end{samepage}
\begin{proof}
Write $G(w)=F(w;A)$. By hypothesis $G'(u)=\mathcal L(u;A)=T+M$ with $T$
invertible and $M$ of finite rank $n$. The map $w\mapsto G(w)-Mw$
has derivative $T$ at $u$ and hence has a local holomorphic inverse $B$
near $-Mu$. Identify the range of $M$ with $\C^n$ and set
$\Theta(w):=Mw$ and $R(y):=B(-y)$ for $y$ in a neighbourhood $Y$ of $Mu$
in this range. Choose $O$ small enough that $\Theta(O)\subset Y$ and
$B(G(w)-Mw)=w$ for $w\in O$. For $w\in S\cap O$ we have $G(w)=0$,
so $R(\Theta(w))=B(-Mw)=w$.
\end{proof}

Suppose that some peak point of $S$ lies in the interior of $K$
relative to $\mathcal Z$. Among all such points $u$ and all holomorphic
maps $\Theta,R$ as in Lemma~\ref{lem:finite}, choose a triple
$(u,\Theta,R)$ with the smallest possible number $n$ of parameters.
We have $n\ge1$, since otherwise $\Theta$ is constant and
\eqref{eq:chart} gives $S\cap O=\{u\}$, whereas $S$ has no isolated points.

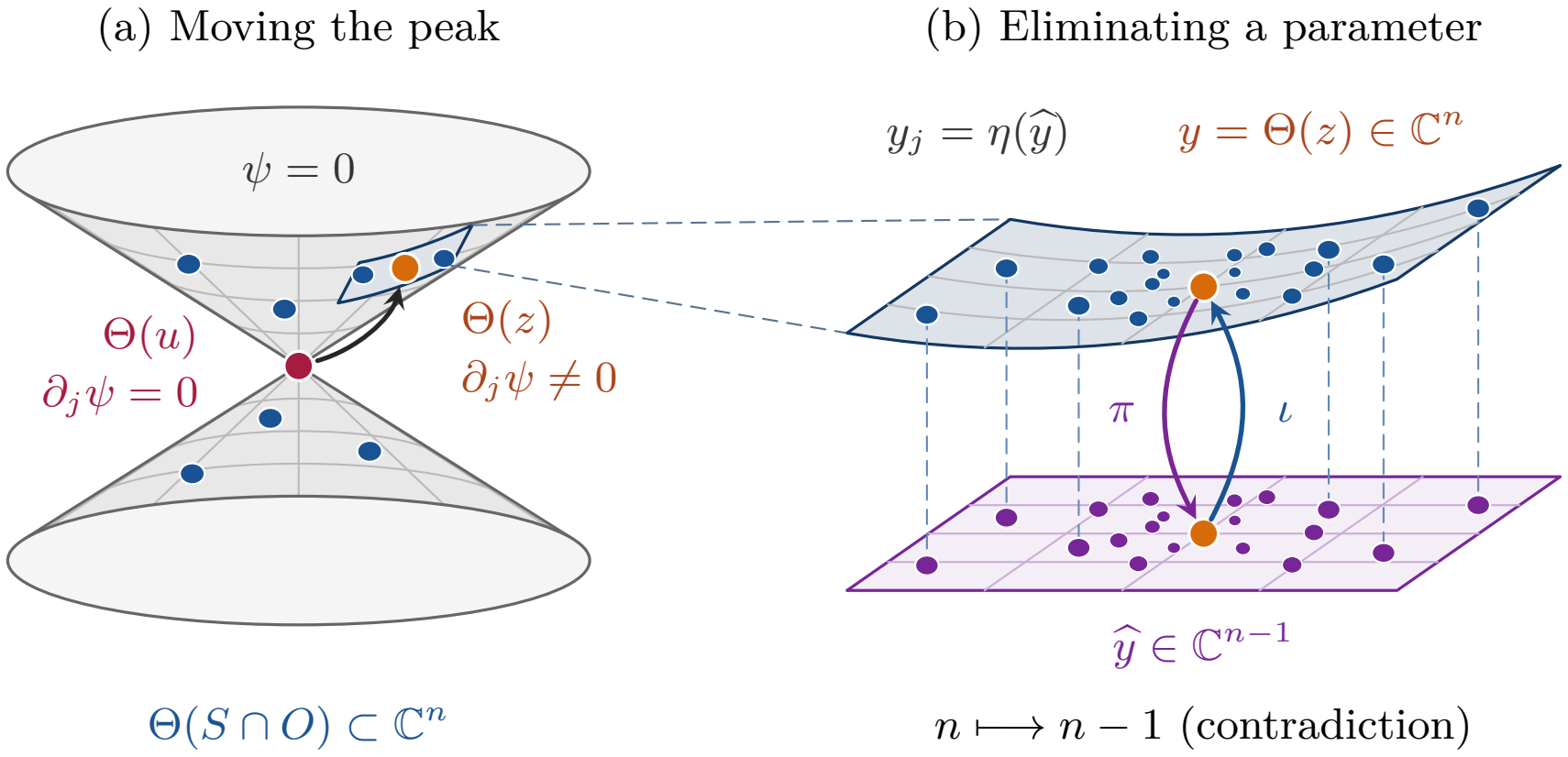
\begin{figure}[t]
\centering
\begin{tikzpicture}[>=stealth,font=\small,line join=round,line cap=round,
  xscale=1.28,yscale=1.08]
\definecolor{peakred}{RGB}{166,27,64}
\definecolor{peakorange}{RGB}{215,107,9}
\colorlet{patchrim}{normal!68!black}
\colorlet{patchfill}{patchrim!14}
\tikzset{peak dot/.style={circle,inner sep=0pt,minimum size=6pt,
  draw=white,line width=.6pt,fill=#1},
  mesh/.style={thin,black!27},rim/.style={semithick,black!60},
  patch/.style={semithick,draw=patchrim,fill=patchfill},
  enlarge/.style={thin,densely dashed,patchrim!70},
  drop/.style={thin,densely dashed,normal!68}}
\def\sampleset{-.84/-.56,-.80/.28,-.38/-.25,.33/.42,.755/-.34,.85/.50}
\node at (0,4.35) {(a) Moving the peak};
\begin{scope}[shift={(0,2.1)}]
  \foreach \sign in {-1,1}{
    \begin{scope}[yscale=\sign]
      \fill[black!9] (0,0)--(-1.548,1.158)--(1.548,1.158)--cycle;
      \foreach \r in {.25,.5,.75}{
        \draw[mesh] ({-1.548*\r},{1.158*\r})
          arc[start angle=199.32,end angle=340.68,x radius={1.64*\r},y radius={.43*\r}];
      }
      \foreach \ang in {210,240,270,300,330}
        \draw[mesh] (0,0)--({1.64*cos(\ang)},{1.30+.43*sin(\ang)});
      \draw[rim] (-1.548,1.158)--(0,0)--(1.548,1.158);
      \filldraw[rim,fill=black!4] (0,1.30) ellipse[x radius=1.64,y radius=.43];
    \end{scope}
  }
  \node[black!80] at (0,1.30) {$\psi=0$};
  \foreach \x/\y in {-.62/.68,-.08/.38,-.16/-.35,.40/-.57,-.60/-.72}
    \filldraw[fill=normal,draw=white,line width=.45pt] (\x,\y) circle (2pt);
  \def\localpoint#1#2{({.60+.318*(#1)+.06*(#2)},{.655+.135*(#2)+.125*(#1)+.026*(#1)^2})}
  \filldraw[patch]
    plot[domain=-1:1,samples=17] ({.54+.318*\x},{.52+.125*\x+.026*(\x)^2})
    --plot[domain=1:-1,samples=17] ({.66+.318*\x},{.79+.125*\x+.026*(\x)^2})--cycle;
  \path \localpoint{1}{1} coordinate (patchback);
  \path \localpoint{1}{-1} coordinate (patchfront);
  \foreach \a/\b in {-.80/.28,.755/-.34}
    \filldraw[fill=normal,draw=white,line width=.4pt] \localpoint{\a}{\b} circle (1.8pt);
  \coordinate (pu) at (0,0);
  \path \localpoint{0}{0} coordinate (pz);
  \draw[->,line width=.95pt,black!85,shorten <=4pt,shorten >=4pt]
    (pu) to[bend right=29] (pz);
  \node[peak dot=peakred] at (pu) {};
  \node[anchor=east,peakred,align=right,inner sep=0pt] at (-.56,0)
    {$\Theta(u)$\\[1pt]$\partial_j\psi=0$};
  \node[peak dot=peakorange] at (pz) {};
  \node[anchor=west,transverse,align=left,inner sep=0pt] at (.91,.10)
    {$\Theta(z)$\\[1pt]$\partial_j\psi\ne0$};
\end{scope}
\node[normal] at (0,-.32) {$\Theta(S\cap O)\subset\C^n$};
\begin{scope}[xshift=5.1cm]
  \node at (0,4.35) {(b) Eliminating a parameter};
  \def\plane#1#2{({1.55*(#1)+.46*(#2)},{.98+.38*(#2)})}
  \def\graph#1#2{({1.55*(#1)+.46*(#2)},{2.63+.38*(#2)+.18*(#1)+.25*(#1)^2})}
  \filldraw[draw=neighbour,fill=neighbour!8,semithick]
    \plane{-1}{-1}--\plane{1}{-1}--\plane{1}{1}--\plane{-1}{1}--cycle;
  \foreach \a in {-.5,0,.5}{
    \draw[neighbour!38,thin] \plane{\a}{-1}--\plane{\a}{1}
                         \plane{-1}{\a}--\plane{1}{\a};
  }
  \draw[enlarge] (patchback)--\graph{-1}{1};
  \draw[enlarge] (patchfront)--\graph{-1}{-1};
  \filldraw[patch]
    plot[domain=-1:1,samples=21] ({1.55*(\x)+.46*(-1)},{2.63+.38*(-1)+.18*(\x)+.25*(\x)^2})
    --plot[domain=1:-1,samples=21] ({1.55*(\x)+.46*(1)},{2.63+.38*(1)+.18*(\x)+.25*(\x)^2})--cycle;
  \foreach \a in {-.5,0,.5}{
    \draw[mesh] \graph{\a}{-1}--\graph{\a}{1};
    \draw[mesh] plot[domain=-1:1,samples=21] ({1.55*(\x)+.46*(\a)},{2.63+.38*(\a)+.18*(\x)+.25*(\x)^2});
  }
  \foreach \a/\b in \sampleset{
    \draw[drop] \graph{\a}{\b}--\plane{\a}{\b};
    \filldraw[fill=normal,draw=white,line width=.45pt] \graph{\a}{\b} circle (1.9pt);
    \filldraw[fill=neighbour,draw=white,line width=.45pt] \plane{\a}{\b} circle (1.9pt);
  }
  \foreach \a/\b/\s in {-.51/.43/1.6,-.273/-.12/1.5,-.08/-.53/1.55,
                        -.374/.61/1.45,-.222/.12/1.3,-.034/-.25/1.1,
                        -.235/.30/1.12,-.06/.58/1.32,.045/.23/1.05,
                        .22/-.26/1.25,.04/.64/1.45,.485/-.55/1.6,.395/.02/1.6}{
    \filldraw[fill=normal,draw=white,line width=.3pt] \graph{\a}{\b} circle (\s pt);
    \filldraw[fill=neighbour,draw=white,line width=.3pt] \plane{\a}{\b} circle (\s pt);
  }
  \node[black!80] at (-1.27,3.66) {$y_j=\eta(\widehat y)$};
  \node[transverse] at (.67,3.66) {$y=\Theta(z)\in\C^n$};
  \node[peak dot=peakorange] (full) at (0,2.63) {};
  \node[peak dot=peakorange] (reduced) at (0,.98) {};
  \draw[->,line width=1pt,neighbour] (full) to[bend right=24] (reduced);
  \draw[->,line width=1pt,normal] (reduced) to[bend right=24] (full);
  \node[neighbour] at (-.46,1.79) {$\pi$};
  \node[normal] at (.46,1.79) {$\iota$};
  \node[neighbour] at (0,.23) {$\widehat y\in\C^{n-1}$};
  \node at (0,-.32) {$n\longmapsto n-1$ (contradiction)};
\end{scope}
\end{tikzpicture}
\caption{Eliminating a parameter in Lemma~\ref{lem:constraints} (schematic).
(a) Blue dots mark points of $\Theta(S\cap O)$ on the hypothetical
surface $\psi=0$. (b) The enlargement shows accumulation at $\Theta(z)$.
The projection $\pi$ drops $y_j$ and $\iota$ recovers it from the
remaining coordinates (purple). Thus $n-1$ parameters would suffice
near $z$, contradicting the minimality of $n$.}
\label{fig:peak}
\end{figure}

The next lemma shows that any holomorphic equation $\psi(y)=0$
satisfied by the parameters $y=\Theta(w)$ of nearby points $w\in S$
holds for \emph{every} $y$ near $\Theta(u)$. To prove this, we first
show that each $\partial_j\psi$ also vanishes at $\Theta(w)$ for all
$w\in S$ sufficiently close to $u$. Otherwise we could eliminate
$y_j$, possibly after moving the peak, contradicting minimality
(Figure~\ref{fig:peak}).

The map $\Theta$ is continuous and \eqref{eq:chart} makes it injective
on $S\cap O$. Since $u$ is not isolated in $S$, $\Theta(u)$ is an
accumulation point of $\Theta(S\cap O)$. For $n=1$ the conclusion
therefore follows directly from the identity theorem.
In several complex variables, however, a nontrivial holomorphic
function may vanish on an entire hypersurface. It is here that the
minimality of $n$ becomes essential.

\begin{lemma}[Absence of holomorphic constraints]\label{lem:constraints}
Let $(u,\Theta,R)$ be chosen as above and let $\psi$ be a
complex-valued holomorphic function on an open neighbourhood of
$\Theta(u)$ in $\C^n$. If $\psi(\Theta(w))=0$ for every $w\in S$
sufficiently close to $u$, then $\psi$ vanishes identically on a
neighbourhood of $\Theta(u)$.
\end{lemma}
\begin{proof}
Suppose that for some $j$ there are points $w\in S$ arbitrarily
close to $u$ with $\partial_j\psi(\Theta(w))\ne0$.
If $\partial_j\psi(\Theta(u))\ne0$, take $z=u$. Otherwise
Lemma~\ref{lem:relocate}, applied to $(\partial_j\psi)\circ\Theta$,
gives a nearby peak point $z$ with $\partial_j\psi(\Theta(z))\ne0$.
Since $u$ lies in the relative interior of $K$, we may choose $z$
in this interior as well.

By the implicit function theorem, near $\Theta(z)$ the equation
$\psi(y)=0$ is equivalent to $y_j=\eta(\widehat y)$ for some holomorphic
function $\eta$ of $\widehat y=(y_k)_{k\ne j}$. Let $\pi(y):=\widehat y$ and let
$\iota(\widehat y)$ insert $\eta(\widehat y)$ in position $j$
(Figure~\ref{fig:peak}(b)). On this graph $\iota(\pi(y))=y$.
Near $z$ and $\pi(\Theta(z))$, respectively, set
\[
 \widetilde\Theta:=\pi\circ\Theta,\qquad \widetilde R:=R\circ\iota.
\]
Both maps are holomorphic. For $w\in S$ near $z$, the point $\Theta(w)$
lies on the graph, so
\[
 \widetilde R(\widetilde\Theta(w))
 =R(\iota(\pi(\Theta(w))))=R(\Theta(w))=w.
\]
This gives \eqref{eq:chart} at $z$ with only $n-1$ parameters,
contradicting minimality.

Applying the same argument successively to the partial derivatives
of $\psi$ shows that every Taylor coefficient of $\psi$ at $\Theta(u)$
vanishes. Analyticity gives the result.
\end{proof}

We want $R(y)$ to solve \eqref{eq:normal} at $A$ and satisfy
$\Theta(R(y))=y$. Coordinate by coordinate, these are holomorphic
constraints on $y$ as in Lemma~\ref{lem:constraints}.

\begin{lemma}[Recovery on an open neighbourhood]\label{lem:recovery}
Let $(u,\Theta,R)$ be chosen as in Lemma~\ref{lem:constraints}.
For every $y\in\C^n$ sufficiently close to $\Theta(u)$, we have
$R(y)\in O$ and
\[
 F(R(y);A)=0,\qquad \Theta(R(y))=y.
\]
\end{lemma}
\begin{proof}
Since $R$ is continuous and $R(\Theta(u))=u$, it maps some open ball
about $\Theta(u)$ into $O$. For $w\in S$ sufficiently
close to $u$, both $F(R(y);A)$ and $\Theta(R(y))-y$ vanish at
$y=\Theta(w)$ by \eqref{eq:chart}. Each coordinate of these two maps
is holomorphic on the ball and hence vanishes near $\Theta(u)$ by
Lemma~\ref{lem:constraints}. By the identity theorem, each coordinate
vanishes throughout the ball.
\end{proof}

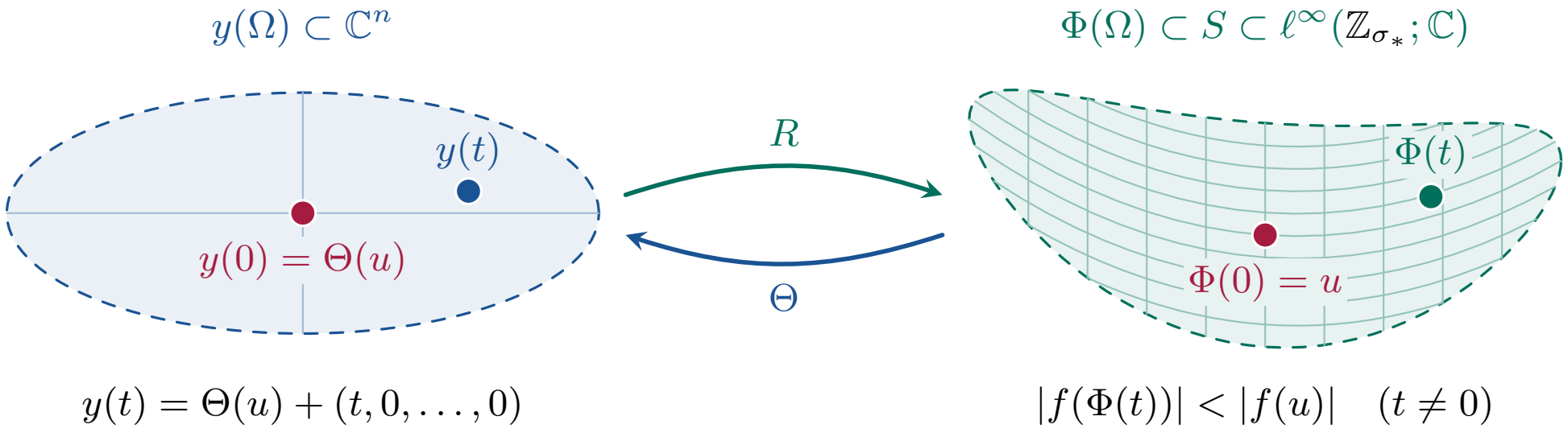
\begin{figure}[t]
\centering
\begin{tikzpicture}[>=stealth,font=\small,line cap=round,line join=round]
\definecolor{peakred}{RGB}{166,27,64}
\tikzset{disk point/.style={circle,inner sep=0pt,minimum size=6pt,
  draw=white,line width=.6pt,fill=#1}}
\begin{scope}[xshift=-3.95cm]
  \node[normal] at (0,1.52) {$y(\Omega)\subset\C^n$};
  \filldraw[fill=normal!9,draw=normal,semithick,dashed]
    (0,0) ellipse[x radius=2.43,y radius=.99];
  \draw[normal!40,thin] (-2.43,0)--(2.43,0) (0,-.99)--(0,.99);
  \node[disk point=peakred] at (0,0) {};
  \node[peakred,fill=normal!9,inner sep=1pt] at (0,-.39) {$y(0)=\Theta(u)$};
  \node[disk point=normal] at (1.36,.18) {};
  \node[normal,fill=normal!9,inner sep=1pt] at (1.36,.51) {$y(t)$};
  \node at (0,-1.58) {$y(t)=\Theta(u)+(t,0,\ldots,0)$};
\end{scope}
\draw[->,line width=1.05pt,mlevel] (-1.30,.15) to[bend left=18]
  node[midway,above=1pt] {$R$} (1.30,.15);
\draw[->,line width=1.05pt,normal] (1.30,-.18) to[bend left=18]
  node[midway,below=1pt] {$\Theta$} (-1.30,-.18);
\begin{scope}[xshift=3.95cm]
  \node[mlevel] at (0,1.52) {$\Phi(\Omega)\subset S\subset\seqC$};
  \def\disk#1#2{({2.43*(#1)},{.92*(#2)+.78*(#1)^2-.17*(#1)-.18})}
  \filldraw[fill=mlevel!9,draw=mlevel,semithick,dashed]
    plot[domain=0:360,samples=101]
    ({2.43*cos(\x)},{.92*sin(\x)+.78*(cos(\x))^2-.17*cos(\x)-.18})--cycle;
  \foreach \a in {-.8,-.6,...,.8}{
    \pgfmathsetmacro{\edge}{sqrt(1-\a*\a)}
    \draw[mlevel!42,thin] \disk{\a}{-\edge}--\disk{\a}{\edge};
    \draw[mlevel!42,thin] plot[domain=-\edge:\edge,samples=21]
      ({2.43*\x},{.92*\a+.78*(\x)^2-.17*\x-.18});
  }
  \node[disk point=peakred] at \disk{0}{0} {};
  \node[peakred,fill=mlevel!9,inner sep=1pt] at (0,-.57) {$\Phi(0)=u$};
  \node[disk point=mlevel] at \disk{.56}{.18} {};
  \node[mlevel,fill=mlevel!9,inner sep=1pt] at (1.36,.48) {$\Phi(t)$};
  \node at (0,-1.58) {$|f(\Phi(t))|<|f(u)|\quad(t\ne0)$};
\end{scope}
\end{tikzpicture}
\caption{A disk through the hypothetical interior peak in
Lemma~\ref{lem:peak}. By Lemma~\ref{lem:recovery} the map $R$ sends
$y(t)$ to the solution $\Phi(t)$ and $\Theta$ recovers $y(t)$.
The strict maximum of $|f\circ\Phi|$ at zero contradicts the maximum
modulus principle.}
\label{fig:recovery-disk}
\end{figure}

We can now vary a single parameter to obtain a disk of solutions
through $u$ (Figure~\ref{fig:recovery-disk}). The maximum modulus principle
on this disk rules out the assumed interior peak.

\begin{lemma}[Exclusion of interior peak points]\label{lem:peak}
Every peak point $u\in S$ belongs to the relative boundary
$\partial_{\mathcal Z}K$.
\end{lemma}
\begin{proof}
Suppose a peak point lies in the relative interior of $K$ and choose
$(u,\Theta,R)$ as above. For a sufficiently small open disk
$\Omega\subset\C$ centred at zero, set
\[
 y(t):=\Theta(u)+(t,0,\ldots,0),\qquad \Phi(t):=R(y(t)),\qquad t\in\Omega.
\]
By Lemma~\ref{lem:recovery}, $\Phi(t)\in\mathcal Z$ and
$\Theta(\Phi(t))=y(t)$ for every $t\in\Omega$. Hence $\Phi$ is injective.
Since $\Phi(0)=u$ lies in the relative interior of $K$, we may shrink
$\Omega$ so that $\Phi(\Omega)\subset K$.
Thus $\Phi(\Omega)$ is a disk in $K$ and hence lies in $S$.
Since $u$ is a peak point, there is a function $f$ holomorphic near $u$
such that $|f|$ has a strict local maximum at $u$ relative to $S$.
Hence $|f\circ\Phi|$ has a strict local maximum at zero, contrary to
the maximum modulus principle.
\end{proof}

\begin{proof}[Proof of Proposition~\ref{prop:maximum}]
If $\operatorname{Re}P$ were positive somewhere on $S$,
Lemmas~\ref{lem:produce} and~\ref{lem:peak} would give a point
$u\in\partial_{\mathcal Z}K$ with $\operatorname{Re}P(u)>0$,
contrary to the boundary hypothesis. Since every disk in $K$ lies in
$S$, the result follows.
\end{proof}

\subsection{Controlling the tails on a finite strip}\label{sec:compact}

In Proposition~\ref{prop:interior}\textup{(i)} we compare two solutions
in $K_J(U,\delta)$ to control their difference on the tails.
For part~\textup{(ii)} we follow the curve $V$ and penalize deviations
from $U$ just outside $J$.

Recall the solution set $\mathcal Z$ from \eqref{eq:solutions}.
We first derive a uniform bound depending only on $d$.

\begin{lemma}[Uniform bound]\label{lem:uniform}
Every $u\in\mathcal Z$ satisfies $\norm u_\infty\le M:=2(16d+2)$.
\end{lemma}
\begin{proof}
Let $u\in\mathcal Z$. If $R=\norm u_\infty>1$,
choose $n_j$ with $|u_{n_j}|\to R$.
Since $|g(u_{n_j};A)|=|(\D u)_{n_j}|\le8dR$, the reverse triangle
inequality gives $(R-1)(R-A)\le8d$, hence $R\le1+\sqrt{8d}\le M$.
\end{proof}

Take $a_0=A$ in Lemma~\ref{lem:sec}, fix $0<\delta\le\delta_0$ and take
$J=[-N,N]\cap\Zs$ with $N\ge N_0$. For $u,w\in K_J(U,\delta)$
the bound in \eqref{eq:box} gives \eqref{eq:sec} with $x=u_n$ and
$y=w_n$ for every $n\notin J$.

\begin{lemma}[Contraction on the tails]\label{lem:box}
For $u,w\in K_J(U,\delta)$ and every $n\notin J$ we have
\begin{equation}\label{eq:contraction}
 (4d+\mu_0)|u_n-w_n|\le d\sum_{\nu\in\E}|u_{n+\nu_1}-w_{n+\nu_1}|.
\end{equation}
\end{lemma}
\begin{proof}
Subtracting the equations for $u,w\in K_J(U,\delta)$ gives
\[
 (4d-g[u_n,w_n;A])(u_n-w_n)
 =d\sum_{\nu\in\E}(u_{n+\nu_1}-w_{n+\nu_1}).
\]
For $n\notin J$ the coefficient has modulus at least $4d+\mu_0$ by
\eqref{eq:sec}, proving \eqref{eq:contraction}.
\end{proof}

The key consequence of \eqref{eq:contraction} is that restriction to $J$
preserves distances in the supremum norm. Thus the coordinates in $J$
determine each solution in $K_J(U,\delta)$ and suffice to test whether
a sequence of such solutions is Cauchy. Since $K_J(U,\delta)$ is
closed in $\seqC$, we can prove compactness by extracting from
any such sequence a subsequence that converges at each index in $J$.

\begin{proof}[Proof of Proposition~\ref{prop:interior}\textup{(i)}]
For $u,w\in K_J(U,\delta)$, \eqref{eq:contraction} gives
\[
 \sup_{n\notin J}|u_n-w_n|\le\frac{4d}{4d+\mu_0}\norm{u-w}_\infty .
\]
Since $4d/(4d+\mu_0)<1$, we obtain
\[
 \norm{u-w}_\infty=\max_{n\in J}|u_n-w_n|.
\]
In particular, $\pi_J$ is injective on $K_J(U,\delta)$.
Let $(u^j)$ be a sequence in $K_J(U,\delta)$. By Lemma~\ref{lem:uniform},
$(\pi_J u^j)$ is bounded in the finite-dimensional space $\C^J$,
so some subsequence $(\pi_J u^{j_k})$ converges in $\C^J$.
The norm identity above shows that $(u^{j_k})$ is a Cauchy sequence
in $\seqC$. By completeness it converges in $\seqC$,
and its limit belongs to $K_J(U,\delta)$ since the defining conditions
are closed. Finally,
by \eqref{eq:sec} with $x=y=u_n$, the sequence $\alpha_n=g'(u_n;A)$
satisfies \eqref{hyp:alpha} with $I_0=J$. Lemma~\ref{lem:split}\textup{(ii)}
therefore gives the decomposition \eqref{eq:split} for $\mathcal L(u;A)$.
\end{proof}

Turning to part~\textup{(ii)}, suppose that $b\equiv0$, so that
\eqref{eq:family} gives $V(t)\in\mathcal Z$ for $|t|<r$.
We first show that $V(i\beta)\in K_J(U,\delta)$ for all sufficiently
small $\beta>0$. We then construct a holomorphic polynomial $P$ whose
real part is positive at these points and nonpositive on the relative
boundary of $K_J(U,\delta)$.

For the first step, continuity gives $\norm{V(i\beta)-U}_\infty<\delta$
for small $\beta>0$. Moreover, Proposition~\ref{prop:family}\textup{(ii)--(iii)} gives
$\im V_n(i\beta)=\beta v_n+O(\beta^2)>0$ for every $n\in J$
once $\beta>0$ is sufficiently small. Since $v_n\to0$ as $|n|\to\infty$,
the bound on the remainder can exceed the leading term $\beta v_n$
far out in the tails, however small we take $\beta>0$. Although the
expansion alone does not establish $\im V_n(i\beta)\ge0$ at every site,
the next lemma shows that for membership in $K_J(U,\delta)$ it suffices
to check this sign condition for $n\in J$.

\begin{lemma}[Sign of the imaginary part]\label{lem:tail-sign}
Suppose $u\in\mathcal Z$ satisfies $|u_n-U_n|\le\delta$ for every
$n\notin J$. If $\im u_n\ge0$ for every $n\in J$, then
$\im u_n\ge0$ for all $n\in\Zs$ and hence $u\in K_J(U,\delta)$.
\end{lemma}
\begin{proof}
Subtracting $F(\bar u;A)=0$ from $F(u;A)=0$ and dividing by $2i$
shows that $z=\im u$ satisfies
$(\D z)_n+g[u_n,\bar u_n;A]z_n=0$. The coefficient is real and
by \eqref{eq:sec} satisfies \eqref{hyp:alpha} with $I_0=J$. Applying
Lemma~\ref{lem:split}\textup{(i)} to $-z$ gives $z\ge0$ everywhere.
\end{proof}

Applying Lemma~\ref{lem:tail-sign} to $V(i\beta)$ completes the first
step. For the construction of $P$, observe that $V_0(i\beta)=U_0+i\beta$
by \eqref{eq:family}. Thus $u\mapsto-i(u_0-U_0)$ already has real part
$\beta$ at $V(i\beta)$. However, $\im u_0$ could still be positive
when $|u_n-U_n|=\delta$ at some $n\notin J$.

To penalize such deviations, we need only consider finitely many
sites. By \eqref{eq:contraction} with $w=U$, an index
$n\notin J$ with $|u_n-U_n|=\delta$ must belong to the outer strip
\[
 \partial J:=\{n\notin J:n+\nu_1\in J\text{ for some }\nu\in\E\}.
\]
The largest normal shift in absolute value is $\hs\max\{|p|,|q|\}$,
so $\partial J$ contains at most $2\max\{|p|,|q|\}$ sites.
We therefore take
\begin{equation}\label{eq:score}
 P(u):=-i(u_0-U_0)-\Lambda\sum_{n\in\partial J}\ell(u_n-U_n).
\end{equation}
To ensure that a deviation of size $\delta$ at a single site costs
at least $M+1$ in $\operatorname{Re}P$, we set
\[
 \ell(z):=z^2-2i\delta z,\qquad \Lambda:=(M+1)/\delta^2 .
\]
Since $V'(0)=v$ is summable, moving the strip farther out makes the
contribution of this penalty to the derivative of
$\operatorname{Re}P(V(i\beta))$ at $\beta=0$ arbitrarily small.

\begin{lemma}[Interior points]\label{lem:inside}
If $u\in K_J(U,\delta)$ and $\operatorname{Re}P(u)>0$, then every solution of
$F(w;A)=0$ sufficiently close to $u$ in $\seqC$ belongs to $K_J(U,\delta)$.
\end{lemma}
\begin{proof}
For $0\le\im z\le\delta$ we have
\[
 \operatorname{Re}\ell(z)=|z|^2+2\im z\,(\delta-\im z)\ge |z|^2 .
\]
Thus $\im u_0>0$. Also $|u_n-U_n|<\delta$ for every $n\in\partial J$,
since $\im u_0\le M$ by Lemma~\ref{lem:uniform}. For $n\notin J\cup\partial J$
we have $n+\nu_1\notin J$ for every $\nu\in\E$. Applying \eqref{eq:contraction} with
$w=U$ gives $|u_n-U_n|\le4d\delta/(4d+\mu_0)$. Hence the tail bound
persists under small perturbations.

If $\im u_n=0$ at any site, the imaginary part of the equation
forces all neighbouring imaginary parts to vanish. Connectivity
contradicts $\im u_0>0$. Since $J$ is finite, the inequalities
$\im u_n>0$ for $n\in J$ persist locally, so Lemma~\ref{lem:tail-sign} applies.
\end{proof}

\begin{proof}[Proof of Proposition~\ref{prop:interior}\textup{(ii)}]
Take $P$ from \eqref{eq:score}. By part~\textup{(i)}, $K_J(U,\delta)$ is
closed, so Lemma~\ref{lem:inside} gives $\operatorname{Re}P\le0$
on $\partial_{\mathcal Z}K_J(U,\delta)$. Since $v_0=1$,
\[
 \left.\frac{d}{d\beta}\operatorname{Re}P(V(i\beta))\right|_{\beta=0}
 =1-2\delta\Lambda\sum_{n\in\partial J}v_n .
\]
As $N\to\infty$, the sum tends to zero since $\partial J$ lies
outside $[-N,N]$ and $v\in\seqone{\R}$. Thus the derivative is positive
for every sufficiently large $N$. Fix such an $N$.
For small $\beta>0$ we have $V(i\beta)\in K_J(U,\delta)$ by the first
step and $\operatorname{Re}P(V(i\beta))>0$ since $P(U)=0$.
By Lemma~\ref{lem:inside} and continuity there is an open disk
$\Omega$ about $i\beta$ in $|t|<r$ on which both conclusions persist.
\end{proof}

\section{Extraction of a transverse transition}\label{sec:limit}

To prove Proposition~\ref{prop:extract}, assume ordered isolation at $A$
and suppose that \eqref{eq:oneside} fails. We can then choose
$\gamma_j\downarrow0$ such that
\[
 a_j:=a^+(\sigma(\gamma_j))>A-1/j,\qquad j\ge1.
\]
By Proposition~\ref{prop:interval} there is a pinned profile
$\phi_{\gamma_j}$ at $a_j$ in the direction $\sigma(\gamma_j)$.
Passing to a subsequence, we may assume that $a_j\to a_*$ with
$1/2\le A\le a_*\le1$.

We now choose the translations $m_\gamma$ in \eqref{eq:translated-front}
by prescribing a crossing level $l$ for the tilted fronts $Y^\gamma$
in \eqref{eq:tilted-front}. We take $0<l<1/2$ so that $l$ cannot be a
root of $g(\cdot;a_*)$. This excludes a constant limit with value $l$.

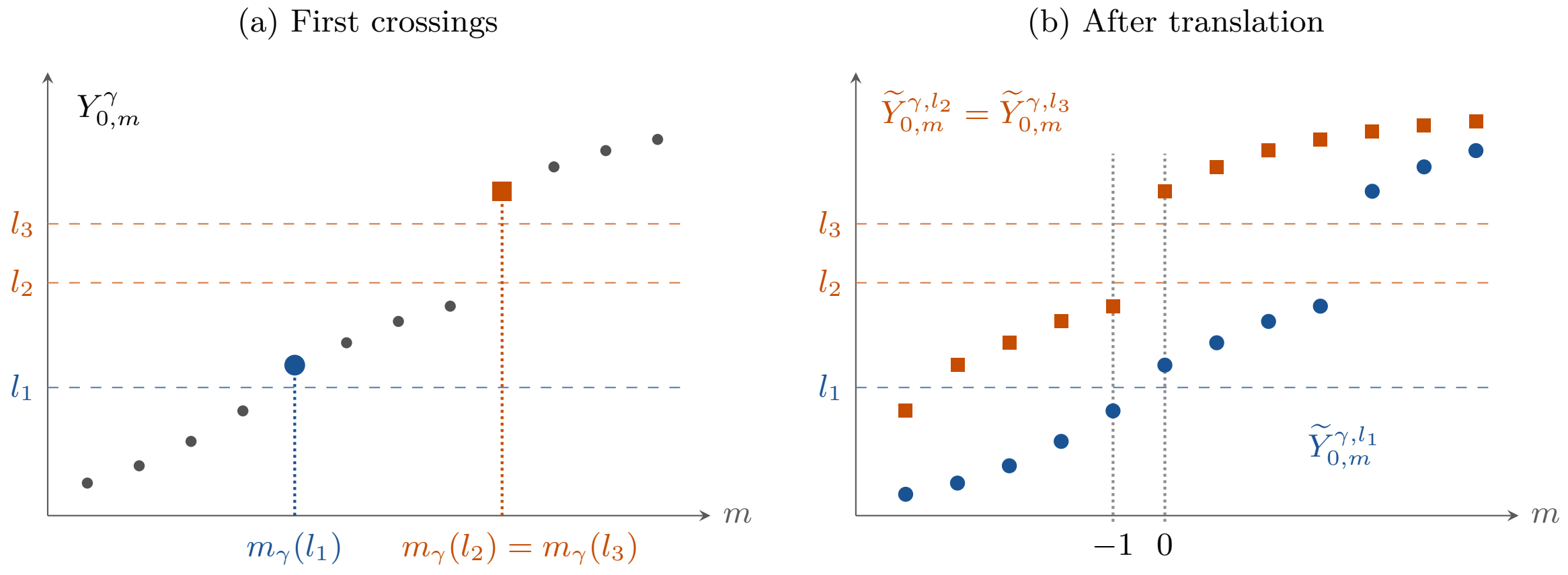
\begin{figure}[t]
\centering
\begin{tikzpicture}[>=stealth,font=\small,x=1cm,y=1cm]
\definecolor{latercrossing}{RGB}{198,76,0}
\tikzset{axis/.style={->,black!65,thin},guide/.style={dashed,thin},
  firsthit/.style={circle,fill=normal,inner sep=0pt,minimum size=4.2pt},
  laterhit/.style={rectangle,fill=latercrossing,inner sep=0pt,minimum size=3.9pt}}
\foreach \x/\title in {0/{(a) First crossings},7.95/{(b) After translation}}{
  \begin{scope}[xshift=\x cm]
    \node at (3.15,4.84) {\title};
    \draw[axis] (0,0)--(6.52,0) node[right] {$m$};
    \draw[axis] (0,0)--(0,4.36);
    \foreach \i/\y/\col in {1/1.26/normal,2/2.29/latercrossing,3/2.87/latercrossing}{
      \draw[guide,\col!72] (0,\y) node[left,text=\col] {$l_{\i}$} --(6.24,\y);
    }
  \end{scope}
}
\node[anchor=west] at (.16,3.98) {$Y^\gamma_{0,m}$};
\draw[normal,densely dotted,thick] (2.43,0)--(2.43,1.48);
\draw[latercrossing,densely dotted,thick] (4.47,0)--(4.47,3.19);
\node[below,normal] at (2.43,-.04) {$m_\gamma(l_1)$};
\node[below,latercrossing] at (4.65,-.04) {$m_\gamma(l_2)=m_\gamma(l_3)$};
\foreach \i/\y in {-4/.32,-3/.49,-2/.73,-1/1.03,0/1.48,1/1.7,2/1.91,3/2.06,4/3.19,5/3.43,6/3.59,7/3.7}{
  \pgfmathsetmacro{\xx}{2.43+.51*\i}
  \fill[black!68] (\xx,\y) circle (1.55pt);
}
\node[firsthit,minimum size=5.8pt] at (2.43,1.48) {};
\node[laterhit,minimum size=5.3pt] at (4.47,3.19) {};
\begin{scope}[xshift=7.95cm]
  \foreach \i in {-1,0}{
    \draw[black!45,densely dotted,thick] ({3.04+.51*\i},-.06)--++(0,3.62);
    \node[below] at ({3.04+.51*\i},-.06) {$\i$};
  }
  \node[latercrossing,anchor=west] at (.12,3.96) {$\widetilde Y^{\gamma,l_2}_{0,m}=\widetilde Y^{\gamma,l_3}_{0,m}$};
  \node[normal,anchor=west] at (4.32,.68) {$\widetilde Y^{\gamma,l_1}_{0,m}$};
  \foreach \i/\y/\z in {-5/.21/1.03,-4/.32/1.48,-3/.49/1.7,-2/.73/1.91,-1/1.03/2.06,0/1.48/3.19,1/1.7/3.43,2/1.91/3.59,3/2.06/3.7,4/3.19/3.78,5/3.43/3.84,6/3.59/3.88}{
    \pgfmathsetmacro{\xx}{3.04+.51*\i}
    \node[firsthit] at (\xx,\y) {};
    \node[laterhit] at (\xx,\z) {};
  }
\end{scope}
\end{tikzpicture}
\caption{Choosing the crossing level in \eqref{eq:crossing}.
The first crossing of $l_1$ (blue circles) occurs earlier than those of
$l_2$ and $l_3$ (orange squares). The latter two levels lie in the same jump
and give the same translate. If this persists as $\gamma\downarrow0$,
the limiting values at $m=-1$ and $m=0$ on the row $n=0$ differ
by at least $l_3-l_2$.}
\label{fig:crossing}
\end{figure}

To determine this translation for each $\gamma=\gamma_j$, we follow
the front along the row $n=0$. Since $m\mapsto Y^\gamma_{0,m}$ may
jump across $l$, we shift the entire front so that the first site
on this row with value at least $l$ lies at $m=0$
(Figure~\ref{fig:crossing}). Thus we set
\begin{equation}\label{eq:crossing}
 m_\gamma(l):=\min\{m\in\Z:Y^\gamma_{0,m}\ge l\},\qquad
 \widetilde Y^{\gamma,l}_{n,m}:=Y^\gamma_{n,m+m_\gamma(l)} .
\end{equation}
The minimum exists by admissibility of $m\mapsto Y^\gamma_{0,m}$,
and by construction $\widetilde Y^{\gamma,l}_{0,-1}<l\le\widetilde Y^{\gamma,l}_{0,0}$.
Translation preserves \eqref{eq:array}, so
$\F(\widetilde Y^{\gamma_j,l};a_j)=0$ for every $l$.

For fixed $\gamma$, the first crossing index $m_\gamma(l)$ is
nondecreasing in $l$. Hence $\widetilde Y^{\gamma,l}_{n,m}$ is also
nondecreasing in $l$ at every site. To preserve this order in the
limit, we select a common subsequence for all levels.

\begin{lemma}[Simultaneous limits]\label{lem:simultaneous}
After passage to a single ($l$-independent) subsequence, still indexed by $j$, the limits
\[
 \widetilde X^l_{n,m}:=\lim_{j\to\infty}\widetilde Y^{\gamma_j,l}_{n,m}
\]
exist for all $0<l<1/2$ and $(n,m)\in\grid$.
The limits $\widetilde X^l$ solve $\F(\widetilde X^l;a_*)=0$,
are nondecreasing in $l$ and satisfy
\begin{equation}\label{eq:limitorder}
 \widetilde X^l_{0,-1}\le l\le\widetilde X^l_{0,0},\qquad
 \widetilde X^l_{n,m}\le\widetilde X^l_{n,m+1},\qquad
 \widetilde X^l_{n,m}\le\widetilde X^l_{n',m'}
\end{equation}
for all $n,n'\in\Zs$ with $n<n'$ and all $m,m'\in\Z$.
\end{lemma}
\begin{proof}
Apply Lemma~\ref{lem:selection} on $I=(0,1/2)$ with $\mathcal I=\grid$ and
\[
 f_{j,(n,m)}(l):=\widetilde Y^{\gamma_j,l}_{n,m}.
\]
This gives all the asserted limits and preserves the order in $l$.
Since $a_j\to a_*$ and each site has only four neighbours,
\eqref{eq:array} passes to the limit. The first two inequalities in
\eqref{eq:limitorder} follow from the crossing condition and monotonicity
in $m$. The comparison just after \eqref{eq:translated-front} gives
the last inequality.
\end{proof}

\begin{figure}[t]
\centering
\begin{tikzpicture}[>=stealth,font=\small,x=1cm,y=1cm,line join=round]
\definecolor{uppercut}{RGB}{198,76,0}
\tikzset{lowercut/.style={normal,semithick},
         uppercutline/.style={uppercut,semithick},
         othercut/.style={black!45,thin},
         endpoint/.style={mlevel,densely dashed,thin}}
\foreach \panel/\offset/\title in {0/0/{(a) Translated front},
    1/5.15/{(b) Discrete profile},2/10.3/{(c) Transverse transition}}{
  \begin{scope}[xshift=\offset cm]
    \node at (2.08,6.12) {\title};
    \draw[coordaxis] (0,0)--(4.27,0) node[right,inner sep=2pt] {$n$};
    \draw[coordaxis] (0,0) node[left,black] {$0$}--(0,5.77);
    \draw[black!22] (0,5.5) node[left,black] {$1$}--(4.09,5.5);
    \draw[black!55,densely dotted] (2.04,0)--(2.04,5.5);
    \draw[black!55,thin,dashed] (0,2.475) node[left,black] {$l$}--(4.09,2.475);
    \foreach \idx/\tick/\base/\amp in {
       -2/{-2\hs}/.45/.35,-1/{-\hs}/1.20/.38,0/0/2.25/.59,
       1/{\hs}/3.42/.54,2/{2\hs}/4.46/.44}{
      \pgfmathsetmacro{\xx}{2.04+.84*\idx}
      \draw[black!60,thin] (\xx,0)--++(0,-.055)
         node[below,black,font=\footnotesize,inner sep=2pt] {$\tick$};
      \pgfmathtruncatemacro{\site}{\idx+2}
      \coordinate (u\site) at (\xx,{1.1*\base});
      \coordinate (Q\site) at (\xx,{1.1*(\base-\amp)});
      \coordinate (U\site) at (\xx,{1.1*(\base+\amp)});
      \foreach \name/\finiteoffset/\limitoffset in {
        lo/-.96/-.65,blue/-.36/-.25,orange/.36/.25,hi/.96/.65}{
        \ifnum\panel=0
          \pgfmathsetmacro{\yy}{\base+\amp*\finiteoffset}
        \else
          \pgfmathsetmacro{\yy}{\base+\amp*\limitoffset}
        \fi
        \coordinate (\name\site) at (\xx,{1.1*\yy});
      }
    }
    \ifnum\panel=1
      \draw[normal,semithick] (u0)--(u1)--(u2)--(u3)--(u4);
      \foreach \i in {0,...,4} \fill[normal] (u\i) circle (1.95pt);
      \node[normal,below right,inner sep=3pt] at (u2) {$u_0=l$};
    \else
      \ifnum\panel=0
        \foreach \y/\sty/\m in {5.10/othercut/4,4.67/uppercutline/0,
                                4.24/lowercut/-1,3.81/othercut/-5}
          \draw[\sty] (.18,\y)--(.65,\y) node[right,black,font=\footnotesize] {$m=\m$};
        \fill[black!55] (.415,5.10) +(-1.2pt,-1.2pt) rectangle +(1.2pt,1.2pt);
        \fill[uppercut] (.415,4.67) +(-1.65pt,-1.65pt) rectangle +(1.65pt,1.65pt);
        \fill[normal] (.415,4.24) circle (1.7pt);
        \fill[black!55] (.415,3.81) circle (1.25pt);
      \else
        \draw[endpoint] (Q0)--(Q1)--(Q2)--(Q3)--(Q4);
        \draw[endpoint] (U0)--(U1)--(U2)--(U3)--(U4);
        \foreach \i in {0,...,4}
          \fill[mlevel] (Q\i) circle (1.2pt) (U\i) circle (1.2pt);
        \node[mlevel,above left,inner sep=2pt] at (U3) {$U$};
        \node[mlevel,below right,inner sep=2pt] at (Q3) {$Q$};
      \fi
      \foreach \name/\sty in {lo/othercut,hi/othercut,blue/lowercut,orange/uppercutline}
        \draw[\sty] (\name0)--(\name1)--(\name2)--(\name3)--(\name4);
      \foreach \i in {0,...,4}{
        \fill[black!55] (lo\i) circle (1.25pt);
        \fill[black!55] (hi\i) +(-1.2pt,-1.2pt) rectangle +(1.2pt,1.2pt);
        \pgfmathsetlengthmacro{\rad}{(1.95-.2*abs(\i-2))*1pt}
        \fill[normal] (blue\i) circle (\rad);
        \fill[uppercut] (orange\i) +(-\rad,-\rad) rectangle +(\rad,\rad);
      }
    \fi
  \end{scope}
}
\node at (2.04,-.96) {$\widetilde Y^{\gamma_j,l}_{n,m}$};
\draw[->,semithick] (3.45,-.96)--(5.43,-.96) node[midway,above] {$\gamma_j\downarrow0$};
\node at (7.19,-.96) {$\widetilde X^l_{n,m}=u_n$};
\node at (9.67,-.96) {or};
\node at (12.34,-.96) {$Q_n\le\widetilde X^l_{n,m}\le U_n$};
\begin{scope}[font=\footnotesize]
  \node at (2.04,-1.62)
    {$\textcolor{normal}{\widetilde Y^{\gamma_j,l}_{0,-1}}<l\le
      \textcolor{uppercut}{\widetilde Y^{\gamma_j,l}_{0,0}}$};
  \node at (7.19,-1.62)
    {$\widetilde X^l_{0,-1}=l=\widetilde X^l_{0,0}$};
  \node at (12.34,-1.62)
    {$\textcolor{mlevel}{Q_0}\le\textcolor{normal}{\widetilde X^l_{0,-1}}
      \le l\le\textcolor{uppercut}{\widetilde X^l_{0,0}}\le\textcolor{mlevel}{U_0}$};
\end{scope}
\end{tikzpicture}
\caption{The crossing condition in Lemma~\ref{lem:dichotomy}, with
the separation between profiles exaggerated. At $n=0$ the blue and
orange points in (a) bracket $l$. In (b) they coincide at $u_0=l$.
In (c) they still bracket $l$ between the limiting profiles $Q$ and $U$.}
\label{fig:normal-limits}
\end{figure}
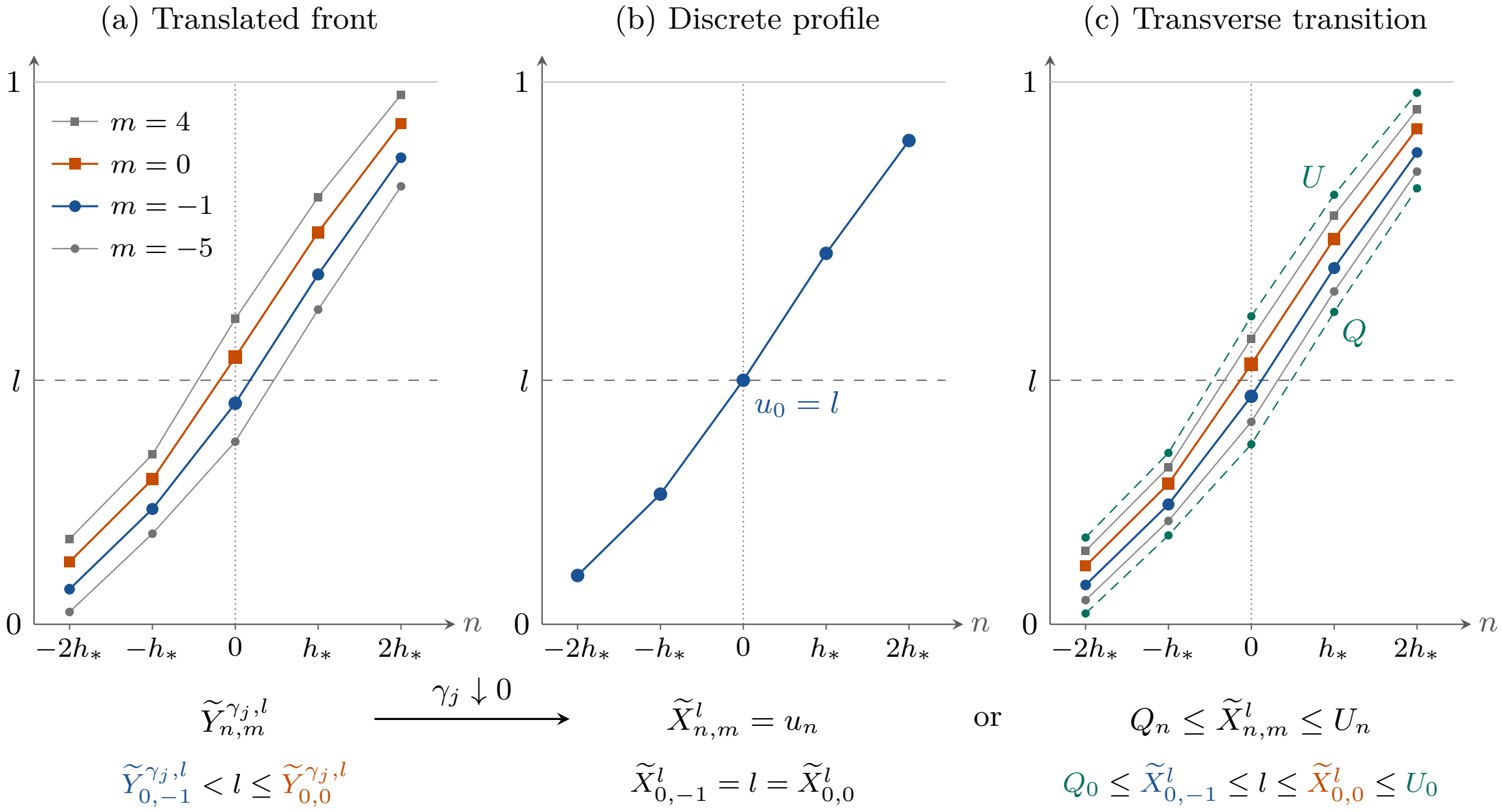

For each fixed $l$, monotonicity in \eqref{eq:limitorder} gives two
limits as $m\to\pm\infty$. Viewed as
functions of $n$ (Figure~\ref{fig:normal-limits}), both limits are
discrete profiles at $a_*$, whether or not they coincide. This
determines $a_*$ by maximality of $A$.

\begin{lemma}[The limiting parameter and the two alternatives]\label{lem:dichotomy}
We have $a_*=A$. For each $0<l<1/2$ precisely one of the following holds.
\begin{enumerate}[label=\textup{(\roman*)},itemsep=2pt]
\item There is a discrete profile $u$ at $A$ with $u_0=l$ such that
$\widetilde X^l_{n,m}=u_n$ for every $(n,m)\in\grid$.
\item $\widetilde X^l$ is a transverse transition at $A$
in the sense of Definition~\ref{def:transition}.
\end{enumerate}
\end{lemma}
\begin{proof}
Fix $0<l<1/2$. If $\widetilde X^l$ is independent of $m$, put
$u_n:=\widetilde X^l_{n,0}$. Then
\eqref{eq:array} reduces to \eqref{eq:normal} and
\eqref{eq:limitorder} gives $u_n\le u_{n'}$ for $n<n'$ and $u_0=l$.
Since $g(l;a_*)\ne0$, $u$ is nonconstant and Lemma~\ref{lem:ends}
gives a discrete profile at $a_*$.

If $\widetilde X^l$ depends on $m$, put $Q_n:=\inf_m\widetilde X^l_{n,m}$ and
$U_n:=\sup_m\widetilde X^l_{n,m}$. These are the limits at $-\infty$ and
$+\infty$ by monotonicity, and $Q\ne U$. Passing to each limit
in \eqref{eq:array} gives \eqref{eq:normal}, since the finite shifts
in $m$ do not affect either limit. Taking the supremum in $m$ and the infimum in $m'$ in
\eqref{eq:limitorder} gives $Q_n\le U_n\le Q_{n'}$ for $n<n'$.
Both sequences are nondecreasing. Constancy of either would force
equality of the two, so Lemma~\ref{lem:ends} gives two discrete profiles at $a_*$.
Lemma~\ref{lem:comparison} then yields $Q<U$.

In either case, there is a discrete profile at $a_*$, so $a_*\le A$
by maximality of $A$. Since $a_*\ge A$ by construction, we have $a_*=A$.
\end{proof}

A single crossing level suffices to identify $a_*$, but the limit at
that level may still be independent of $m$. If this happened at every
level, varying $l$ would give an ordered family of discrete profiles
at $A$, distinguished by their values $u_0=l$. We now use ordered
isolation to rule out such a family.

\begin{lemma}[Persistence of transverse variation]\label{lem:variation}
If ordered isolation holds at $A$, then for some $0<l<1/2$ the limit
$\widetilde X^l$ of Lemma~\ref{lem:simultaneous} depends on $m$.
\end{lemma}
\begin{proof}
Suppose every $\widetilde X^l$ is independent of $m$. Take
$l_j:=1/4-1/(8(j+1))$ for $j\ge0$. By Lemma~\ref{lem:dichotomy},
$u^j_n:=\widetilde X^{l_j}_{n,0}$ defines a discrete profile at $A$
with $u^j_0=l_j$. By Lemma~\ref{lem:simultaneous} these profiles increase to
a pointwise limit $u$. It solves the discrete profile equation at $A$
and $u_0=1/4$, so it too is a discrete profile by Lemma~\ref{lem:ends}.

Convergence is uniform. Given $\eps>0$, take $N\in\Zs$ positive with $u_{-N}<\eps$
and $u_N>1-\eps$. For large $j$ we have $u^j_N>1-2\eps$.
Thus $0\le u_n-u^j_n\le u_{-N}<\eps$ for $n\le-N$ and
$0\le u_n-u^j_n\le1-u^j_N<2\eps$ for $n\ge N$. On $|n|<N$
convergence is uniform by finiteness. Since $u^j\le u$, ordered
isolation gives $u^j=u$ for all large $j$, contradicting $u^j_0<u_0$.
\end{proof}

\begin{proof}[Proof of Proposition~\ref{prop:extract}]
Choose $l$ as in Lemma~\ref{lem:variation}. Since $\widetilde X^l$
depends on $m$, Lemma~\ref{lem:dichotomy}\textup{(ii)} gives a
transverse transition $X=\widetilde X^l$ at $A$.
\end{proof}

\section{Exclusion of a transverse transition}\label{sec:bend}

To prove Proposition~\ref{prop:exclude}, assume ordered isolation at $A$
and suppose that a transverse transition $X$ connects $Q<U$ at $A$.
We first use the gap between $Q$ and $U$ to give conditions under
which all transverse translates $Y^\theta$ of a strict supersolution
$Y$ lie above $X$. Using only $U$, we then construct such a family
with the following property. For some fixed $\zeta<U_0$ and each $m\in\Z$
we can choose $\theta$ with $Y^\theta_{0,m}=\zeta$. This is impossible
since $X_{0,m}\to U_0>\zeta$ as $m\to+\infty$.

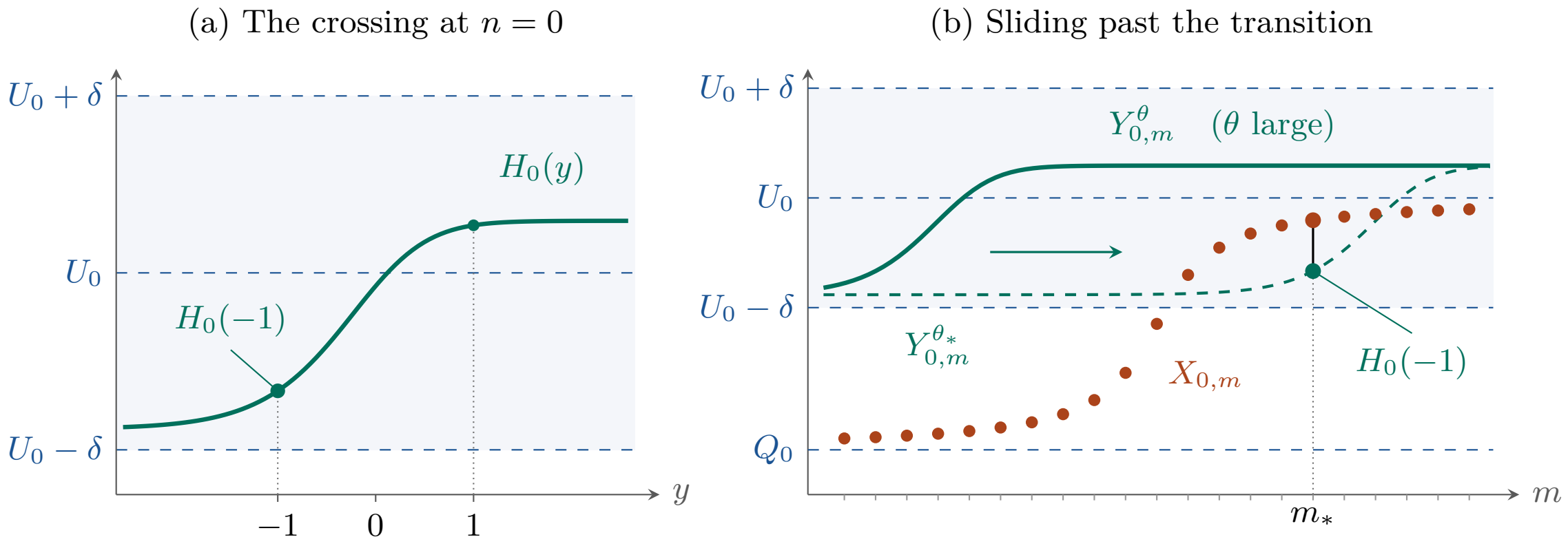
\begin{figure}[t]
\centering
\begin{tikzpicture}[>=stealth,font=\small]
\def\crossH#1{(tanh((#1)-.12)-.5*(tanh((#1)-.12))^2)}
\begin{scope}[x=.94cm]
 \node at (0,4.52) {(a) The crossing at $n=0$};
 \fill[normal!5] (-2.65,.43) rectangle (2.65,3.83);
 \foreach \h/\lab in {.43/{U_0-\delta},2.13/{U_0},3.83/{U_0+\delta}}
   \draw[normal,dashed,thin] (-2.65,\h) node[left] {$\lab$}--(2.65,\h);
 \draw[coordaxis] (-2.65,0)--(2.9,0) node[right] {$y$};
 \draw[coordaxis] (-2.65,0)--(-2.65,4.09);
 \foreach \x in {-1,0,1}
   \draw[black!65] (\x,0)--(\x,-.07) node[below,black] {$\x$};
 \foreach \x in {-1,1}
   \draw[black!55,densely dotted] (\x,0)--(\x,{2.13+\crossH{\x}});
 \draw[mlevel,very thick] plot[domain=-2.58:2.58,samples=90]
   (\x,{2.13+\crossH{\x}});
 \node[mlevel] at (1.7,3.13) {$H_0(y)$};
 \fill[mlevel] (-1,{2.13+\crossH{-1}}) circle (2pt);
 \draw[mlevel,thin] (-1,{2.13+\crossH{-1}})--(-1.48,1.39)
   node[above] {$H_0(-1)$};
 \fill[mlevel] (1,{2.13+\crossH{1}}) circle (1.6pt);
\end{scope}
\begin{scope}[shift={(4.15cm,0)}]
 \node at (3.3,4.52) {(b) Sliding past the transition};
 \def\slideU{2.85}
 \def\slideScale{.62}
 \pgfmathsetmacro{\slideTop}{\slideU+1.7*\slideScale}
 \pgfmathsetmacro{\slideBottom}{\slideU-1.7*\slideScale}
 \fill[normal!5] (0,\slideBottom) rectangle (6.58,\slideTop);
 \draw[coordaxis] (0,0)--(6.83,0) node[right] {$m$};
 \draw[coordaxis] (0,0)--(0,4.09);
 \foreach \h/\lab in {.43/Q_0,\slideBottom/{U_0-\delta},\slideU/U_0,\slideTop/{U_0+\delta}}
   \draw[normal,dashed,thin] (0,\h) node[left] {$\lab$}--(6.58,\h);
 \draw[mlevel,very thick] plot[domain=.15:6.55,samples=90]
   (\x,{\slideU+\slideScale*\crossH{(\x-1.4)/.75}});
 \draw[mlevel,thick,dashed] plot[domain=.15:6.55,samples=90]
   (\x,{\slideU+\slideScale*\crossH{(\x-5.6)/.75}});
 \node[mlevel] at (3.98,3.55) {$Y^\theta_{0,m}$\quad($\theta$ large)};
 \node[mlevel] at (1.25,1.42) {$Y^{\theta_*}_{0,m}$};
 \draw[mlevel,->,semithick] (1.75,2.33)--(3.02,2.33);
 \foreach \m in {-10,...,10}{
    \draw[black!40] ({3.35+.30*\m},0)--++(0,-.055);
    \fill[transverse] ({3.35+.30*\m},{.43+(\slideU-.43)*(.5+atan(.70*\m)/180)}) circle (1.65pt);
 }
 \node[transverse] at (3.82,1.14) {$X_{0,m}$};
 \coordinate (belowU) at (4.85,{\slideU+\slideScale*\crossH{-1}});
 \coordinate (aboveH) at (4.85,{.43+(\slideU-.43)*(.5+atan(3.5)/180)});
 \draw[black!55,densely dotted] (4.85,0) node[below,black] {$m_*$}--(belowU);
 \draw[black,semithick] (belowU)--(aboveH);
 \fill[mlevel] (belowU) circle (2.15pt);
 \fill[transverse] (aboveH) circle (2.15pt);
 \draw[mlevel,thin] (belowU)--(5.8,1.55) node[below] {$H_0(-1)$};
\end{scope}
\end{tikzpicture}
\caption{Sliding at $n=0$. (a) The graph of $H_0$ crosses $U_0$
within the shaded band. (b) Decreasing $\theta$ shifts the graph of
$Y^\theta_{0,m}=H_0(\eps m+\theta)$ to the right. For $\theta_*=-1-\eps m_*$ the black segment has length
$X_{0,m_*}-H_0(-1)$ for large $m_*$. This tends to $U_0-\zeta>0$ by
\eqref{eq:below}, whereas sliding gives $U_0\le\zeta$.}
\label{fig:slide}
\end{figure}

To implement this strategy, let $H\colon\R\to\seqR$ be a uniformly
continuous curve. For $\eps>0$ set
\begin{equation}\label{eq:translate}
 Y^\theta_{n,m}:=H_n(\eps m+\theta),\qquad \theta\in\R,\qquad
 Y:=Y^0 .
\end{equation}
Our goal is to prove that $X\le Y^\theta$ for every $\theta\in\R$.
We first establish this inequality for large $\theta$. We then decrease
$\theta$, sliding $Y^\theta$ towards larger $m$ while keeping $X$
fixed (Figure~\ref{fig:slide}(b)).

For a finite interval $J\subset\Zs$ containing zero and a tolerance
$\delta>0$, we require
\begin{equation}\label{eq:fit}
 \sup_{y\in\R}\norm{H(y)-U}_\infty<\delta,\qquad
 H_n(y)>U_n\quad(n\in J,\ y\ge1).
\end{equation}
On $J$ the gap between $Q$ and $U$ has a positive minimum. For small
$\delta$ the first bound places every translate above $X$ on $J$ for
sufficiently negative $m$, where $X_{\cdot,m}$ approaches $Q$. For the
remaining $m$ we take $\theta$ large enough that $\eps m+\theta\ge1$
and apply the second bound.

To continue the slide, we require each $Y^\theta$ to be a \emph{uniformly
strict supersolution} of \eqref{eq:array}, meaning that for some $\kappa>0$
\begin{equation}\label{eq:strict}
 \F(Y^\theta;A)_{n,m}\le-\kappa
 \qquad ((n,m)\in\grid,\ \theta\in\R).
\end{equation}
Whenever $X\le Y^\theta$, this bound ensures a uniform gap between
$X$ and $Y^\theta$. By uniform continuity of $H$ we can then decrease
$\theta$ further without losing the order.

\begin{proposition}[Sliding, see {\S}\ref{sec:slide}]\label{prop:slide}
Let $X$ be a transverse transition at $A$ with limits $Q<U$.
There exist a finite interval $J\subset\Zs$ containing zero and a number $\delta>0$
such that, for every uniformly continuous $H\colon\R\to\seqR$
and $\eps,\kappa>0$ satisfying \eqref{eq:fit} and \eqref{eq:strict}, we have
$X\le Y^\theta$ for all $\theta\in\R$.
\end{proposition}

For $J,\delta$ as in Proposition~\ref{prop:slide}, we now impose one further condition,
\begin{equation}\label{eq:below}
 \zeta:=H_0(-1)<U_0 .
\end{equation}
Fix $y\in\R$. With $\theta=y-\eps m$, Proposition~\ref{prop:slide}
gives $X_{n,m}\le H_n(y)$ for every $m$. Letting $m\to+\infty$ yields
$U\le H(y)$ by \eqref{eq:interlace}. At $y=-1$ this gives the
contradiction $U_0\le H_0(-1)=\zeta<U_0$.

It remains to construct $H$ satisfying \eqref{eq:fit}--\eqref{eq:below}.
In particular, $H_0$ must cross $U_0$ between
$y=-1$ and $y=1$ (Figure~\ref{fig:slide}(a)). A crucial ingredient is
the sign of the defect at $U$ established in Proposition~\ref{prop:sign}.

\begin{proposition}[Construction near a single discrete profile, see {\S}\ref{sec:correction}]\label{prop:build}
Let $U$ be a discrete profile at $A$ whose defect $b$ in
\eqref{eq:family} satisfies $b(t)<0$ for all sufficiently small real
$t\ne0$. For every finite interval $J\subset\Zs$ containing zero
and every $\delta>0$ there exist a uniformly continuous curve
$H\colon\R\to\seqR$ and $\eps,\kappa>0$ satisfying
\eqref{eq:fit}--\eqref{eq:below}.
\end{proposition}

\begin{proof}[Proof of Proposition~\ref{prop:exclude}]
Suppose that $X$ connects $Q<U$ at $A$ and take $J,\delta$ from
Proposition~\ref{prop:slide}. By ordered isolation and
Proposition~\ref{prop:sign}, the defect at $U$ has the sign required
by Proposition~\ref{prop:build}. The resulting family satisfies
\eqref{eq:fit}--\eqref{eq:below}, giving the contradiction
derived above.
\end{proof}

\subsection{Sliding the family}\label{sec:slide}

To prove Proposition~\ref{prop:slide}, fix a transverse transition
$X$ at $A$ with limits $Q<U$. Given a uniformly continuous curve
$H\colon\R\to\seqR$ and $\eps>0$, we consider the set of shifts
in \eqref{eq:translate} for which the comparison holds,
\begin{equation}\label{eq:slide-set}
 \mathcal T:=\{\theta\in\R:X\le Y^\theta\}.
\end{equation}
This set is closed by continuity of $H$. We will show that it is
nonempty and open, so the connectedness of $\R$ gives the desired
identification $\mathcal T=\R$.
We do not require $H$ to be monotone in $y$.

To prove nonemptiness, we first reduce the comparison to a finite strip
$J\times\Z$. Outside this strip, $X$ and any supersolution sufficiently
close to $U$ lie near the same stable state. We apply the following
lemma to each translate $Y^\theta$ with the same $\kappa>0$ from
\eqref{eq:strict}.

\begin{lemma}[Comparison on the tails]\label{lem:tailorder}
Let $X$ be a transverse transition at $A$ with limits $Q<U$.
There exist a finite interval $J\subset\Zs$ containing zero and a number $0<\delta<1$
with the following property. Suppose
$Y\in\ell^\infty(\grid;\R)$ satisfies $\sup_{n,m}|Y_{n,m}-U_n|<\delta$
and, for some $\kappa>0$, $\F(Y;A)_{n,m}\le-\kappa$ at every site.
If $X\le Y$ on $J\times\Z$, then $X\le Y$ on $\grid$.
\end{lemma}
\begin{proof}
Choose $0<\delta<1$ so that $g(\cdot;A)$ decreases on $[-2\delta,2\delta]$
and $[1-2\delta,1+2\delta]$. Choose a positive $N\in\Zs$ such that
$U_{-N}<\delta$ and $Q_N>1-\delta$, and set $J=[-N,N]\cap\Zs$.
Since $Q_n\le X_{n,m}\le U_n$
and $|Y_{n,m}-U_n|<\delta$, both values lie in the first interval
for $n<-N$ and in the second for $n>N$.

Put $Z=X-Y$ and $M=\sup_{n,m} Z_{n,m}$. Bounding each neighbouring
value of $Z$ by $M$ as in \eqref{eq:extrema} gives
\[
 \kappa\le\F(X;A)_{n,m}-\F(Y;A)_{n,m}
 \le4d(M-Z_{n,m})+g(X_{n,m};A)-g(Y_{n,m};A).
\]
If $Z\le0$ on $J\times\Z$ but $M>0$, choose $(n_j,m_j)$ with
$Z_{n_j,m_j}\to M$. Eventually $n_j\notin J$ and $Z_{n_j,m_j}>0$,
so the reaction difference is nonpositive. This would give $\kappa\le0$.
Thus $M\le0$.
\end{proof}

On the finite interval $J$ we can choose $\delta$ smaller than the
gap between $Q$ and $U$. This allows us to start the slide.

\begin{lemma}[Nonemptiness of $\mathcal T$]\label{lem:slide-nonempty}
Let $X$ be a transverse transition at $A$ with limits $Q<U$.
There exist a finite interval $J\subset\Zs$ containing zero and a number
$0<\delta<1$ with the following property. If a uniformly continuous
curve $H\colon\R\to\seqR$ and $\eps,\kappa>0$ satisfy \eqref{eq:fit}
and \eqref{eq:strict}, then $\mathcal T$ in \eqref{eq:slide-set}
contains all sufficiently large $\theta$. In particular,
$\mathcal T\ne\varnothing$.
\end{lemma}
\begin{proof}
Take $J,\delta$ from Lemma~\ref{lem:tailorder}. Since $J$ is finite
and $Q<U$, we may decrease $\delta$ so that
\[
 0<\delta<\tfrac12\min_{n\in J}(U_n-Q_n).
\]
Since $X_{n,m}\to Q_n$ as $m\to-\infty$, we can choose $m_0\in\Z$
so that for every $\theta\in\R$ the first bound in \eqref{eq:fit} gives
\[
 X_{n,m}<\tfrac12(Q_n+U_n)<U_n-\delta<Y^\theta_{n,m}
 \qquad(n\in J,\ m<m_0).
\]
For $\theta\ge1-\eps m_0$ and $m\ge m_0$ we have $\eps m+\theta\ge1$,
so the second bound in \eqref{eq:fit} gives $X_{n,m}\le U_n<Y^\theta_{n,m}$
for $n\in J$. Thus $X\le Y^\theta$ on $J\times\Z$. By \eqref{eq:strict}
and Lemma~\ref{lem:tailorder} we obtain $[1-\eps m_0,\infty)\subset\mathcal T$.
\end{proof}

To prove openness of $\mathcal T$, we need a gap between $X$ and
$Y^\theta$ that is uniform in $(n,m)$. The next lemma quantifies
this gap in terms of $\kappa$ from \eqref{eq:strict}.

\begin{lemma}[Uniform separation]\label{lem:ordergap}
Let $X$ be a transverse transition at $A$ and let $\kappa>0$.
Suppose $Y\in\ell^\infty(\grid;\R)$ satisfies $X\le Y\le2$ and
$\F(Y;A)_{n,m}\le-\kappa$ at every site. Then
\[
 Y_{n,m}-X_{n,m}\ge\frac{\kappa}{4d+13}
 \qquad (n,m)\in\grid.
\]
\end{lemma}
\begin{proof}
On $[0,2]$ we have $g'(s;A)=-3s^2+2(1+A)s-A\ge-13$.
Since $0\le X\le Y\le2$, the mean value theorem gives
$g(X;A)-g(Y;A)\le13(Y-X)$ pointwise. Each neighbour value of
$X-Y$ is nonpositive, so \eqref{eq:array} gives
\[
 \kappa\le\F(X;A)_{n,m}-\F(Y;A)_{n,m}
 \le (4d+13)(Y_{n,m}-X_{n,m}).
\]
\end{proof}

\begin{lemma}[Openness of $\mathcal T$]\label{lem:slide-open}
Let $X$ be a transverse transition at $A$ and let $H\colon\R\to\seqR$
be uniformly continuous with $H(y)\le2$ for all $y\in\R$.
If \eqref{eq:strict} holds for $\eps,\kappa>0$, then
$\mathcal T$ in \eqref{eq:slide-set} is open in $\R$.
\end{lemma}
\begin{proof}
Fix $\theta\in\mathcal T$. Since $X\le Y^\theta\le2$,
\eqref{eq:strict} and Lemma~\ref{lem:ordergap} give a gap of at least
$\kappa/(4d+13)$.
By uniform continuity of $H$, for all sufficiently small $|h|$ we have
$\sup_y\norm{H(y+h)-H(y)}_\infty<\kappa/(4d+13)$.
Hence $Y^{\theta+h}\ge X$, so $\theta+h\in\mathcal T$.
\end{proof}

\begin{proof}[Proof of Proposition~\ref{prop:slide}]
Choose $J,\delta$ as in Lemma~\ref{lem:slide-nonempty} and suppose
that \eqref{eq:fit} and \eqref{eq:strict} hold. Then $\mathcal T$
is nonempty. Since $\delta<1$ and $U\le1$, \eqref{eq:fit} gives
$H(y)\le2$ for every $y$, so Lemma~\ref{lem:slide-open} gives
openness. Continuity of $H$ makes $\mathcal T$ closed, and hence
$\mathcal T=\R$ by connectedness.
\end{proof}

\subsection{Construction of the supersolutions}\label{sec:correction}

To prove Proposition~\ref{prop:build}, fix $U,J,\delta$ as in its
statement. We seek a curve of the form
\begin{equation}\label{eq:barrier}
 H(y)=Z^{(0)}(y)+\eps Z^{(1)}(y)+\eps^2 Z^{(2)}(y),\qquad y\in\R,
\end{equation}
where each $Z^{(j)}\colon\R\to\seqR$ is bounded with bounded
derivatives through order three. In $Z^{(j)}_n(y)$ the superscript records the order in
$\eps$ and the subscript denotes the lattice site.
The leading term $Z^{(0)}$ will provide the closeness and order
in \eqref{eq:fit} and \eqref{eq:below}. The two corrections will give
the uniform strictness in \eqref{eq:strict}.

\begin{figure}[t]
\centering
\begin{tikzpicture}[>=stealth,font=\small]
\begin{scope}[x=1.85cm,y=1.35cm]
 \pgfmathsetmacro{\sampleh}{0.95}
 \pgfmathsetmacro{\samplet}{tanh(\sampleh)}
 \pgfmathsetmacro{\midheight}{-.5*\samplet^2}
 \coordinate (leftsample) at (-\sampleh,{\midheight-\samplet});
 \coordinate (rightsample) at (\sampleh,{\midheight+\samplet});
 \coordinate (midchord) at (0,\midheight);
 \draw[->] (-1.66,0)--(1.74,0) node[right] {$y$};
 \draw[->] (0,-1.69)--(0,1.02) node[above] {$T(y)/\rho$};
 \draw[gray,dotted] (leftsample)--(-\sampleh,0) node[above,black] {$-h$}
                     (rightsample)--(\sampleh,0) node[below,black] {$h$};
 \draw[gray,dashed,thick] plot[domain=-1.58:1.58,samples=81]
   (\x,{tanh(\x)}) node[above left] {$\tanh y$};
 \draw[normal,thick] plot[domain=-1.58:1.58,samples=81]
   (\x,{tanh(\x)-.5*(tanh(\x))^2});
 \draw[transverse,thick] (leftsample)--(rightsample);
 \draw[transverse,very thick] (0,0)--(midchord);
 \fill[transverse] (midchord) circle(1.6pt)
   node[below right] {$-\tfrac12\tanh^2 h$};
 \fill[normal] (leftsample) circle(1.6pt) (rightsample) circle(1.6pt)
               (0,0) circle(1.6pt);
\end{scope}
\begin{scope}[shift={(7.1cm,0)},x=1.08cm,y=1.35cm]
 \draw[->] (-2.85,0)--(2.98,0) node[right] {$\eps m$};
 \draw[->] (0,-1.69)--(0,1.02) node[above] {$T(\eps m+\theta)/\rho$};
 \draw[gray,dotted] (-2.7,.5)--(2.7,.5) (-2.7,-1.5)--(2.7,-1.5);
 \foreach \a in {-.9,.9}{
 \draw[transverse,dashed,thick] plot[domain=-2.7:2.7,samples=70]
  (\x,{tanh(\x-\a)-.5*(tanh(\x-\a))^2});}
 \draw[normal,thick] plot[domain=-2.7:2.7,samples=70]
  (\x,{tanh(\x)-.5*(tanh(\x))^2});
 \draw[->,transverse,thick] (.42,-.92)--(2.44,-.92)
 node[midway,below] {$\theta$ decreasing};
\end{scope}
\end{tikzpicture}
\caption{Left: bending the symmetric phase (dashed) preserves its slope
at the crossing and gives it negative curvature there. The midpoint
of the chord lies $\tfrac12\tanh^2 h$ below the origin.
Right: decreasing $\theta$ moves the crossing to the right.
The solid curve has $\theta=0$.}
\label{fig:phase}
\end{figure}
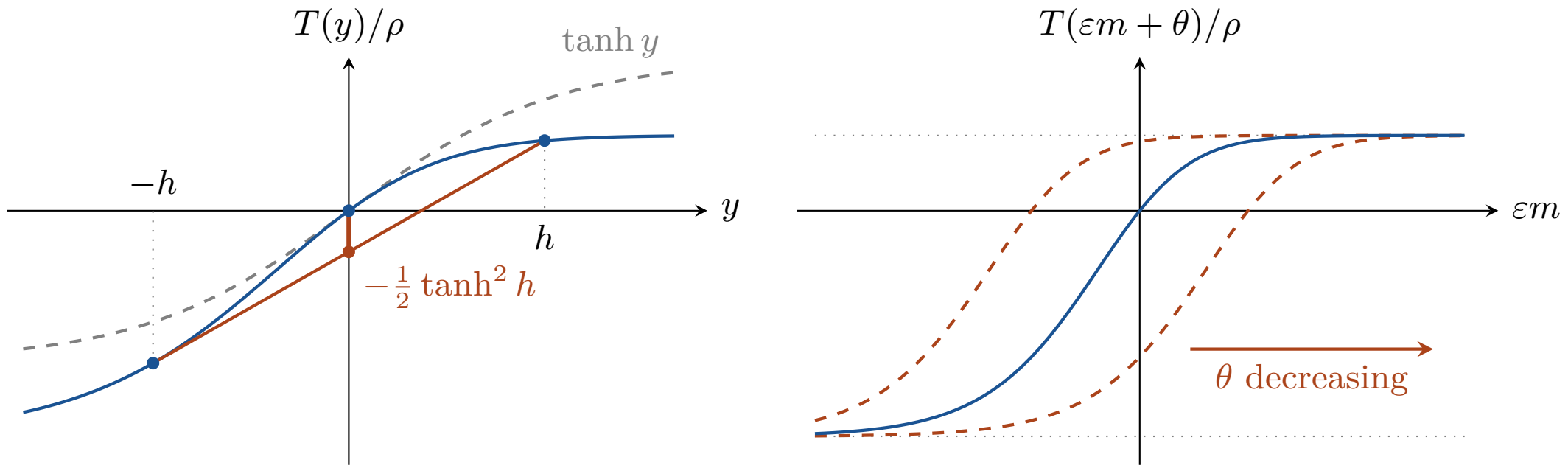

Throughout this subsection we restrict $V(t)$ and $b(t)$ to real $t$.
We obtain $Z^{(0)}$ by following the curve $V$ of Proposition~\ref{prop:family}\textup{(ii)}
through $U$. For a small amplitude $\rho>0$ we set
\begin{equation}\label{eq:shape}
 Z^{(0)}(y):=V(T(y)),\qquad T(y):=\rho\big(\tanh y-\tfrac12\tanh^2 y\big).
\end{equation}
The quadratic term preserves the slope $T'(0)=\rho$ of the symmetric
phase $\rho\tanh y$ but gives $T''(0)=-\rho$. This negative curvature
gives the leading term in the expansion of $Z^{(2)}_0(0)$
in Lemma~\ref{lem:bend}.
We refer to $y=0$, the unique zero of $T$, as the
\emph{phase crossing} (Figure~\ref{fig:phase}). Here
$Z^{(0)}(0)=U$ independently of $\eps$, whereas the crossing of
$U_0$ by the corrected curve $H_0(y)$ can depend on $\eps$.
For the translates \eqref{eq:translate} the phase crossing occurs
at $m=-\theta/\eps$, which need not be an integer.

The phase $T(y)$ has the sign of $y$ and satisfies
\[
 \tfrac12\rho|\tanh y|\le |T(y)|\le\tfrac32\rho .
\]
Since $V(0)=U$ and $V'(0)>0$, taking $\rho$ small keeps $Z^{(0)}$ close
to $U$ and places $Z^{(0)}(y)$ above $U$ on $J$ for $y\ge1$ and
below $U$ there for $y\le-1$. With $\rho$ fixed we can take $\eps>0$
small enough to preserve these inequalities.

The difficulty lies in \eqref{eq:strict}. Each step $\nu\in\E$ replaces
$y$ by $y+\eps\nu_2$. We first expand in $\eps$ at fixed $y$ and then
set $y=\eps m+\theta$. Using \eqref{eq:family} gives
\begin{equation}\label{eq:expansion}
 \F(Y^\theta;A)_{\cdot,m}
 = b(T(y))e^{(0)}+\eps\mathcal R^{(1)}(y)
   +\eps^2\mathcal R^{(2)}(y)+O(\eps^3).
\end{equation}
Each coefficient is a sequence indexed by $n$ and depends on $m$
and $\theta$ only through $y=\eps m+\theta$.
Lemma~\ref{lem:expansion} gives the coefficients explicitly and
establishes uniformity of the remainder in $m$ and $\theta$.

The leading term vanishes at every $n\ne0$. We choose $Z^{(1)}$ to
cancel $\mathcal R^{(1)}(y)$ and $Z^{(2)}$ to make
$\mathcal R^{(2)}_n(y)=-2\rho^2$ for all $n\ne0$ and $y\in\R$.

At $n=0$ the defect $b(T(y))$ is negative by assumption except at the phase
crossing, where it vanishes. Our choice of $Z^{(2)}$ leaves
$\mathcal R^{(2)}_0(0)=-2\rho^2+Z^{(2)}_0(0)$ there.
With $v=V'(0)$ we obtain
\begin{equation}\label{eq:crossing-expansion}
 Z^{(2)}_0(0)=-\tfrac12\rho M_*\ip vv+O(\rho^2)
 \qquad\text{as }\rho\downarrow0 ,
\end{equation}
where $M_*>0$ is a \emph{transverse Melnikov constant} closely related
to the one introduced in~\cite{HHV2015} in the stability analysis of
planar lattice waves travelling with nonzero speed.

\paragraph{Order on the finite interval.}
We first verify \eqref{eq:fit} and \eqref{eq:below} for arbitrary
bounded corrections. The key is a uniform lower bound on
$|Z^{(0)}_n(y)-U_n|$ for $n\in J$ and $|y|\ge1$.

\begin{lemma}[Persistence of the order]\label{lem:fit}
For all sufficiently small $\rho>0$ and any bounded
$Z^{(1)},Z^{(2)}\colon\R\to\seqR$, the map $H$ in
\eqref{eq:barrier}--\eqref{eq:shape} satisfies \eqref{eq:fit} and
\eqref{eq:below} for all sufficiently small $\eps>0$.
\end{lemma}
\begin{proof}
As $\rho\downarrow0$, $Z^{(0)}$ tends uniformly to $U$.
Since $V'_n(0)>0$ for $n\in J$, we have for small $\rho>0$
\[
 \sup_y\norm{Z^{(0)}(y)-U}_\infty<\delta/2,\qquad
 V'_n(t)>0\quad(n\in J,\ |t|\le3\rho/2).
\]
For $|y|\ge1$ we have $|T(y)|\ge\tfrac12\rho\tanh 1$. Hence
for $n\in J$ the difference $Z^{(0)}_n(y)-U_n$ has the sign of $y$ and
\[
 |Z^{(0)}_n(y)-U_n|\ge
 \mu_J:=\min_{\substack{k\in J\\ \frac12\rho\tanh 1\le |t|\le3\rho/2}}
      |V_k(t)-U_k|>0 .
\]
Since both corrections are bounded, we can take $\eps$ small enough that
\[
 \sup_y\norm{\eps Z^{(1)}(y)+\eps^2 Z^{(2)}(y)}_\infty<\min\{\delta/2,\mu_J\}.
\]
It follows that $\sup_y\norm{H(y)-U}_\infty<\delta$. For $n\in J$
and $|y|\ge1$ the difference $H_n(y)-U_n$ has the sign of $y$.
This gives \eqref{eq:fit} and, since $0\in J$, also \eqref{eq:below}.
\end{proof}

\paragraph{The residual.}

To compute the coefficients in \eqref{eq:expansion}, recall from
\eqref{eq:frame} that a step $\pm(\sigma_{*,\ell},\tau_\ell)$ changes
$y$ by $\pm\eps\tau_\ell$. Pairing opposite steps in \eqref{eq:array}
therefore gives a difference of shifts at first order in $\eps$ and
a sum at second order. The corresponding operators on $\seqR$ are
\begin{equation}\label{eq:BC}
 \begin{aligned}
 (Bz)_n&:=d\sum_{\ell=1}^2\tau_\ell
 \big[z_{n+\sigma_{*,\ell}}-z_{n-\sigma_{*,\ell}}\big],\\
 (Cz)_n&:=\frac d2\sum_{\ell=1}^2\tau_\ell^2
 \big[z_{n+\sigma_{*,\ell}}+z_{n-\sigma_{*,\ell}}\big].
 \end{aligned}
\end{equation}
Along the curve $V$ we write $L_t:=\mathcal L(V(t);A)$ for the
linearization \eqref{eq:linearization}, so that $L_0=L$.
With $t=T(y)$ this is the linearization at $Z^{(0)}(y)$.
At each order $j=1,2$ we separate the contribution $L_t Z^{(j)}(y)$
from the terms involving only lower orders.

\begin{lemma}[Coefficients of the residual]\label{lem:expansion}
Fix $\rho>0$ sufficiently small and let $H$ be given by \eqref{eq:barrier}.
As $\eps\downarrow0$, the expansion \eqref{eq:expansion} holds with
a remainder that is uniform in $m$ and $\theta$ in the sup norm. For $y\in\R$
and $t=T(y)$ the coefficients are given by
\begin{equation}\label{eq:coefficients}
 \begin{aligned}
 \mathcal R^{(1)}(y)&=L_t Z^{(1)}(y)+B(Z^{(0)})'(y),\\
 \mathcal R^{(2)}(y)&=L_t Z^{(2)}(y)+\mathcal Q(y),\\
 \mathcal Q(y)&:=B(Z^{(1)})'(y)+C(Z^{(0)})''(y)
              +\tfrac12g''(Z^{(0)}(y);A)Z^{(1)}(y)^2 .
 \end{aligned}
\end{equation}
Products of sequences are taken pointwise.
\end{lemma}
\begin{proof}
For $\nu\in\E$ and $j=0,1,2$, Taylor's theorem gives
\[
 Z^{(j)}(y+\eps\nu_2)=Z^{(j)}(y)+\eps\nu_2(Z^{(j)})'(y)
 +\tfrac12\eps^2\nu_2^2(Z^{(j)})''(y)+O(\eps^3)
\]
uniformly in $y\in\R$ since the third derivatives are bounded.
Summing the shifted terms in \eqref{eq:array} gives
$B(Z^{(0)})'$ at first order and
$B(Z^{(1)})'+C(Z^{(0)})''$ at second order in addition to the normal
diffusion. The linear terms in the Taylor expansion of $g$ combine
with the normal diffusion to give $L_t Z^{(j)}$ at order $j=1,2$.
The quadratic term completes $\mathcal Q$, and \eqref{eq:family}
gives the leading term in \eqref{eq:expansion}.
\end{proof}

We prescribe the second-order coefficient $-2\rho^2$ at every $n\ne0$.
As in {\S}\ref{sec:defect}, subtracting $\Pi Z^{(2)}=Z^{(2)}_0e^{(0)}$
allows us to solve an invertible equation while leaving a residual at
one site. The following lemma shows why it suffices to check the
sign of $Z^{(2)}_0(y)$ at $y=0$.

\begin{lemma}[Reduction to the phase crossing]\label{lem:residual}
Fix $\rho>0$ small enough that $b(t)<0$ for $0<|t|\le3\rho/2$.
Suppose the corrections in \eqref{eq:barrier} satisfy, for all
$y\in\R$ and $t=T(y)$,
\begin{equation}\label{eq:correctors}
 L_t Z^{(1)}(y)=-B(Z^{(0)})'(y),\qquad
 (L_t-\Pi)Z^{(2)}(y)=-2\rho^2\one-\mathcal Q(y).
\end{equation}
If $Z^{(2)}_0(0)<0$, then \eqref{eq:strict} holds with
$\kappa=\rho^2\eps^2$ for all sufficiently small $\eps>0$.
\end{lemma}
\begin{proof}
Substituting \eqref{eq:correctors} into \eqref{eq:coefficients} gives
\[
 \mathcal R^{(1)}(y)=0,\qquad
 \mathcal R^{(2)}(y)=-2\rho^2\one+Z^{(2)}_0(y)e^{(0)}.
\]
It thus suffices to show that $b(T(y))+\eps^2Z^{(2)}_0(y)\le0$
on $\R$ for all sufficiently small $\eps>0$.
Choose $r>0$ so that $Z^{(2)}_0(y)<0$ for $|y|\le r$.
There the inequality follows from $b(T(y))\le0$.
For $|y|\ge r$ we have $|T(y)|\ge\tfrac12\rho\tanh r$, so
\[
 b(T(y))\le\max_{\frac12\rho\tanh r\le |t|\le 3\rho/2} b(t)<0 .
\]
Since $Z^{(2)}$ is bounded, the inequality holds here as well for
all sufficiently small $\eps>0$.
Taking $\eps$ small enough that the remainder in \eqref{eq:expansion}
has sup norm at most $\rho^2\eps^2$ now gives \eqref{eq:strict}.
\end{proof}

\paragraph{The transverse corrections.}
In \eqref{eq:correctors} we must first solve for $Z^{(1)}$ to evaluate
$\mathcal Q$ in the equation for $Z^{(2)}$. We can then obtain $Z^{(2)}$
by applying $R_t:=(L_t-\Pi)^{-1}$, since $L_t-\Pi=\mathcal G'(V(t))$
is invertible for small real $t$ by Proposition~\ref{prop:family}\textup{(i)}.
For the first equation we use $(Z^{(0)})'(y)=T'(y)V'(t)$ with $t=T(y)$.
It thus suffices to set $Z^{(1)}(y)=T'(y)W(t)$ and solve
\begin{equation}\label{eq:first}
 L_tW(t)=-BV'(t).
\end{equation}

By Proposition~\ref{prop:family}\textup{(iii)}, $v=V'(0)$ spans the kernel of
$L=L_0$ on $\seqR$. Since $v\in\seqone{\R}\subset\seqtwo{\R}\subset\seqR$,
the same holds on $\seqtwo{\R}$.
The operator $L$ is self-adjoint on $\seqtwo{\R}$ since
the shifts occur in opposite pairs and the diagonal is real.
Thus $v$ also spans the adjoint kernel, so the Fredholm solvability
condition for \eqref{eq:first} at $t=0$ reads
\[
 \ip v{-Bv}=0,\qquad
 \ip uz:=\sum_{n\in\Zs}u_nz_n .
\]
The pairing is defined for $u,z\in\seqtwo{\R}$ and also for
$u\in\seqone{\R}$ and $z\in\seqR$. Since $v\in\seqone{\R}$ by
Proposition~\ref{prop:family}\textup{(iii)}, we have $\ip v{Lz}=\ip{Lv}z=0$ for
every $z\in\seqR$.

The solvability condition holds because interchanging the forward
and backward shifts in \eqref{eq:BC} gives $\ip u{Bz}=-\ip{Bu}z$.
The same cancellation with $V'(t)$ in place of $v$ allows us to
solve \eqref{eq:first} with $W_0(t)=0$ throughout a neighbourhood of zero.

\begin{lemma}[Cancellation of the drift]\label{lem:drift}
There exist $r_0>0$ and a real analytic map
$W\colon(-r_0,r_0)\to\seqR$ satisfying \eqref{eq:first} and
$W_0(t)=0$ for every $|t|<r_0$. Moreover,
$V'(t),W(t)\in\seqone{\R}$ for all such $t$.
\end{lemma}
\begin{proof}
For small real $t$, set $W(t):=-R_tBV'(t)$. Both $R_t$ and $W(t)$
depend analytically on $t$ by analyticity of inversion.
Differentiating \eqref{eq:gauge} gives $V'(t)=-R_te^{(0)}$.
Since $R_t$ preserves $\seqone{\R}$ by Proposition~\ref{prop:family}\textup{(i)}
and $B$ is a finite sum of shifts with constant coefficients,
both $V'(t)$ and $W(t)$ belong to $\seqone{\R}$.

By symmetry of $L_t-\Pi$ we obtain
\[
 -W_0(t)=\ip{(L_t-\Pi)V'(t)}{W(t)}
        =-\ip{V'(t)}{BV'(t)}=0 .
\]
Thus $\Pi W(t)=0$ and $(L_t-\Pi)W(t)=-BV'(t)$ gives \eqref{eq:first}.
\end{proof}

We now construct both corrections and verify the bounds needed for
the Taylor expansion in Lemma~\ref{lem:expansion}.
These bounds must be uniform in $y$ for each fixed $\rho$.

\begin{lemma}[Construction and bounds for the corrections]\label{lem:corrections}
Let $W$ be as in Lemma~\ref{lem:drift}. For all sufficiently small
$\rho>0$ the maps defined for $y\in\R$ and $t=T(y)$ by
\begin{equation}\label{eq:rows}
 Z^{(1)}(y):=T'(y)W(t),\qquad
 Z^{(2)}(y):=R_t\big(-2\rho^2\one-\mathcal Q(y)\big)
\end{equation}
satisfy \eqref{eq:correctors}. For $j=0,1,2$ the map
$Z^{(j)}\colon\R\to\seqR$ and its first three derivatives are bounded.
\end{lemma}
\begin{proof}
Choose $\rho$ small enough that $|T(y)|\le 3\rho/2<r_0$ for all $y$.
Multiplying \eqref{eq:first} by $T'(y)$ gives the first equation in
\eqref{eq:correctors}. The second follows from the definition of $R_t$.

Since $T$ is a polynomial in $\tanh y$, the maps $V(T(y))$, $W(T(y))$
and $R_{T(y)}$ are analytic functions of $\tanh y$ on a neighbourhood
of $[-1,1]$. Differentiation in $y$ preserves this property since
$(\tanh y)'=1-\tanh^2 y$. Thus \eqref{eq:coefficients} and \eqref{eq:rows}
give the same property for both corrections. By compactness, each
$Z^{(j)}$ and all its derivatives are bounded on $\R$.
\end{proof}

\paragraph{The transverse Melnikov constant.}
By Lemma~\ref{lem:residual} it remains to show that $Z^{(2)}_0(0)<0$.
We first identify $M_*$ in \eqref{eq:crossing-expansion} and then
prove that $M_*>0$.
Recall $v=V'(0)$ and put $w:=W(0)$. Evaluating \eqref{eq:first}
at $t=0$ and using Lemma~\ref{lem:drift} gives
\begin{equation}\label{eq:drift-zero}
 Lw=-Bv,\qquad w_0=0.
\end{equation}

\begin{lemma}[Expansion at the phase crossing]\label{lem:bend}
For the correction $Z^{(2)}$ in \eqref{eq:rows}, the expansion
\eqref{eq:crossing-expansion} holds with
\begin{equation}\label{eq:melnikov}
 M_*:=\frac{2\ip v{Cv+Bw}}{\ip vv}.
\end{equation}
\end{lemma}
\begin{proof}
By \eqref{eq:shape} we have $T'(0)=\rho$ and $T''(0)=-\rho$.
The chain rule in \eqref{eq:coefficients} gives
\[
 \mathcal Q(0)=-\rho(Cv+Bw)+\rho^2
 \big(CV''(0)+BW'(0)+\tfrac12g''(U;A)w^2\big).
\]
The curvature thus contributes at order $\rho$, while the terms
involving $T'(0)^2$ are of order $\rho^2$. Substitution into \eqref{eq:rows} gives
$Z^{(2)}(0)=\rho R_0(Cv+Bw)+O(\rho^2)$ in the supremum norm.

To evaluate at $n=0$, recall that $(L-\Pi)v=-e^{(0)}$ and $v\in\seqone{\R}$. For every
$z\in\seqR$, symmetry gives
\[
 [R_0z]_0=-\ip{(L-\Pi)v}{R_0z}
          =-\ip v{(L-\Pi)R_0z}=-\ip vz.
\]
Taking $z=Cv+Bw$ gives \eqref{eq:crossing-expansion} with
$M_*$ as in \eqref{eq:melnikov}.
\end{proof}

To prove that $M_*>0$ for every rational direction, we write
\eqref{eq:melnikov} as a sum of squares. We first use the positivity
of $v$ to obtain such a representation for the quadratic form of $-L$.

\begin{lemma}[Weighted sum of squares]\label{lem:weighted}
For $z\in\seqtwo{\R}$ put $\eta_n:=z_n/v_n$. Then
\[
 -\ip z{Lz}=\frac d2\sum_{n\in\Zs}\sum_{\nu\in\E}
 v_nv_{n+\nu_1}(\eta_{n+\nu_1}-\eta_n)^2 .
\]
\end{lemma}
\begin{proof}
Since $Lv=0$ and $v_n>0$, we have
\[
 d\sum_{\nu\in\E}\frac{v_{n+\nu_1}}{v_n}=4d-g'(U_n;A).
\]
In particular, the ratios on the left are uniformly bounded. Thus
for each $\nu\in\E$ the terms $z_n^2v_{n+\nu_1}/v_n$ belong to
$\seqone{\R}$, as do the products $z_nz_{n+\nu_1}$ by Cauchy--Schwarz.
Eliminating the diagonal term of $L$ gives
\[
 -\ip z{Lz}=d\sum_{n\in\Zs}\sum_{\nu\in\E}
 v_nv_{n+\nu_1}(\eta_n^2-\eta_n\eta_{n+\nu_1}).
\]
Averaging this expression with the one obtained by replacing
$(n,\nu)$ by $(n+\nu_1,-\nu)$ gives the identity.
\end{proof}

Applying Lemma~\ref{lem:weighted} with $z=w$ and using
\eqref{eq:drift-zero} allows us to write $M_*$ as a weighted sum of
squares. With $\chi_n:=w_n/v_n$, the quantities being squared are
the increments of $m+\chi_n$ along nearest-neighbour steps.

To see why these increments cannot all vanish, consider $(p,q)=(2,1)$
in Figure~\ref{fig:frame}. We can reach the tip of the orange arrow
from $O$ by taking one step to the left and two steps up. In $(n,m)$
coordinates this gives
\[
 (-2/\sqrt5,-1)+(1/\sqrt5,1)+(1/\sqrt5,1)=(0,1).
\]
Since $n$ returns to zero while $m$ increases by one, the three
increments of $m+\chi_n$ sum to one.

\begin{lemma}[Positivity of the Melnikov constant]\label{lem:diff}
The constant $M_*$ in \eqref{eq:melnikov} satisfies
\begin{equation}\label{eq:diff}
 M_*=\frac{d}{\ip vv}\sum_{n\in\Zs}\sum_{\nu\in\E}v_n v_{n+\nu_1}
 (\nu_2+\chi_{n+\nu_1}-\chi_n)^2>0 .
\end{equation}
\end{lemma}
\begin{proof}
By Lemma~\ref{lem:drift}, $v,w\in\seqone{\R}\subset\seqtwo{\R}$.
Expanding the square and using \eqref{eq:BC} and Lemma~\ref{lem:weighted}
gives
\[
 \frac d2\sum_{n\in\Zs}\sum_{\nu\in\E}v_n v_{n+\nu_1}
 (\nu_2+\chi_{n+\nu_1}-\chi_n)^2
 =\ip v{Cv}-2\ip w{Bv}-\ip w{Lw}.
\]
By \eqref{eq:drift-zero} and the skew-symmetry of $B$, the right-hand side equals
$\ip v{Cv+Bw}=\tfrac12 M_*\ip vv$.

To see why at least one square is positive, take a path from $(0,0)$
to $(0,1)$ with steps in $\E$. Such a path exists by \eqref{eq:frame}.
Along this path the increments $\chi_{n+\nu_1}-\chi_n$ telescope to
zero, while the transverse increments $\nu_2$ sum to one. Hence the
quantities being squared cannot all vanish.
\end{proof}

By Lemmas~\ref{lem:bend} and~\ref{lem:diff}, the leading coefficient
in \eqref{eq:crossing-expansion} is strictly negative. Hence
$Z^{(2)}_0(0)<0$ for all sufficiently small $\rho>0$. Since
$W_0(0)=0$ by Lemma~\ref{lem:drift}, \eqref{eq:rows} gives
$Z^{(1)}_0(0)=0$. Thus at the phase crossing we have
\begin{equation}\label{eq:corrected-crossing}
 H_0(0)=U_0+\eps^2Z^{(2)}_0(0)<U_0
 \qquad(\eps>0).
\end{equation}

\begin{proof}[Proof of Proposition~\ref{prop:build}]
Choose $\rho>0$ small enough for Lemmas~\ref{lem:fit} and~\ref{lem:corrections}
and for $b(t)<0$ whenever $0<|t|\le3\rho/2$.
After reducing $\rho$ if necessary, \eqref{eq:corrected-crossing}
gives the sign condition $Z^{(2)}_0(0)<0$ in Lemma~\ref{lem:residual}.
For all sufficiently small $\eps>0$, Lemma~\ref{lem:fit} gives
\eqref{eq:fit} and \eqref{eq:below}, while Lemma~\ref{lem:residual}
gives \eqref{eq:strict} with $\kappa=\rho^2\eps^2$.
The derivative of $H$ is bounded by Lemma~\ref{lem:corrections},
so $H$ is uniformly continuous.
\end{proof}

\begin{remark}[Transverse frequency]\label{rem:melnikov}
For stationary planar fronts ($c=0$ in \eqref{eq:endstates}), the
Melnikov constant $M_*$ in \eqref{eq:melnikov} plays the same role
as the transverse Melnikov constant in the stability analysis of
travelling waves in~\cite{HHV2015}. In both cases one follows the
eigenvalue at zero as the transverse frequency varies.

Here $\omega$ is the frequency conjugate to $m$. Linearizing
\eqref{eq:array} at $X_{n,m}=U_n$ for $a=A$ and restricting to
perturbations of the form $e^{i\omega m}z_n$ gives the operator
\[
 (\widehat L_\omega z)_n=(Lz)_n+
 d\sum_{\nu\in\E}(e^{i\omega\nu_2}-1)z_{n+\nu_1},
 \qquad
 \widehat L_\omega=L+i\omega B-\omega^2 C+O(\omega^3).
\]
Since $\widehat L_0=L$ and $Lv=0$, we seek an eigenvalue branch
$\lambda(\omega)$ with $\lambda(0)=0$ and eigenvector $v$ at $\omega=0$.
To this end, set
$u(\omega,\lambda):=-(\widehat L_\omega-\Pi-\lambda I)^{-1}e^{(0)}$.
By Lemma~\ref{lem:modified}, this $\seqC$-valued map is analytic near
$(0,0)$ and satisfies $u(0,0)=v$. The normalization $u_0=1$ gives the eigenvalue
equation. Since $(L-\Pi)v=-e^{(0)}$, symmetry gives
$\partial_\lambda u_0(0,0)=[R_0v]_0=-\ip vv\ne0$.
The implicit function theorem
gives $\lambda=\lambda(\omega)$ near zero.

Differentiating the eigenvalue equation at zero and pairing with
$v$ gives $\lambda'(0)=i\ip v{Bv}/\ip vv=0$. Hence the derivative
of the normalized eigenvector is $iw$ by \eqref{eq:drift-zero}.
Differentiating a second time and using \eqref{eq:melnikov} gives
\[
 -\lambda''(0)=\frac{2\ip v{Cv+Bw}}{\ip vv}=M_* .
\]
\end{remark}

\appendix
\section{The pinning interval}\label{sec:interval}

Fix $d>0$ and $\sigma\in\sphere$. To prove Proposition~\ref{prop:interval},
we first construct a pinned profile at $a=1/2$. The reflection
$\phi(\xi)\mapsto1-\phi(-\xi)$ relates pinned profiles at $a$ and $1-a$.

\begin{proposition}[Balance and symmetry, see {\S}\ref{sec:minimize}]\label{prop:balance}
The set $\pin(\sigma)$ contains $1/2$ and is symmetric about $1/2$.
In particular, $a^-(\sigma)=1-a^+(\sigma)$.
\end{proposition}

Once we obtain a pinned profile at $a^+(\sigma)$, reflection gives
one at $a^-(\sigma)$. Translating one of these profiles yields an
ordered pair consisting of a subsolution and a supersolution for
every intermediate parameter.

\begin{proposition}[The closed interval, see {\S}\ref{sec:closed}]\label{prop:closed}
We have $\pin(\sigma)=[a^-(\sigma),a^+(\sigma)]$.
\end{proposition}

\begin{proof}[Proof of Proposition~\ref{prop:interval}]
Proposition~\ref{prop:balance} gives the symmetry and
$a^-(\sigma)\le1/2\le a^+(\sigma)$. By Proposition~\ref{prop:closed},
$[a^-(\sigma),a^+(\sigma)]=\pin(\sigma)\subset(0,1)$, proving
\eqref{eq:interval}.
\end{proof}

\subsection{Balance and symmetry}\label{sec:minimize}

To prove Proposition~\ref{prop:balance}, we approximate the shifts
$\sigma_1,\sigma_2$ in \eqref{eq:profile} by $p/N,q/N$ with
$p,q\in\Z$ and $N\ge1$ an integer. At $a=1/2$ we can construct
the approximating profiles by minimizing an energy on $\Z$.
To retain both end states in the limit, we need to control the
location and width of the transition after rescaling.

We extend $\D_\eta$ and $F_\eta$ in \eqref{eq:profile} to arbitrary
shift pairs $\eta\in\R^2$. For integer shifts $p,q$, which need not
be relatively prime, we set for $u\colon\Z\to\R$ and $n\in\Z$
\[
 \begin{aligned}
  (\D_{(p,q)}u)_n&:=d\big[u_{n+p}+u_{n-p}+u_{n+q}+u_{n-q}-4u_n\big],\\
  F_{(p,q)}(u;a)_n&:=(\D_{(p,q)}u)_n+g(u_n;a).
 \end{aligned}
\]
At $a=1/2$ the corresponding energy is
\begin{equation}\label{eq:energy}
 \mathcal J_{p,q}(u):=
 \sum_{n\in\Z}\left\{
 \frac d2\big[(u_{n+p}-u_n)^2+(u_{n+q}-u_n)^2\big]
 +\frac14u_n^2(1-u_n)^2\right\}.
\end{equation}
We minimize $\mathcal J_{p,q}$ over the admissible sequences of
Definition~\ref{def:pinning}. Translation fixes the crossing of $1/2$
between sites $0$ and $1$, while the potential energy bounds the
width of the transition.

\begin{lemma}[Energy minimization]\label{lem:min}
There exists $C_d>0$ such that for every $p,q\in\Z$ there is an
admissible sequence $u\colon\Z\to[0,1]$ with the following properties.
\begin{enumerate}[label=\textup{(\roman*)},itemsep=2pt]
\item $\mathcal J_{p,q}(u)\le\mathcal J_{p,q}(v)$ for every admissible $v$.
\item $u_0\le1/2\le u_1$.
\item $\#\{n\in\Z:1/4\le u_n\le3/4\}\le C_d(1+|p|+|q|)$.
\end{enumerate}
\end{lemma}
\begin{proof}
First minimize $\mathcal J_{p,q}$ over all nondecreasing sequences
in $[0,1]$ satisfying \textup{(ii)}, leaving the end limits free.
This set is compact for pointwise convergence. The energy is lower
semicontinuous as a supremum of continuous partial sums, so a minimizer
$u$ exists. For $v_n=\one_{\{n>0\}}$ we obtain
\[
 \frac{1}{1024}\#\{n\in\Z:1/4\le u_n\le3/4\}
 \le\mathcal J_{p,q}(u)\le\mathcal J_{p,q}(v)
 =\frac d2(|p|+|q|),
\]
since each such index contributes at least $1/1024$ to the potential
energy. This proves \textup{(iii)} with $C_d=512d$.
Finiteness of $\mathcal J_{p,q}(u)$ forces both end limits to be
zeros of $x^2(1-x)^2$, so \textup{(ii)} makes $u$ admissible.
Translating any admissible sequence to satisfy \textup{(ii)}
preserves its energy, proving \textup{(i)}.
\end{proof}

The monotonicity constraint prevents us from varying the entries
of a minimizer independently. On each maximal interval of constancy,
one-sided variations at the endpoints suffice to prove stationarity.

\begin{lemma}[Stationarity at balance]\label{lem:stationary}
Every minimizer $u$ of $\mathcal J_{p,q}$ among admissible sequences
satisfies $F_{(p,q)}(u;1/2)=0$ on $\Z$.
\end{lemma}
\begin{proof}
Varying $u_n$ affects only the summands of \eqref{eq:energy} indexed
by $n,n-p,n-q$. Differentiation gives
\[
 \frac{\partial\mathcal J_{p,q}}{\partial u_n}(u)
 =-(\D_{(p,q)}u)_n-g(u_n;1/2)=-F_{(p,q)}(u;1/2)_n.
\]
Let $J\subseteq\Z$ be a maximal interval on which $u$ is constant.
The residual $r_n:=F_{(p,q)}(u;1/2)_n$ is nondecreasing on $J$
since each shifted sequence is nondecreasing.

If $j_-:=\min J$ exists, we may decrease $u_{j_-}$ slightly, so
minimality gives $r_{j_-}\ge0$. Otherwise $u_n=0$ for all $n\in J$
and the diffusion is nonnegative there. In either case $r_n\ge0$
for all $n\in J$. Similarly, if $j_+:=\max J$ exists, increasing
$u_{j_+}$ slightly gives $r_{j_+}\le0$. Otherwise $u_n=1$ throughout
$J$ and the diffusion is nonpositive there. Thus $r_n=0$ for every
$n\in J$.
\end{proof}

We next pass to the limit as the shifts vary. At a jump of the
limiting profile, pointwise convergence of $\phi_N$ need not determine
the limit of $\phi_N(t+s_N)$ when $s_N\to s$. Taking left limits
allows us to recover the shift by $s$ at every $t$.

\begin{lemma}[Limits under varying shifts]\label{lem:varying-shifts}
Suppose $\sigma^N\in\R^2$ converges to $\sigma$ and the nondecreasing
functions $\phi_N\colon\R\to[0,1]$ satisfy $F_{\sigma^N}(\phi_N;1/2)=0$
on $\R$. If there exists $T>0$ such that
\begin{equation}\label{eq:balance-bounds}
 \phi_N(-T)\le1/4,\qquad \phi_N(T)\ge3/4
 \qquad\text{for every }N,
\end{equation}
then $1/2\in\pin(\sigma)$.
\end{lemma}
\begin{proof}
By Lemma~\ref{lem:selection} with $I=\R$, $\phi_N$ and its translates
by $\pm\sigma_1^N,\pm\sigma_2^N$ converge pointwise on $\R$ along
a common subsequence. Write $V_0(t):=\lim_N\phi_N(t)$ and
$\phi(t):=V_0(t-)$.

Fix one of the four shifts $s_N$, let $s:=\lim_N s_N$ and put
$V(t):=\lim_N\phi_N(t+s_N)$. For any $t\in\R$ and $h>0$,
we have $|s_N-s|<h/2$ for all sufficiently large $N$.
Monotonicity and passage to the limit in $N$ give
\[
 V_0(t+s-2h)\le V(t-h)\le V_0(t+s-h/2).
\]
Letting $h\downarrow0$ yields $V(t-)=\phi(t+s)$. Hence passing
first to the pointwise limit in the profile equation and then to
left limits gives $F_\sigma(\phi;1/2)=0$ on $\R$.

By monotonicity and \eqref{eq:balance-bounds},
\[
 \phi(-T)\le V_0(-T)\le1/4,\qquad
 \phi(T+1)\ge V_0(T)\ge3/4.
\]
The end limits of $\phi$ are roots of $g(\cdot;1/2)$ on opposite
sides of $1/2$, hence zero and one.
\end{proof}

\begin{proof}[Proof of Proposition~\ref{prop:balance}]
For each integer $N\ge1$, take $u^N$ from Lemma~\ref{lem:min} with
\[
 (p_N,q_N):=(\lfloor N\sigma_1\rfloor,\lfloor N\sigma_2\rfloor),
 \qquad \sigma^N:=(p_N/N,q_N/N).
\]
Set $\phi_N(t):=u^N_{\lfloor Nt\rfloor}$. Since
$\lfloor Nt+k\rfloor=\lfloor Nt\rfloor+k$ for $k\in\Z$,
Lemma~\ref{lem:stationary} gives $F_{\sigma^N}(\phi_N;1/2)=0$.
By Lemma~\ref{lem:min}\textup{(iii)} and
$\max\{|p_N|,|q_N|\}\le N$, at most $3C_dN$ entries of $u^N$
lie in $[1/4,3/4]$. Since $u^N_0\le1/2\le u^N_1$, monotonicity
gives \eqref{eq:balance-bounds} with $T=3C_d+2$.
As $\sigma^N\to\sigma$, Lemma~\ref{lem:varying-shifts} now gives
$1/2\in\pin(\sigma)$.

For symmetry, let $a\in\pin(\sigma)$ and take $\psi$ as in
Definition~\ref{def:pinning}. The reflection $\widetilde\psi(\xi):=1-\psi(-\xi)$
is admissible. Since $g(1-u;1-a)=-g(u;a)$, we have
\[
 F_\sigma(\widetilde\psi;1-a)(\xi)=-F_\sigma(\psi;a)(-\xi)=0
 \qquad\text{for every }\xi\in\R.
\]
Thus $1-a\in\pin(\sigma)$, and taking infima gives
$a^-(\sigma)=1-a^+(\sigma)$.
\end{proof}

\subsection{The closed interval}\label{sec:closed}

To prove Proposition~\ref{prop:closed}, we again pass to a pointwise
limit of profiles. This time we keep the shifts fixed and let the
parameter $a\in\pin(\sigma)$ approach $a_*:=a^+(\sigma)$. Once we
have a pinned profile at $a_*$, we use it and its reflection to
construct pinned profiles at all intermediate parameters.

The main difficulty is to show that the limiting profile $u$ still
connects zero to one. If it connected zero to $a_*$, then
$0\le u\le a_*$ would imply $\D_\sigma u=-g(u;a_*)\ge0$.
Thus $u/a_*$ would be admissible with nonnegative diffusion everywhere,
contrary to the following lemma.

\begin{lemma}[Exclusion of subharmonic profiles]\label{lem:subharmonic}
Let $u\colon\R\to[0,1]$ be admissible. Then $(\D_\sigma u)(\xi)<0$
for some $\xi\in\R$.
\end{lemma}
\begin{proof}
Suppose $\D_\sigma u\ge0$. Put $R=|\sigma_1|+|\sigma_2|$.
Choose $b$ with $u(b+R)<1/4$ and then choose
$t>R$ with $u(b+t)>3/4$. For $L=8t$ set
\[
 w(r):=L^2\big(u(b+r)-1/4\big)-2Lr+r^2,\qquad r\in\R.
\]
We have $w(t)>0$, whereas $w\le0$ on $[0,R]$ and $[L/2,L]$.
Choose $r_j\in[0,L]$ with $w(r_j)\to M=\sup_{[0,L]}w$.
Eventually $R<r_j<L/2$, so all four neighbours lie in $[0,L]$ and
we obtain, using $\sigma_1^2+\sigma_2^2=1$,
\[
 2d\le L^2(\D_\sigma u)(b+r_j)+2d
 =(\D_\sigma w)(r_j)\le4d\big(M-w(r_j)\big)\longrightarrow0,
\]
a contradiction.
\end{proof}

Since $a_*\ge1/2$ by Proposition~\ref{prop:balance}, the level $1/4$
lies strictly between zero and $a_*$. Keeping the crossing of this
level in a fixed interval forces the limiting profile to approach
zero at $-\infty$ and a positive root at $+\infty$.

\begin{lemma}[Attainment]\label{lem:attain}
The upper endpoint $a^+(\sigma)$ belongs to $\pin(\sigma)$.
\end{lemma}
\begin{proof}
Take $a_j\in\pin(\sigma)$ tending to $a_*$ and choose a pinned
profile $\psi_j$ at each $a_j$. The end limits ensure that
$\xi_j:=\inf\{t:\psi_j(t)>1/4\}$ is finite.
The translates $\phi_j(t):=\psi_j(t+\xi_j-1/2)$ satisfy
\[
 \phi_j(0)\le1/4\le\phi_j(1)\qquad\text{for every }j.
\]
By Lemma~\ref{lem:selection} with $I=\R$, a subsequence converges
pointwise on $\R$ to a nondecreasing function $u\colon\R\to[0,1]$.
Since the shifts are fixed, passage to the limit gives
$F_\sigma(u;a_*)=0$ and $u(0)\le1/4\le u(1)$.

Both end limits are roots of $g(\cdot;a_*)$. The left limit is
at most $1/4<a_*$ and hence zero. The right limit $r$ is at
least $1/4$, so $r\in\{a_*,1\}$. If $r=a_*$, then $u/r$ is
admissible and $\D_\sigma(u/r)=-g(u;a_*)/r\ge0$, contrary to
Lemma~\ref{lem:subharmonic}. Thus $r=1$ and $a_*<1$, proving
attainment.
\end{proof}

We now turn to the intermediate parameters. To apply
Lemma~\ref{lem:perron} at $a^-(\sigma)<b<a^+(\sigma)$, we need a
subsolution that lies below a supersolution. For any pinned profile $z$
at $a$, the dependence of the cubic on $a$ gives
\begin{equation}\label{eq:parameter-change}
 F_\sigma(z;b)=(a-b)z(1-z).
\end{equation}
Thus a profile at $a>b$ is a subsolution at $b$, while a profile
at $a<b$ is a supersolution. It remains to order the two profiles
by translating one of them.

\begin{lemma}[Ordering two profiles]\label{lem:orderprofiles}
Let $0<a_1<b<a_2<1$ and let $u,v\colon\R\to[0,1]$ be
pinned profiles at $a_1$ and $a_2$, respectively.
There exists $\eta\in\R$ such that $w(\xi):=u(\xi+\eta)$ satisfies
\[
 v\le w,\qquad F_\sigma(v;b)\ge0,\qquad F_\sigma(w;b)\le0.
\]
\end{lemma}
\begin{proof}
By \eqref{eq:parameter-change} the two residual inequalities hold
for every $\eta$. Choose $0<\delta<1/2$ and $\mu>0$ such that
$g'(\cdot;b)\le-\mu$ on $[0,\delta]\cup[1-\delta,1]$.
Take $l\in\R$ with $v(l)<\delta$ and choose $\eta$ so that
$w(l)>1-\delta$. At any $\xi$ with $v(\xi)>w(\xi)$, monotonicity gives
\[
 \begin{aligned}
  0\le w(\xi)<v(\xi)&\le v(l)<\delta &&(\xi<l),\\
  1-\delta<w(l)&\le w(\xi)<v(\xi)\le1 &&(\xi>l).
 \end{aligned}
\]
Set $z:=v-w$. In either case, the mean value theorem gives
\[
 (\D_\sigma z)(\xi)\ge g(w(\xi);b)-g(v(\xi);b)\ge \mu z(\xi).
\]
If $M:=\sup_\R z>0$, take $\xi_j$ with $z(\xi_j)\to M$. Eventually
\[
 0<\mu z(\xi_j)\le(\D_\sigma z)(\xi_j)\le4d\big(M-z(\xi_j)\big)\longrightarrow0,
\]
contradicting $\mu M>0$.
\end{proof}

\begin{proof}[Proof of Proposition~\ref{prop:closed}]
By definition, $\pin(\sigma)\subseteq[a^-(\sigma),a^+(\sigma)]$.
Lemma~\ref{lem:attain} gives the upper endpoint
and Proposition~\ref{prop:balance} gives the lower one by symmetry.
For $a^-(\sigma)<b<a^+(\sigma)$, choose pinned profiles
$u$ at $a^-(\sigma)$ and $v$ at
$a^+(\sigma)$. Take the translate $w$ of $u$ from
Lemma~\ref{lem:orderprofiles}. We restrict $v$ and $w$ to $I_\sigma$
and apply Lemma~\ref{lem:perron} to obtain a nondecreasing solution
$z$ at $b$ with $v\le z\le w$ on $I_\sigma$. These bounds give the
end limits $0$ and $1$. For rational $\sigma$ we extend $z$ to $\R$
as described after \eqref{eq:profile-domain}. In either case we obtain
a pinned profile at $b$, so $b\in\pin(\sigma)$.
\end{proof}


{\footnotesize
\begin{thebibliography}{000}

\bibitem{AW1978}
D.~G. Aronson and H.~F. Weinberger (1978),
  \href{https://doi.org/10.1016/0001-8708(78)90130-5}{Multidimensional
  nonlinear diffusion arising in population genetics}.
\newblock {\em Advances in Mathematics} {\bf 30}(1), 33--76.

\bibitem{BHM2009}
H. Berestycki, F. Hamel and H. Matano (2009),
  \href{https://doi.org/10.1002/cpa.20275}{Bistable traveling waves around an
  obstacle}.
\newblock {\em Communications on Pure and Applied Mathematics} {\bf 62}(6),
  729--788.

\bibitem{CMV}
J.~W. Cahn, J. {Mallet-Paret} and E.~S. {Van Vleck} (1998),
  \href{https://doi.org/10.1137/S0036139996312703}{Traveling Wave Solutions for
  Systems of {ODEs} on a Two-Dimensional Spatial Lattice}.
\newblock {\em SIAM Journal on Applied Mathematics} {\bf 59}(2), 455--493.

\bibitem{Comte2001}
J.~C. Comte, S. Morfu and P. Marqui{\'e} (2001),
  \href{https://doi.org/10.1103/PhysRevE.64.027102}{Propagation Failure in
  Discrete Bistable Reaction-Diffusion Systems: {{Theory}} and Experiments}.
\newblock {\em Phys. Rev. E} {\bf 64}(2), 027102.

\bibitem{DMCK}
A.~D. Dean, P.~C. Matthews, S.~M. Cox and J.~R. King (2015),
  \href{https://doi.org/10.1137/140966897}{Orientation-Dependent Pinning and
  Homoclinic Snaking on a Planar Lattice}.
\newblock {\em SIAM Journal on Applied Dynamical Systems} {\bf 14}(1),
  481--521.

\bibitem{Elmer2006}
C.~E. Elmer (2006), \href{https://doi.org/10.1016/j.physd.2006.04.004}{Finding
  stationary fronts for a discrete {Nagumo} and wave equation; construction}.
\newblock {\em Physica D: Nonlinear Phenomena} {\bf 218}(1), 11--23.

\bibitem{Erneux1993}
T. Erneux and G. Nicolis (1993),
  \href{https://doi.org/10.1016/0167-2789(93)90208-I}{Propagating Waves in
  Discrete Bistable Reaction-Diffusion Systems}.
\newblock {\em Physica D: Nonlinear Phenomena} {\bf 67}(1-3), 237--244.

\bibitem{Fath1998}
G. F{\'a}th (1998),
  \href{https://doi.org/10.1016/S0167-2789(97)00251-0}{Propagation Failure of
  Traveling Waves in a Discrete Bistable Medium}.
\newblock {\em Physica D: Nonlinear Phenomena} {\bf 116}(1-2), 176--190.

\bibitem{HHV2015}
A. Hoffman, H.~J. Hupkes and E. {Van Vleck} (2015),
  \href{https://doi.org/10.1090/S0002-9947-2015-06392-2}{Multi-dimensional
  stability of waves travelling through rectangular lattices in rational
  directions}.
\newblock {\em Transactions of the American Mathematical Society} {\bf
  367}(12), 8757--8808.

\bibitem{HoffmanMalletParet2010}
A. Hoffman and J. {Mallet-Paret} (2010),
  \href{https://doi.org/10.1007/s10884-010-9157-2}{Universality of
  Crystallographic Pinning}.
\newblock {\em Journal of Dynamics and Differential Equations} {\bf 22}(2),
  79--119.

\bibitem{HMSV2020}
H.~J. Hupkes, L. Morelli, W.~M. {Schouten-Straatman} and E.~S. {Van Vleck}
  (2020), \href{https://doi.org/10.1007/978-3-030-35502-9_3}{Traveling Waves
  and Pattern Formation for Spatially Discrete Bistable Reaction-Diffusion
  Equations}.
\newblock In: M. Bohner, S. Siegmund, R. {\v{S}imon Hilscher}, and P.
  Stehl{\'i}k (eds.): {\em Difference Equations and Discrete Dynamical Systems
  with Applications}, Vol. 312 of {\em Springer Proceedings in Mathematics \&
  Statistics}.
\newblock Cham: Springer, pp. 55--112.

\bibitem{HSS}
H.~J. Hupkes, P. Stehl{\'i}k and V. {\v{S}}v{\'i}gler (2026), Universal pinning
  for the cubic lattice {Nagumo} equation.
\newblock \href{https://arxiv.org/abs/2612.37481}{arXiv:2612.37481}.

\bibitem{Kapitula1997}
T. Kapitula (1997),
  \href{https://doi.org/10.1090/S0002-9947-97-01668-1}{Multidimensional
  stability of planar travelling waves}.
\newblock {\em Transactions of the American Mathematical Society} {\bf 349}(1),
  257--269.

\bibitem{Keener1987}
J.~P. Keener (1987), \href{https://doi.org/10.1137/0147038}{Propagation and Its
  Failure in Coupled Systems of Discrete Excitable Cells}.
\newblock {\em SIAM Journal on Applied Mathematics} {\bf 47}(3), 556--572.

\bibitem{Laplante1992}
J.~P. Laplante and T. Erneux (1992),
  \href{https://doi.org/10.1021/j100191a038}{Propagation Failure in Arrays of
  Coupled Bistable Chemical Reactors}.
\newblock {\em J. Phys. Chem.} {\bf 96}(12), 4931--4934.

\bibitem{MalletParetCrystallographic}
J. {Mallet-Paret}, Crystallographic Pinning: Direction Dependent Pinning in
  Lattice Differential Equations.
\newblock Preprint, 2001.

\bibitem{Mallet-Paret1999}
J. {Mallet-Paret} (1999), \href{https://doi.org/10.1023/a:1021841618074}{The
  Global Structure of Traveling Waves in Spatially Discrete Dynamical Systems}.
\newblock {\em Journal of Dynamics and Differential Equations} {\bf 11}(1),
  49--127.

\bibitem{vdBH2026}
M. van~den Bosch and H.~J. Hupkes (2026),
  \href{https://doi.org/10.1137/25M1775701}{Local phase tracking and
  metastability of planar waves in stochastic reaction-diffusion systems}.
\newblock {\em SIAM Journal on Mathematical Analysis} {\bf 58}(6), 6801--6881.

\end{thebibliography}
}
\end{document}